\documentclass[11pt]{amsart}
\usepackage[letterpaper,margin=1.08in]{geometry}
\usepackage{lmodern}
\usepackage{microtype}
\usepackage{amsmath,amssymb,array,booktabs,longtable,calc,mathrsfs}
\usepackage[svgnames]{xcolor}
\usepackage{hyperref}
\hypersetup{colorlinks=true,allcolors=Navy,urlcolor=black,breaklinks=true,
  pdftitle={Brauer's Problem 21, the H\'ethelyi--K\"ulshammer conjecture at height zero, and Navarro's Problem 2.5},
  pdfauthor={Xiang Fan},
  pdfsubject={Height-zero characters, projective character counts, and defect groups of blocks},
  pdfkeywords={Brauer blocks, defect groups, height-zero characters, projective characters, coprime linear actions}}
\allowdisplaybreaks[1]
\newtheorem{theorem}{Theorem}[section]
\newtheorem{lemma}[theorem]{Lemma}
\newtheorem{proposition}[theorem]{Proposition}

\numberwithin{equation}{section}
\title[Brauer's Problem 21 and height-zero characters]{Brauer's Problem 21, the H\'ethelyi--K\"ulshammer conjecture at height zero, and Navarro's Problem 2.5}
\author{Xiang Fan}
\address{School of Mathematics, Sun Yat-sen University, Guangzhou 510275, China}
\email{fanx8@mail.sysu.edu.cn}
\date{}

\begin{document}

\begin{abstract}
Let $B$ be a $p$-block of a finite group with at most $m$ ordinary
irreducible characters and defect group $D$. We prove that
$\log_2\lvert D\rvert\leqslant2^{27}\bigl((7/3)^{m-1}-2^{m-1}\bigr)$,
thereby answering Brauer's Problem~21 with an explicit bound independent
of $p$. In particular, for fixed $m$ only finitely many isomorphism
classes of defect groups occur. We also establish the
H\'ethelyi--K\"ulshammer bound at height zero: every $p$-block of positive
defect has at least $2\sqrt{p-1}$ ordinary irreducible characters of
height zero. For Navarro's Problem~2.5, let $G=W\rtimes H$, where $W$ is a
nontrivial elementary abelian $p$-group and $H$ has order prime to $p$.
If the largest normal $p'$-subgroup $Z$ of $G$ is central, at least
$2\sqrt{p-1}$ ordinary irreducible characters of $G$ lie over each
irreducible character of $Z$. We obtain the latter bound through
projective character counts for primitive coprime linear actions, and
combine it with local block theory and the representation theory of
finite reductive groups to prove the height-zero bound.
\end{abstract}

\maketitle

\section{Introduction}\label{sec:introduction}

Let $p$ be a prime, and let $\mathbb F$ be algebraically closed of characteristic $p$.
For a finite group $H$, $\operatorname{Irr}(H)$ denotes the set of ordinary
irreducible characters of $H$, and $k(H)$ is its cardinality. For a positive
integer $n$, let $v_p(n)$ be its
$p$-adic valuation, and put $n_p:=p^{v_p(n)}$ and $n_{p'}:=n/n_p$.
A $p'$-group is a finite group of order prime to $p$.
For integral lifts we use a \emph{splitting $p$-modular system} $(K,\mathcal O,\mathbb F)$:
$\mathcal O$ is a complete discrete valuation ring with fraction field $K$ of
characteristic zero and residue field $\mathbb F$, both splitting fields
for the groups under consideration. A \emph{splitting field} for a finite
group is a field over which every irreducible representation remains
irreducible upon extension to its algebraic closure.

A \emph{$p$-block} $B$ of a finite group $G$ is an indecomposable two-sided
ideal summand of $\mathbb FG$. Its identity $e_B$ is the corresponding
\emph{primitive central idempotent}, a nonzero central idempotent not expressible
as a sum of two nonzero orthogonal central idempotents.
A \emph{Brauer character} of an $\mathbb FG$-module is defined on elements of
order prime to $p$ by summing the roots of unity of order prime to $p$ that
lift their eigenvalues (\cite[Chapter~15, pp.~263--264]{IsaacsCT}).
A \emph{simple module} is a nonzero module with no proper nonzero submodules.
We use the associated partition of ordinary irreducible characters and
irreducible Brauer characters into blocks
(\cite[Definition~15.17 and Theorem~15.19]{IsaacsCT}).
Write $\operatorname{IBr}(B)$ for the Brauer characters of the simple
$\mathbb FG$-modules in $B$, and $\ell(B):=\lvert\operatorname{IBr}(B)\rvert$.
For a finite group $J$ and a $p$-subgroup $P$, the \emph{Brauer map}
$\operatorname{Br}_P:(\mathbb F J)^P\to\mathbb F C_J(P)$ retains the
terms supported on $C_J(P)$ in a group algebra element invariant under
conjugation by $P$ (\cite[\S2, p.~30]{BKY20}).
A \emph{defect group} of $B$ is a maximal $p$-subgroup $D$ of $G$ such that
$\operatorname{Br}_D(e_B)\ne0$. The defect of $B$ is $v_p(\lvert D\rvert)$.
The \emph{height} $h_B(\chi)$ of an ordinary irreducible character $\chi$ of $B$
is determined by $\chi(1)_p=\lvert G:D\rvert_p p^{h_B(\chi)}$.
An ordinary irreducible character of $G$ has \emph{defect zero} if
its degree has $p$-part $\lvert G\rvert_p$.
Let $\operatorname{Irr}(B)$ and $\operatorname{Irr}_0(B)$ be the sets of
ordinary irreducible characters belonging to $B$ and of those of height zero,
respectively, with cardinalities $k(B)$ and $k_0(B)$.
Write $D(B)$ for a defect group of $B$, and $\operatorname{bl}(\chi)$
for the block containing an ordinary or irreducible Brauer character $\chi$.
In group-algebra expressions involving products, we identify a block
with its identity idempotent.
We follow the block-theoretic conventions of Navarro and Sambale
\cite{Navarro}, \cite[\S\S1.1--1.6]{Sambale}.
For $r=p$ or $p'$, let $O_r(G)$ denote the largest normal $r$-subgroup of $G$.
A character of $G$ lies over an irreducible character of a subgroup if the
latter occurs in its restriction.

We give an explicit solution to Brauer's Problem~21, establish the
H\'ethelyi--K\"ulshammer bound at height zero, and answer Navarro's
Problem~2.5. The lower bound in Navarro's problem leads to an upper bound
on the prime $p$ of a positive-defect $p$-block in terms of its number of
irreducible characters. This in turn yields a bound on the order of its
defect groups.

\begin{theorem}[Navarro's Problem~2.5]\label{thm:navarro}
Let \(G=W\rtimes H\), where \(W\) is a nontrivial elementary
abelian \(p\)-group and \(H\) has order prime to \(p\). If
\(Z:=O_{p'}(G)\) is central in \(G\), then for every
\(\lambda\in\operatorname{Irr}(Z)\),
\(\lvert\operatorname{Irr}(G\mid\lambda)\rvert\geqslant2\sqrt{p-1}\).
Here \(\operatorname{Irr}(G\mid\lambda)\) denotes the set of ordinary
irreducible characters of \(G\) lying over \(\lambda\).
\end{theorem}

\begin{theorem}[The H\'ethelyi--K\"ulshammer bound at height zero]\label{thm:hk}
Let \(B\) be a \(p\)-block of a finite group with nontrivial defect
group. Then \(k(B)\geqslant k_0(B)\geqslant2\sqrt{p-1}\).
In particular, \(p\leqslant1+\lfloor k_0(B)^2/4\rfloor\).
\end{theorem}

\begin{theorem}[Brauer's Problem~21]\label{thm:p21}
Let \(m\) be a positive integer. For any prime \(p\) and any
\(p\)-block \(B\) of a finite group with \(k(B)\leqslant m\),
every defect group \(D\) of \(B\) satisfies
\[
 \log_2\lvert D\rvert\leqslant2^{27}\bigl((7/3)^{m-1}-2^{m-1}\bigr).
\]
In particular, for fixed \(k(B)\) only finitely many isomorphism
classes of defect groups occur.
\end{theorem}

\subsection*{The three problems}
Brauer's Problem~21 \cite[Problem~21]{Bra63}, posed in 1963
(see also \cite[p.~189]{Kul90}), is a block-theoretic analogue of Landau's finiteness theorem: for a fixed
value of $k(B)$, are there only finitely many isomorphism classes of
defect groups? K\"ulshammer settled the case of \emph{$p$-solvable
groups}, those with a normal series whose factors are $p$-groups or
$p'$-groups \cite[Theorem, p.~190]{Kul90}. For a set $\pi$ of primes,
a \emph{$\pi$-separable group} has a normal series whose factors have orders
divisible only by primes in $\pi$ or only by primes outside $\pi$, and a
\emph{$\pi$-block} is a minimal nonempty subset of $\operatorname{Irr}(G)$
that is a union of $r$-blocks for every $r\in\pi$
\cite[\S2 and Definition~2.1]{Sam19}. Sambale obtained the corresponding
finiteness result for $\pi$-blocks of $\pi$-separable groups \cite[Theorem~A]{Sam19}. Zeng and Zhang
gave a quadratic bound for normal abelian defect with cyclic inertial
quotient (see \cite[p.~8]{Sambale} for the terminology)
\cite[Theorem~1.1(1)]{ZZ01}. The Alperin--McKay conjecture predicts
$k_0(B)=k_0(b)$ for the \emph{Brauer correspondent} $b$ of $B$ in $N_G(D)$,
the block with defect group $D$ inducing $B$ by Brauer correspondence
\cite[Chapter~15, p.~282]{IsaacsCT}, \cite[Introduction]{Ruhstorfer}. K\"ulshammer and Robinson showed that this
conjecture implies an affirmative answer \cite[Theorem, p.~208]{KR96};
hence Ruhstorfer's proof of Alperin--McKay
at $p=2$ \cite{Ruhstorfer25} settles the problem for $2$-blocks.
Moret\'o, Rizo and Schaeffer Fry solved it for \emph{principal blocks} (those
containing the trivial character) at all primes \cite[Theorem~A]{MRSF25}. In Theorem~\ref{thm:p21} we obtain an
explicit bound independent of the prime, with
$\log_2\lvert D\rvert=O((7/3)^{k(B)})$.

In 2000 H\'ethelyi and K\"ulshammer proved that a finite solvable group of
order divisible by $p$ has at least $2\sqrt{p-1}$ conjugacy classes. They
asked whether the same bound holds for $k(B)$ whenever $B$ is a $p$-block
of positive defect \cite[Remark~(ii), p.~671]{HK}. Mar\'oti proved the
class-number bound for arbitrary finite groups \cite[Theorem~1.1]{Maroti16}.
Hung and Schaeffer Fry settled the block conjecture for principal blocks \cite[Theorem~1.1]{HS}, and
Hung, Schaeffer Fry and Vallejo established the stronger bound for
height-zero characters in principal blocks \cite[Theorem~1.1]{HSV}.
Theorem~\ref{thm:hk} extends the latter result to all blocks, without
assuming the general Alperin--McKay conjecture or the numerical blockwise
Alperin weight conjecture (see \cite[p.~334]{MartinezRizoRossi},
\cite[Chapter~2]{Sambale}). Moreover, by Brauer's height-zero theorem
\cite{MNST,Ruhstorfer25}, a block with nonabelian defect groups has at
least one character of positive height. In that case our bound gives
$k(B)\geqslant\lceil2\sqrt{p-1}\rceil+1$. Equality in the original
real-valued lower bound is attained, for instance, by the principal block
of $C_p\rtimes C_a$ with faithful action when $p-1=a^2$, by the
cyclic-defect formula.

Navarro \cite[Problem~2.5, p.~179]{NavarroSolvable} formulated a
character-count problem for \emph{coprime linear actions}, namely actions
of finite groups of order prime to the characteristic of the vector space,
and explained its connection with the block inequality under the Alperin--McKay conjecture.
The block-theoretic application requires $W\ne1$, a hypothesis not
stated explicitly in the problem. If $W=1$, centrality of $O_{p'}(G)$
would give $G=Z$, and only one irreducible character would lie over
$\lambda$. In the case $Z=1$, Mar\'oti's theorem gives the asserted bound
since $p\mid\lvert G\rvert$. The difficulty is to obtain a lower bound
for characters lying over an individual character of $Z$, rather than
for the whole group. Theorem~\ref{thm:navarro} does this for every such
character. For odd $p$, the preprint of Keller and Yang
\cite[Theorem~1.1 and Corollary~1.2]{KellerYang26} treats solvable $H$
and blocks of solvable groups, respectively.

The first version of this paper established the ordinary character bound
for $p\geqslant14401$ and gave a uniform defect-group bound. The second
version \cite[versions~1 and~2]{FanP21} incorporated the solution of
Navarro's problem from our preprint \cite[Theorems~1 and~2]{FanNavHK},
which also derived the ordinary character bound from the numerical
blockwise Alperin weight conjecture. The second version proved the
ordinary bound unconditionally for every prime. The present version
strengthens that bound to height zero and improves the defect-group
estimate.

\subsection*{Outline of the proofs}
In the proof of Theorem~\ref{thm:navarro}, Clifford theory expresses the
required number as a sum of character counts for central extensions of
stabilizers in a coprime linear action, with a prescribed irreducible character
of the central kernel. The bound must be uniform in the extension and that character.
Proposition~\ref{aff-lem:primitive} reduces this assertion to faithful
irreducible actions preserving no nontrivial direct-sum decomposition.
We prove the resulting bound in Section~\ref{sec:affine-bound}.

Reynolds' description of blocks with normal defect groups then gives the
height-zero bound for those blocks. To treat arbitrary blocks, Sections~\ref{sec:block-prelims}--\ref{sec:remaining}
reduce a minimal counterexample to blocks of \emph{components} (subnormal
perfect subgroups with nonabelian simple central quotient). For
nonabelian defect, height-zero characters on a component are separated
by their degrees. The remaining case has elementary abelian defect,
so that all characters have height zero. Sections~\ref{aux:methods}--\ref{sec:defect-tori}
use Brauer's character-count formula \cite[Theorem~1.35]{Sambale} to combine counts of Brauer characters
with orbits on the defect group. In Sections~\ref{aux:levi-geometric}--\ref{aux:classical},
equivalence of module categories (\emph{Morita equivalence}; \cite[p.~8]{Sambale}) reduces the remaining cases to
quasi-isolated elements (see \cite[\S1.B]{Bonnafe}), for which we complete
the character counts.

Finally, the height-zero estimate gives an upper bound on the prime in terms of $k(B)$.
In Section~\ref{sec:fixed-prime}, we use induction on that character count
to bound the order of the defect group. The main step is to control the
order of a minimal normal $p$-subgroup using its nonzero orbits, the defect
of a block of the quotient group and the action on the Brauer characters of its
centralizer. This gives the uniform estimate in Theorem~\ref{thm:p21}.

\subsection*{Notation}
For a vector space \(V\) and a multiplicatively written group \(H\), put
\(V^\#:=V\setminus\{0\}\) and \(H^\#:=H\setminus\{1\}\).
For a statement $P$, write $\mathbf1_P$ for $1$ if $P$ holds and $0$ otherwise.

\section{Projective character counts and Navarro's problem}\label{sec:affine-bound}

For a finite group \(J\) and a field \(F\), a \emph{factor set} is a map
\(\alpha:J\times J\to F^\times\) satisfying
\[
 \alpha(x,y)\alpha(xy,z)=\alpha(y,z)\alpha(x,yz)
 \qquad(x,y,z\in J).
\]
The \emph{twisted group algebra} \(F^\alpha[J]\) has basis
\(\{u_x\mid x\in J\}\) and multiplication \(u_xu_y=\alpha(x,y)u_{xy}\).

A \emph{projective representation} of $J$ of degree $d$ over $F$ is a
homomorphism $J\to\operatorname{PGL}_d(F)$; it is faithful if the
homomorphism is injective. In particular, a simple module of $F^\alpha[J]$
gives a projective representation by letting the algebra's basis units
$u_x$ act on the module and taking their images modulo scalar matrices.
For a complex factor set \(\beta\) on \(J\), let \(k_\beta(J)\)
denote the number of isomorphism classes of simple
\(\mathbb C^\beta[J]\)-modules. Let \(H\) act linearly on a nonzero
finite \(\mathbb F_q\)-space \(V\), let \(\alpha\) be a complex
factor set on \(H\), and write \(H_v\) for the stabilizer of \(v\in V\). Put
\[
 K_\alpha(V,H):=\sum_{v\in V/H} k_{\alpha\vert_{H_v}}(H_v),
\]
where \(V/H\) denotes a set of orbit representatives. Conjugation
by the unit indexed by \(h\in H\) in \(\mathbb C^\alpha[H]\)
identifies the twisted subalgebras for \(H_v\) and \(H_{hv}\).
Thus the sum is independent of the choice of orbit representatives.

\begin{theorem}[Affine character bound]\label{aff-lem:affine}
If \(q=p\) is prime and \(H\) has order prime to \(p\), then
\(K_\alpha(V,H)\geqslant2\sqrt{p-1}\).
\end{theorem}

\subsection{Characters over a character of the center}\label{sec:navarro-bridge}

For a finite group $J$ and a central subgroup $Z$, a character
$\chi\in\operatorname{Irr}(J)$ lies over $\lambda\in\operatorname{Irr}(Z)$ precisely when
$\chi|_Z=\chi(1)\lambda$. We call $\lambda$ its \emph{central character}
on $Z$.
Suppose \(A\) acts on a nontrivial elementary abelian \(p\)-group \(W\)
and \(\pi:J\to A\) is a central extension of finite groups with kernel \(Z\).
Let \(J\) act on \(W\) through \(\pi\), and take \(\lambda\in\operatorname{Irr}(Z)\). A section \(s:A\to J\)
with \(s(1)=1\) gives the factor set
\[
 \alpha(a,b):=\lambda\bigl(s(a)s(b)s(ab)^{-1}\bigr).
\]
Fix a primitive \(p\)-th root of unity \(\zeta\). The map
\(\eta\mapsto(w\mapsto\zeta^{\eta(w)})\) is an \(A\)-equivariant bijection
from \(W^*:=\operatorname{Hom}_{\mathbb F_p}(W,\mathbb F_p)\),
with the action \((a\eta)(w)=\eta(a^{-1}w)\), to \(\operatorname{Irr}(W)\).
For \(\psi\in\operatorname{Irr}(W)\), let \(A_\psi\)
be its stabilizer in \(A\). The stabilizer of \(\psi\) in \(W\rtimes J\), called
its \emph{inertia group}, is \(W\rtimes\pi^{-1}(A_\psi)\). Extend \(\psi\) to this
group by requiring the extension to be trivial on
\(\pi^{-1}(A_\psi)\). Tensoring with this extension identifies
the irreducible characters of the inertia group lying over both \(\psi\) and
\(\lambda\) with those of \(\pi^{-1}(A_\psi)\) lying over \(\lambda\).
In the latter representations the operators for \(s(a)\) multiply
with factor set \(\alpha\vert_{A_\psi}\), so their number is
\(k_{\alpha\vert_{A_\psi}}(A_\psi)\). For each representative \(\psi\) of
an \(A\)-orbit on \(\operatorname{Irr}(W)\), the \emph{Clifford correspondence}
identifies the irreducible characters of its inertia group over \(\psi\)
with the irreducible characters of \(W\rtimes J\) over \(\psi\), by
induction \cite[Theorem~6.11]{IsaacsCT}. Summing over the orbits gives
\begin{equation}\label{eq:navarro-sector}
 \lvert\operatorname{Irr}(W\rtimes J\mid\lambda)\rvert
 =K_\alpha(W^*,A).
\end{equation}

\begin{proof}[Proof of Theorem~\ref{thm:navarro}]
Let \(N\) be the kernel of the action of \(H\) on \(W\).
It is normal in \(H\) and commutes with \(W\), so it is a
normal \(p'\)-subgroup of \(G\). Conversely, \(Z\) commutes
with \(W\), and \(C_G(W)=W\times N\). Since \(Z\) has order
prime to \(p\), its projection to \(W\) is trivial. Hence
\(Z=N\). Apply \eqref{eq:navarro-sector} to \(J=H\) and
\(A=H/Z\). The dual \(W^*\) is nonzero, so
Theorem~\ref{aff-lem:affine} gives the required inequality.
\end{proof}

Suppose now \(p\nmid\lvert H\rvert\), where \(p\) is the characteristic of \(\mathbb F_q\).
Choose \(c:H\to\mathbb C^\times\) with
\(c(x)^{\lvert H\rvert}=\prod_{z\in H}\alpha(x,z)\) and \(c(1)=\alpha(1,1)\). Multiplying the factor set identity over \(z\)
shows that \(\alpha(x,y)c(xy)/(c(x)c(y))\) takes values in the
\(\lvert H\rvert\)-th roots of unity and is normalized (its values at
\((1,x)\) and \((x,1)\) are \(1\)). Rescaling
the basis by \(c(x)^{-1}\) leaves all counts unchanged, so we use this
representative for \(\alpha\). The resulting central
\(p'\)-extension \(\widehat H\) has cyclic kernel \(Z_0\) with
a faithful character \(\lambda\) that realizes \(\alpha\).
Apply \eqref{eq:navarro-sector} with \(W=V^*=\operatorname{Hom}_{\mathbb F_p}(V,\mathbb F_p)\)
and identify \(W^*\) with \(V\) to get
\begin{equation}\label{aff-eq:sector}
 K_\alpha(V,H)=
 \lvert\operatorname{Irr}(V^*\rtimes\widehat H\mid\lambda)\rvert.
\end{equation}
Equivalently, this is the number of simple modules for the
factor set on \(V^*\rtimes H\) obtained by \emph{inflation} of \(\alpha\), that is, by pullback along the projection onto \(H\).

\subsection{Structure of primitive linear groups}\label{sec:linear}

We shall use the following description also in Section~\ref{sec:fixed-prime}.
Suppose $H\leq\operatorname{GL}_F(V)$ acts \emph{primitively}
over a finite field $F$, that is, $V$ is irreducible and there is no
nontrivial direct-sum decomposition of $V$ whose summands are permuted by $H$. As in \cite[proof of Theorem~9.1]{GMP17}, choose
an $H$-normalized subfield $K\supseteq F$ of $\operatorname{End}_F(V)$
of maximal degree. Put $Z=K^\times$, $G=HZ$,
$G_0=C_G(K)$ and $n=\dim_K V$. Then $[G:G_0]\leqslant[K:F]$.

Let $M/Z$ be the \emph{socle} of $G_0/Z$, the product of its minimal
nontrivial normal subgroups. The \emph{Jacobson radical} of the finite-dimensional
algebra $K[M]$ generated by $M$ over $K$ is its largest nilpotent ideal.
As $M\triangleleft G$, this ideal is $G$-stable and annihilates $V$ by
irreducibility. The primitive central idempotents of $K[M]$
would give a decomposition of $V$ with summands permuted by $H$ if there
were more than one.
Thus the center of $K[M]$ is a field, equal to $K$ by maximality. Hence $K[M]$ is
\emph{central simple} over $K$, that is, it has center $K$ and no nonzero proper
two-sided ideals, and $Z(M)=Z$. Now $C_{G_0}(M)/Z$ is normal in $G_0/Z$ and intersects
its socle trivially, so $C_{G_0}(M)=Z$.

In the socle, a direct product of simple groups, the elementary abelian Sylow $r$-subgroup
of its center lifts to a nilpotent group $ZR$ with Sylow
$r$-subgroup $R$, and each nonabelian factor lifts to $ZQ$ with
$Q$ the last term of its derived series, \emph{quasisimple} since it is
perfect with nonabelian simple central quotient.
These factors commute pairwise since cross commutators are central
and vanish by coprimality or perfection. Thus $Z(R)\leq Z$ and
the commutator pairing on $R/Z(R)$ is symplectic with values in
the order-$r$ subgroup of $Z$. Write $\lvert R/Z(R)\rvert=r^{2u}$.
Automorphisms fixing $Z(R)$ pointwise preserve the symplectic pairing,
and the kernel of their action on $R/Z(R)$ consists of inner automorphisms,
since the pairing realizes every homomorphism $R/Z(R)\to Z(R)$.

The commuting factor algebras are central simple over $K$ since
their centers lie in $Z(K[M])=K$ and their Jacobson radicals generate nilpotent
ideals of $K[M]$. Multiplication identifies their tensor product with
$K[M]$ by simplicity. Thus their matrix sizes $m_i\geqslant2$ satisfy
$d:=\prod_i m_i\mid n$. Coset representatives of $Z(R)$ span $K[R]$
and have distinct conjugation eigencharacters, so form a basis,
giving matrix size $r^u$.

The subgroup of $G_0$ stabilizing each of the $s$ factors has index at most $s!$.
By Skolem--Noether its quotient by $Z$ embeds in
$\prod_i\operatorname{PGL}_{m_i}(K)$ since $C_{G_0}(M)=Z$.
For $Q$ the projection embeds in $\operatorname{Aut}(Q/Z(Q))$
by perfection. For $R$ its order divides
$r^{2u}\lvert\operatorname{Sp}_{2u}(r)\rvert$. Each factor acts by inner automorphisms on its algebra
and trivially on the others. Permutations preserve type and degree.
As $G_0=(H\cap G_0)Z$, each perfect $Q$ lies in $H\cap G_0$.
Intersecting its subnormal series with $H\cap G_0\triangleleft H$
shows that $Q$ is a component of $H$.

\paragraph{Restriction of simple modules.}
Let $I\leq J$ have index $d$. For any factor set on $J$, the number
of simple modules of the twisted group algebra of $I$ with the
restricted factor set is at most $d$ times the corresponding number
for $J$. Indeed, for each simple module $W$ of the subgroup algebra,
choose a simple quotient $L$ of its induced module. Frobenius
reciprocity embeds $W$ in the restriction of $L$, and
$\dim W\geqslant\dim L/d$. For a fixed $L$, the pairwise nonisomorphic modules $W$ embed as a direct
sum in the restriction of $L$. Thus each $L$ accounts for at most
$d$ choices of $W$. The same argument applies to modules affording a prescribed
character of a central subgroup contained in $I$.

\subsection{Reduction to primitive actions}\label{aff-sec:prelim}
Fix a factor set $\alpha$ on $H$ and write $r(J)=k_{\alpha\vert_J}(J)$
for $J\leq H$. Let $o(H,V)$ be the number of $H$-orbits on
$V\setminus\{0\}$. The zero orbit contributes $r(H)$. Each nonzero orbit contributes
at least one and has length at most $\lvert H\rvert$. Thus
\begin{equation}\label{aff-eq:orbit}
 K_\alpha(V,H)\geqslant r(H)+o(H,V),\qquad
 o(H,V)\geqslant\left\lceil\frac{\lvert V\rvert-1}{\lvert H\rvert}\right\rceil.
\end{equation}

The sum of the squares of the dimensions of the simple modules of
$\mathbb C^\alpha[H]$ is $\lvert H\rvert$. If there is one such module, this order
is a square; if there are two, it is twice a square, since the two
dimensions are equal by \cite[Theorem~A, p.~5]{Higgs2}.

For $J\leq H$ we have
\begin{equation}\label{aff-eq:restriction}
 r(J)\leqslant [H:J]r(H),\qquad
 K_{\alpha\vert_J}(V,J)\leqslant [H:J]K_\alpha(V,H).
\end{equation}
Apply the restriction estimate in
Subsection~\ref{sec:linear} to the twisted group algebras and
to the modules over the prescribed central character in
\eqref{aff-eq:sector}, respectively.

\begin{proposition}[Primitive reduction for projective character counts]\label{aff-lem:primitive}
Let a finite group \(H\) of order prime to \(q\) act linearly on a nonzero
finite \(\mathbb F_q\)-space \(V\). For each complex factor set \(\alpha\)
on \(H\), there are a subquotient \(L\) of \(H\), a faithful primitive
\(\mathbb F_q L\)-module \(U\) with \(0<\dim U\leqslant\dim V\), and a complex
factor set \(\beta\) on \(L\) such that \(K_\beta(U,L)\leqslant K_\alpha(V,H)\).
\end{proposition}
\begin{proof}
Let \(N\) be the kernel of the action on \(V\). In the extension of
\eqref{aff-eq:sector}, choose an irreducible character \(\theta\) of
the preimage \(\widehat N\) over \(\lambda\). Let \(\widehat I\) be its
inertia group in \(\widehat H\), with image \(I\leq H\).
Since \(\widehat N\) centralizes \(V^*\), a projective extension of
\(\theta\) to \(\widehat I\) inflates to \(V^*\rtimes\widehat I\).
The corresponding obstruction factor set on \(V^*\rtimes(I/N)\)
is inflated from \(I/N\). Clifford theory counts the characters
over the orbit of \(\theta\) by \(K_\gamma(V,I/N)\), for
a factor set \(\gamma\) on \(I/N\). This contribution is at most
\(K_\alpha(V,H)\), and \(I/N\) acts faithfully.

We may therefore assume the action is faithful. A primitive action
already gives the conclusion. If the action is reducible, Maschke's
theorem gives a direct-sum decomposition; if it is irreducible but
imprimitive, use a decomposition permuted by $H$. In either case we obtain
\(V=U_1\oplus\cdots\oplus U_s\) with \(s>1\) nonzero
\(\mathbb F_q\)-subspaces permuted by \(H\). Sum \(r(H_{v,i})\) over the \(H\)-orbits of pairs
\((v,i)\), where \(H_{v,i}\) stabilizes both \(v\) and \(i\).
Over the orbit of \(v\), \eqref{aff-eq:restriction} bounds the sum
by \(s r(H_v)\), since the indices \([H_v:H_{v,i}]\) are the
lengths of the \(H_v\)-orbits on the \(s\) indices.

The equivariant map \((v,i)\mapsto(v-v_i,i)\), with \(v_i\) the
\(i\)-th component of \(v\), has image the pairs \((u,i)\) with \(u_i=0\).
Over each orbit in the image, the contribution is
\(K_{\alpha\vert_R}(U_i,R)\), where \(R=H_{u,i}\) acts on the fiber
\(u+U_i\). There are at least \(s\) image orbits, distinguished by
the possible numbers \(0,\ldots,s-1\) of nonzero components of \(u\).
The total is at most \(sK_\alpha(V,H)\), so some such action has
a sum at most \(K_\alpha(V,H)\). Induction on dimension applied to
that action proves the proposition.
\end{proof}

\subsection{Scalar subgroups and actions of dimension at most two}\label{aff-aux:affine-two}
For $q$ a power of $p$ and $H\leq\operatorname{GL}_d(q)$, put
$T:=H\cap\mathbb F_q^\times$, $t:=\lvert T\rvert$, $C:=H/T$ and
$N_d(q):=1+q+\cdots+q^{d-1}$. The group $C$ is the image of $H$ in $\operatorname{PGL}_d(q)$.
The preimage of $T$ in $\widehat H$ is abelian, being a central extension
of a cyclic group. The $t$ extensions of $\lambda$ to this preimage
differ by characters of $T$. Since conjugation acts trivially on $T$,
it induces a homomorphism $\tau:C\to\operatorname{Irr}(T)$. Put $a=\lvert\operatorname{im}\tau\rvert$ and
$L=\ker\tau$. Then $a$ divides both $t$ and $\lvert C/C'\rvert$.
The set of extensions has $t/a$ orbits, each with stabilizer
$L$ in $C$, so Clifford theory gives
\begin{equation}\label{aff-eq:scalar}
 r(H)=\sum_{i=1}^{t/a}k_{\gamma_i}(L)
\end{equation}
for some factor sets $\gamma_i$ of $L$. In particular, if $k_\gamma(L)\geqslant b$ for every factor set $\gamma$ of $L$, then
\[
 K_\alpha(V,H)\geqslant \frac{bt}{a}+\frac{q^d-1}{t\lvert C\rvert}
 \geqslant 2\sqrt{\frac{b(q^d-1)}{a\lvert C\rvert}}.
\]
It follows that the stronger bound $2\sqrt{q-1}$ holds whenever
\begin{equation}\label{aff-eq:sieve}
 a\lvert C\rvert\leqslant b N_d(q).
\end{equation}
A twisted group algebra of a cyclic group over $\mathbb C$ is
isomorphic to its ordinary group algebra by rescaling the basis
unit for a generator. In particular, its simple modules are one-dimensional.

An action on a vector space $V$ over $\mathbb F_q$ is \emph{semilinear} if
each group element acts by an additive bijection $g$ such that
$g(av)=\sigma_g(a)g(v)$ for all $a\in\mathbb F_q$ and $v\in V$, for
some field automorphism $\sigma_g$ of $\mathbb F_q$.

\begin{lemma}\label{aff-lem:degree2}
Let $q=p^e$ and let a $p'$-group $H$ act on $V=\mathbb F_q^d$ with
$1\leqslant d\leqslant2$. If the action is $\mathbb F_q$-linear, then
$K_\alpha(V,H)\geqslant2\sqrt{q-1}$. If it is semilinear over
$\mathbb F_q$, then $K_\alpha(V,H)\geqslant2\sqrt{p-1}$ for the
action on the underlying $\mathbb F_p$-space.
\end{lemma}
\begin{proof}
The assertion for $q=2$ follows from the zero orbit and a nonzero orbit. For a subgroup $H$ of the relative semilinear group $\mathbb F_{q^n}^\times\rtimes\operatorname{Gal}(\mathbb F_{q^n}/\mathbb F_q)$ put $T=H\cap\mathbb F_{q^n}^\times$, $t=\lvert T\rvert$. Since $r(T)=t$ and $[H:T]\leqslant n$, \eqref{aff-eq:orbit} and \eqref{aff-eq:restriction} give
\[
 K_\alpha(V,H)\geqslant\frac{t}{n}+\frac{q^n-1}{nt}
 \geqslant\frac{2\sqrt{q^n-1}}{n}\geqslant2\sqrt{q-1}.
\]
The last inequality uses $N_n(q)\geqslant n^2$ for $q\geqslant3$, which follows by induction from $3^n\geqslant 2n+1$.

By Proposition~\ref{aff-lem:primitive} we need only consider a faithful primitive group in dimension two. Its projective image $C$ is cyclic, dihedral, $A_4$, $S_4$ or $A_5$ by the classification of finite subgroups of $\operatorname{PGL}_2$ of order prime to the characteristic \cite[Introduction and \S1]{Beauville}. If $C=1$, the action is reducible. Otherwise, for cyclic or dihedral
$C$, the inverse image of a nontrivial normal cyclic subgroup
is abelian and contains a nonscalar \emph{semisimple} matrix $g$ (diagonalizable over the algebraic closure).
This subgroup therefore generates $\mathbb F_q[g]$, the centralizer of
$g$ in the matrix algebra. Since the subgroup is normal in $H$, the algebra is normalized by $H$. If the algebra is split, $H$
permutes the two eigenspaces, contrary to primitivity. Otherwise
it is a quadratic field, giving the semilinear case above.

Over a splitting field of characteristic prime to the group order,
the number of simple modules of a twisted group algebra is the
dimension of its center. On each ordinary conjugacy class the
coefficients of a central element are determined by the coefficient
of a representative. This coefficient can be nonzero exactly when
a lift of the representative commutes with the preimage of its centralizer. A class with this property is called
\emph{$\alpha$-regular} and contributes one central basis element.
In particular, an element with cyclic centralizer is $\alpha$-regular.
The two classes of elements of order three in $A_4$, the classes of
elements of orders three and four in $S_4$, and the class of elements
of order three and the two classes of elements of order five in $A_5$,
together with the identity class, give the bounds $b=3,3,4$,
respectively. If $a=1$, \eqref{aff-eq:sieve}
applies for $q\geqslant\lvert C\rvert/b-1$. For smaller $q$,
we have $r(H)\geqslant bt\geqslant2b>2\sqrt{q-1}$, since
$q-1<\lvert C\rvert/b-2\leqslant b^2$ and $t$ is even.
If $t$ were odd, a Klein four subgroup of $C$ would lift by
Schur--Zassenhaus to a Klein four subgroup of $H$, whose simultaneous
diagonalization gives projective image of order at most two.

For $a>1$, choose a cyclic subgroup $\langle c\rangle$ of prime order
$r$ that is maximal among cyclic subgroups of $C$ and on which $\tau$
is nontrivial.
Choose $g\in H$ mapping to $c$. Any lift of $g$ to the central extension
commutes with its $r$-th power, so $\tau(c)(g^r)=1$ and $g^r\in T^r$.
Rescale to $g^r=1$. Since $r\mid t$, its two eigenlines are defined over $\mathbb F_q$.
In a basis adapted to either eigenline, the stabilizer in
$\operatorname{PGL}_2(q)$ consists of upper triangular classes. The ratio
of their diagonal entries defines a homomorphism to $\mathbb F_q^\times$
with a $p$-group kernel. Its restriction to the stabilizer in $C$ is
injective, so that stabilizer is cyclic and hence equals $\langle c\rangle$
by maximality.
If there are $s$ conjugates of $\langle c\rangle$, they fix
disjoint pairs of lines, giving $2sr/\lvert C\rvert$ line orbits. On either eigenline the stabilizer
$\langle T,g\rangle$ acts through scalars of order $t$ because the
eigenvalues of $g$ belong to $T$. The kernel is cyclic of order $r$.
Thus each such line orbit contributes $r(q-1)/t$.
For $A_4$ take $(a,r,s)=(3,3,4)$ from the 3-cycles, and for $S_4$ take $(2,2,6)$ from the transpositions. In both cases $2sr^2\geqslant a\lvert C\rvert$,
so $r(H)\geqslant t/a$ and the arithmetic--geometric mean inequality suffice. For $A_5$, perfection gives $a=1$.

For the semilinear assertion, restrict to $H_0=H\cap\operatorname{GL}_d(q)$, whose index is at most $e$. By \eqref{aff-eq:restriction} the bound is at least $2\sqrt{q-1}/e\geqslant2\sqrt{p-1}$ for $p\geqslant3$. At $p=2$ the zero and nonzero orbits suffice.
\end{proof}

\subsection{Orbit estimates for primitive coprime groups}\label{aff-sec:structure}
Let $p\geqslant11$ and let $H$ act faithfully and primitively
on the $\mathbb F_p$-space $V$. Use the decomposition in
Subsection~\ref{sec:linear}, with $q=p^e=\lvert K\rvert$,
$n=\dim_K V$ and $d=\prod_i m_i$. Let $P$ be the index
in $G_0$ of the subgroup stabilizing every factor. Then $P\leqslant s!$,
and $P=1$ if $s=2$ and the factors differ in type or degree.
For degree two the image in $\operatorname{PGL}_2(q)$
has order at most $60$ for a quasisimple factor by the projective
classification, and at most $24$ for a factor $R$ by the
symplectic bound in Subsection~\ref{sec:linear}.

For a quasisimple factor $Q$, the image $A$ in
$\operatorname{PGL}_{m_i}(q)$ satisfies $S\leq A\leq
\operatorname{Aut}(S)$ for $S=Q/Z(Q)$.
Its inverse image in $\operatorname{GL}_{m_i}(q)$ has $p'$-order.
By \cite[Theorem~15.13]{IsaacsCT}, reduction gives a bijection between the
ordinary and Brauer irreducible characters of this $p'$-group. The
corresponding complex representation has the same degree and scalar
kernel: the eigenvalues of each element correspond under the bijection
between roots of unity of order prime to $p$ in the two characteristics. The same
correspondence on the inverse image of $S$ preserves irreducibility
there. Thus $A$ has a faithful complex projective representation of
degree $m_i$. If $M_i$ bounds the order of the $i$-th image, then
\begin{equation}\label{aff-eq:structureorbit}
 o(H,V)\geqslant\frac{N_n(q)}{eP\prod_i M_i}\geqslant\frac{N_d(q)}{eP\prod_i M_i}.
\end{equation}
If $s=0$, then $Z=G_0$ and $d=1$. If $d\leqslant2$, Lemma~\ref{aff-lem:degree2} applies when $n=d$. When $n>d$, use $N_n(q)/e\geqslant(q+1)/e\geqslant p$ for $d=1$, and $N_n(q)/(60e)>p^3/60>2\sqrt{p-1}$ for $d=2$ (then $n\geqslant4$). Hence we may assume $d\geqslant3$.

As noted in Subsection~\ref{sec:linear}, every quasisimple factor
is a component of $H$. When $e=1$, we have $G_0=G$ and
$H/(H\cap Z)\cong G/Z$.
The projective image of $H$ therefore contains the image of each
factor acting trivially on the other factor algebras. For the scalar estimate \eqref{aff-eq:sieve} in this case, it suffices to prove $a\lvert C\rvert\leqslant bN_d(p)$, since $n\geqslant d$.

Put $M(r,u):=r^{2u}\lvert\operatorname{Sp}_{2u}(r)\rvert$. For $m=r^u\geqslant16$,
\begin{equation}\label{aff-eq:highsymp}
 M(r,u)<m^{2\log_2m+3}<11^{m-2}.
\end{equation}
The first inequality follows from the symplectic group order. For the second put $x=\log_2m\geqslant4$, use $2^x\geqslant x^2$ and $\log_2 11>10/3$ to obtain $(2^x-2)\log_2 11>2x^2+3x$. The first inequality holds for every $m\geqslant2$. For a product of
factors $R$, adding the logarithms and using
$\sum_i(\log_2m_i)^2\leqslant(\log_2 d)^2$ gives the same bound
$11^{d-2}$ when $d\geqslant16$.

\subsection{Primitive groups with no quasisimple factor}\label{aff-sec:nilpotent}
\begin{lemma}\label{aff-lem:nilpotent}
With the notation of Subsection~\ref{aff-sec:structure}, suppose $p\geqslant11$ and there are no quasisimple factors. Then $K_\alpha(V,H)\geqslant2\sqrt{p-1}$.
\end{lemma}
\begin{proof}
Put $d=\prod_r r^{u_r}$ and $M=\prod_r M(r,u_r)$. The factors correspond to distinct primes, so there is no permutation of factors. Write $n=dm$. By \eqref{aff-eq:structureorbit} we have $o(H,V)\geqslant N_{dm}(q)/(eM)$.
The cases $d\leqslant2$ have been treated in Subsection~\ref{aff-sec:structure}. The bound $M<11^d$ follows from \eqref{aff-eq:highsymp} and the values
\[
\begin{array}{c|rrrrrrr}
 j=r^u&2&3&4&5&7&8&9\\\hline
 M(r,u)&24&216&11520&3000&16464&92897280&4199040
\end{array}.
\]
For $j=11,13$ use $M(r,1)<r^5$, and for products use $\sum_r r^{u_r}\leqslant d$. If $m\geqslant2$, it follows that $o(H,V)>q^{d-1}/e\geqslant p$. We may assume $m=1$. For $d\geqslant16$, \eqref{aff-eq:highsymp} gives $M<11^{d-2}$. The products of distinct prime powers below $16$ are $6,10,12,14,15$, and the displayed values give the same inequality, as they do for the prime powers $7,9,11,13$. Hence $o(H,V)>q/e\geqslant p$ in these degrees. In degree five, $N_5(11)>5\cdot3000$ and $13^4/3000>2\sqrt{12}$, and $p^4/\sqrt{p-1}$ is increasing. This suffices for $e=1$. In degrees $3,4,5,8$ with $e\geqslant2$, use $o(H,V)>p^{2(d-1)}/(2M)$, which exceeds $2\sqrt{p-1}$: for $d\geqslant4$ use $M<11^d$, and for $d=3$ use $M=216$. It remains to treat degrees $3,4,8$ over the prime field.

Write $C=H/T$, $T=H\cap Z$, with $t,a,L$ as in \eqref{aff-eq:scalar}. Put $A_r=R/Z(R)$ for
the unique factor $R$ in this case. Since $e=1$, we identify $C$ with $G/Z$, which contains $A_r$. Its quotient $U=C/A_r$ embeds in $\operatorname{Sp}_{2u_r}(r)$, and $\lvert C\rvert=r^{2u_r}\lvert U\rvert$. The restriction of $\tau$ to $A_r$ is $U$-invariant.

For $r=2$, the commutator forces $t$ even. If
$4\nmid t$, the square map into $T/T^2$ is a
nondegenerate quadratic form on $A_2$ (its polar form
is the commutator, with $-1\notin T^2$).
Thus $U$ is orthogonal.
The restrictions on the sums of squares of simple-module dimensions
give $b\geqslant3$ whenever
$\lvert L\rvert$ has odd valuation at an odd prime.

In degree eight, if $U$ is proper in $\operatorname{Sp}_6(2)$, its
index is at least 28 \cite[Table~1]{ChikamaiMooriRodrigues}, giving
$o(H,V)>28p^7/M>p/2$. Together with the zero orbit this suffices at
$p\geqslant11$, since $1+p/2\geqslant2\sqrt{p-1}$ there.
For $p=11$, the quadratic form on $A_2$ makes $U$ proper, since
$4\nmid t$. If $U=\operatorname{Sp}_6(2)$ and $p\geqslant13$,
then $[U,A_2]=A_2$ and $U$ is perfect,
so $a=1$. Since $v_5(M)=1$, we have $b\geqslant3$, and
$M=92897280<3N_8(13)$.

In degrees three and four put $u=\lvert U\rvert $, so $\lvert C\rvert =d^2u$.
The commutator form forces $r\mid t$, since multiplying
representatives by scalars does not change their commutators.

If $d=3$, then $p\equiv1\pmod3$ and $U\leq \operatorname{SL}_2(3)$.
For even $u$, the element $-I$ forces $\tau(A_3)=1$, so $a\mid u$
and $a\leqslant6$. The group $\operatorname{SL}_2(3)=Q_8\rtimes C_3$
has no subgroup of order twelve, and for $u=24$ its abelianization
gives $a\mid3$. In the latter case $a\lvert C\rvert /b\leqslant324$, since
$a=3$ gives $\lvert L\rvert =72$ and $b\geqslant2$.
For $u\leqslant6$ even we have $a\lvert C\rvert \leqslant324$, and for $u=8$
we have $a\leqslant4$. For odd $u\leqslant3$, we have $a\leqslant3u$.
Thus \eqref{aff-eq:sieve} applies for $p\geqslant19$.

If $d=4$, then $U\leq\operatorname{Sp}_4(2)=S_6$. The nonzero
vectors in the even-weight subspace modulo the constants correspond
to pairs of letters. If $\tau(A_2)\ne1$, its invariant nonzero
functional forces $U$ into a pair stabilizer $S_2\times S_4$.
Then $u\leqslant48$ and $a\leqslant12$, since
$\lvert\tau(A_2)\rvert=2$ and the cyclic quotient
$\operatorname{im}\tau/\tau(A_2)$ of $U$ has order at most six.
If $\tau(A_2)=1$, then $a\mid u$ and $a\leqslant6$.
When $U$ does not contain $A_6$, its order is at most $120$
by the minimal index six in $A_6$. Hence $a\lvert C\rvert \leqslant11520$.
If $u=120$, the action of $S_6$ on the six cosets of $U$ is faithful,
since a nontrivial kernel contains $A_6$. Thus $U\cong S_5$ and
$a\mid2$. If $u=48$ and $a=12$, then $\tau(A_2)\ne1$, so
$U=S_2\times S_4$. Its abelianization has exponent two, which
would give $a\leqslant4$.
When $A_6\leq U$, orthogonality for $4\nmid t$ is impossible
(the orthogonal orders are $72$ and $120$), $a\mid2$ and $b\geqslant3$.
Then $a\lvert C\rvert /b\leqslant7680$. Thus \eqref{aff-eq:sieve} applies
for $p\geqslant23$.

In the remaining cases put $N=p^d-1$, $M=td^2u$ and
$h=\lceil2\sqrt{p-1}\rceil-1-bt/a$. Take $b=1$ when $d^2u/a$
is a square, $b=2$ when it is twice a square and $b=3$ otherwise,
by the restrictions on sums of squares above. In a counterexample
there are at most $h$ nonzero orbits, so $N$ is a sum of at most $h$
divisors of $M=\lvert H\rvert$. In particular, $N\leqslant hM$.
The possible parameters in this inequality satisfy $t\mid p-1$ with
$r\mid t$ and $a\mid\gcd(t,d^2u)$. For $d=3$ take
$u\in\{1,2,3,4,6,8,24\}$ with the conditions just proved.
For $d=4$ take $u\mid720$ with $u\leqslant120$ or $u\in\{360,720\}$.
When $4\nmid t$ require $u\mid72$ or $u\mid120$.
When $5\mid u$ a five-cycle acts irreducibly on $A_2$.
Thus for $5\mid u$ or $u>48$ we have $a\mid u$ and $a\leqslant6$.
Also impose $a\mid2$ if $u=120$ or $u>120$, and exclude $a=12$
if $u=48$ as above.
For degree four, the inequality $N\leqslant hM$ fails for
$p\in\{11,13,17,19\}$. For degree three and $p=13$, it leaves
$(t,u,a)=(3,24,3),(6,24,3),(12,6,6)$, giving $(M,h)=(648,4)$
or $(1296,2)$. If $j$ of at most $h$ divisors summing to $N=2196$
are equal to $M$, then $jM\leqslant N\leqslant(h+j)M/2$.
For $(1296,2)$ the first inequality gives $j\leqslant1$ and the
second gives $N\leqslant1944$. For $(648,4)$ both inequalities
force $j=3$, and the remaining summand $252$ does not divide $648$.
\end{proof}

\subsection{The bound for primes at least 17}\label{aff-sec:large}
We continue with the notation of Subsection~\ref{aff-sec:structure}, and assume $p\geqslant17$ and $d\geqslant3$. The case without quasisimple factors is settled by Lemma~\ref{aff-lem:nilpotent}.

\subsubsection{A bound for the number of projective characters}
The \emph{layer} $E(X)$ of a finite group $X$ is the subgroup generated
by its components.

\begin{lemma}\label{aff-lem:projective-layer}
If $E(X)\ne1$, then $k_\alpha(X)\geqslant4$ for every complex factor set $\alpha$ of $X$.
\end{lemma}
\begin{proof}
Put $E=E(X)$ and $C=C_X(E)$. In a finite central extension realizing
$\alpha$, the preimages of $C$ and $E$ commute, as their cross
commutators define homomorphisms on the perfect group $E$.
The inertia group of an irreducible character of the preimage of $C$ over the
prescribed central character thus projects onto some $I\geqslant EC$.
Clifford theory gives $k_\alpha(X)\geqslant k_\gamma(I/C)$ for some
factor set $\gamma$. In $I/C\leq\operatorname{Aut}(E)$ the normal
subgroup $EC/C\cong E/Z(E)$ is a direct product of nonabelian simple
groups with trivial centralizer by perfection of $E$. Hence $I/C$
has no nontrivial solvable normal subgroup, as such a subgroup would
centralize $EC/C$.

We may therefore assume that $X$ has no nontrivial solvable normal subgroup. Let $N=S^j$ be a minimal normal subgroup with $S$ nonabelian simple,
and let $d$ be the greatest common divisor of the dimensions of the simple $\mathbb C^\alpha[X]$-modules. The last term of the derived
series of the preimage of $N$ is a normal perfect
central extension of $N$. Its kernel is a quotient of the \emph{Schur
multiplier} of $N$ (the kernel of its universal central extension),
which is the product of $j$ copies of the Schur multiplier of $S$.
If $u$ is a prime dividing $\lvert S\rvert$ but not the multiplier order,
lift any $u$-element of $N$ to this extension. Its commutators with
lifts of its centralizer in $X$ lie in the kernel and have $u$-power
order, hence vanish. Thus these elements are $\alpha$-regular and
$u\mid\lvert X\rvert/d^2$ by \cite[Lemma~3.1(b)]{HFF}.

There are at least two such primes for $S\ne A_6$, and $u=5$ for $A_6$
\cite[proof of Theorem~6.1]{HFF}. The ratio $\lvert X\rvert/d^2$
thus has an odd divisor greater than one, excluding one or two
characters by the equal-degree result \cite[Theorem~A, p.~5]{Higgs2}.
With three characters it is an odd prime square
\cite[Theorem~7.3]{HFF}, so $S=A_6$ and the ratio is $25$.
Dividing the three degrees by $d$ would express $25$ as a sum
of three positive squares, impossible by reduction modulo five.
\end{proof}

\subsubsection{Order estimates for the factors}
\begin{lemma}\label{aff-lem:orderdegree}
Let $p\geqslant17$ and $S\leq A\leq\operatorname{Aut}(S)$ with $S$ nonabelian simple of $p'$-order. Suppose $A$ has a faithful complex projective representation of degree $d\geqslant3$ that is irreducible on $S$. Except possibly for Table~\ref{aff-tab:exceptions}, either $\lvert A\rvert\leqslant p^{d-2}$ or $\lvert A\rvert<N_d(17)/6$.
\end{lemma}

We use $L_n(q)=\operatorname{PSL}_n(q)$ and
$U_n(q)=\operatorname{PSU}_n(q)$. The table gives $\lvert A\rvert\leqslant M$
and $[A:S]\leqslant f$.
\begin{table}[htbp]
\centering
\caption{Order and index bounds for the possible exceptions to Lemma~\ref{aff-lem:orderdegree}.}\label{aff-tab:exceptions}
\begin{tabular}{@{}lrrr@{}}
\toprule
$S$ & $d$ & $M$ & $f$\\
\midrule
$A_5$&3&120&2\\
$A_6$&3&360&1\\
$A_6$&4&1440&4\\
$A_7$&4&5040&2\\
$L_2(7)$&3&336&2\\
$U_4(2)$&4,5&25920&1\\
$U_4(3)$&6&6531840&2\\
$\Omega_8^+(2)$&8&350000000&2\\
$J_2$&6&1209600&2\\
\bottomrule
\end{tabular}
\end{table}

For
$A_5,A_7,L_2(7),J_2$ and for $A_6$ in degree four,
use the automorphism orders \cite[pp.~2--4, 10, and 42]{Atlas}.
For the other rows take the finite scalar preimage
$\widetilde A$ in $\operatorname{SL}_d(\mathbb C)$.
The preimage acts irreducibly, so its center is the scalar kernel.
If its action is imprimitive, its projective image has order at most
$d!$ by the summand argument below. Otherwise
\cite[Theorem~A]{CollinsPrimitive} bounds $\lvert A\rvert$ by
$360,25920,25920,6531840,350000000$ in degrees
$3,4,5,6,8$, using a rounded upper bound in degree eight.
This gives $A=S$ for $A_6$ in degree three and
$U_4(2)$ in degrees four and five. For $U_4(3)$
and $\Omega_8^+(2)$, divide the indicated upper bounds
by $3265920$ and $174182400$, respectively, and take
the integer part. Both indices are at most two, which is the only index bound used below.

\subsubsection{Proof of the order estimate}\label{aff-app:degrees}
To prove Lemma~\ref{aff-lem:orderdegree}, first suppose $d\leqslant33$
and take the finite scalar preimage of $A$ in $\operatorname{SL}_d(\mathbb C)$.
If this group acts imprimitively, the irreducibility on $S$ implies that
$S$ acts nontrivially on the summands. The permutation kernel in $A$ is
therefore trivial and $\lvert A\rvert\leqslant d!$. Otherwise
\cite[Theorem~A]{CollinsPrimitive} applies. In either case
$6\lvert A\rvert<N_d(17)$ except possibly for $d=3,4,5,6,8$.
On the range \(9\leqslant d\leqslant33\), the successive ratios of
\((d+1)!/17^{d-1}\) are increasing, so it suffices to check the
endpoints. The exceptional bounds from Collins' theorem at
\(d=9,12\) also satisfy the comparison.
We handle the remaining degrees and $d\geqslant34$ below.

For $S=A_n$ with $n\geqslant8$, we have $n<p$ and $d\geqslant n-1$:
apply \cite[Corollary~3.2]{Zarhin02} to the scalar preimage of $S$.
Then $n!\leqslant p^{n-3}$ by induction from $8!<17^5$.
For $A_5,A_6,A_7$ use the automorphism orders and the minimum
degree four for $A_7$. For sporadics the only low-degree
row is $J_2$ in degree six. At $d\geqslant34$ use the order bound
$10^{54}$ if $d\geqslant51$, and $10^{19}$ if $34\leqslant d<51$,
when the minimum degree is below 51 \cite[Table~2]{GWW}, \cite[Table~1, p.~viii]{Atlas}.
The Tits group is included in Lie type.

For later use take a nontrivial projective representation of degree $d$ of a
simple group $S$ of Lie type over a field of characteristic different from
the defining prime of $S$ (a \emph{cross-characteristic representation}).
The degree bounds of \cite[Table~3, p.~506]{GWW} give
$q^r\leqslant 4d+2$ outside the exceptions below. For classical groups,
$r$ is the rank of the absolute root system, namely the dimension of
the rational span of its roots, except that $r=n-2$ for
$\mathrm U_n(q)$ with even $n$. For exceptional groups, $r$ is
$3,5,6,6,8,11,4,1,2,4$ for
$G_2,F_4,E_6,{}^2E_6,E_7,E_8,{}^3D_4,{}^2B_2,
{}^2G_2,{}^2F_4$, respectively. We treat the following finite set separately, including the small
derived groups under their usual simple-group identifications:
\[
\begin{gathered}
 L_2(q)\ (q<13),\quad L_3(2),\ L_3(4),\quad
 \operatorname{Sp}_4(2)',\ \operatorname{Sp}_6(2),\quad
 U_4(2),\ U_4(3),\quad \Omega^+_8(2),\ \Omega_7(3),\\
 F_4(2),\quad G_2(2)',\ G_2(3),\ G_2(4),\quad {}^2B_2(8),\quad
 {}^2F_4(2)',\quad {}^2E_6(2).
\end{gathered}
\]
For example, for symplectic groups over fields of even order $q$ outside the list,
$4d+2-q^r\geqslant(q-2)(q^{r-1}-2)\geqslant0$.

The listed exceptions have automorphism order below $2^{80}$
by the order formulas and \cite[Tables~5 and~6, p.~xvi]{Atlas}.
In particular for $ {}^2E_6(2)$ field and graph automorphisms together contribute a factor of two.
For the other groups cancel the central divisor against the diagonal
automorphisms. After the leading power of $q$ is removed, the
remaining factors have product at most one.
Pair each $1+q^{-i}$ with $1-q^{-j}$, $j<i$, and in type $ {}^3D_4$ pair $1+q^{-4}+q^{-8}$ with $1-q^{-2}$. The leading exponent is at
most $2r^2+r+5$ by the algebraic dimensions (use $5,7,26$ for
Suzuki and Ree). Field and graph automorphisms contribute at most
$12f\leqslant q^4$ for $q$ the $f$-th power of a prime
\cite[Proposition~3.11 and Table~2]{LMT}.
Thus with $s=\log_2(4d+2)$,
$\log_2\lvert\operatorname{Aut}(S)\rvert\leqslant s(2r+1+9/r)$.
For $d\geqslant34$, convexity on $1\leqslant r\leqslant s$ gives
\[
 s(2r+1+9/r)\leqslant2s^2+s+9<2^s-10=4(d-2),
\]
the strict inequality holding at $s=7$ with increasing margin.
Also $2^{80}<17^{32}$.

For $d=3,4,5,6,8$, the following list uses the characteristic-zero
entries of \cite[corrected Table~2, pp.~96--97]{HMC} and the generic
$L_2(u)$ rows of \cite[Table~2(b)--(d), \S6]{HM}.
The latter give $u\leqslant2d+1$ for odd $u$ and $u\leqslant d+1$
for even $u$. The identification $L_3(2)\cong L_2(7)$ belongs to this family.
\[
\begin{array}{c|l|r}
d&S\text{ other than alternating groups and }L_2(u)&
   \text{Bound after exclusions}\\\hline
3&\varnothing&0\\
4&U_4(2)&336\\
5&U_4(2)&1320\\
6&L_3(4),\,U_3(3),\,U_4(2),\,U_4(3),\,J_2&241920\\
8&L_3(4),\,\operatorname{Sp}_6(2),\,\Omega_8^+(2)&1451520
\end{array}
\]
The last column gives an upper bound on $\lvert\operatorname{Aut}(S)\rvert$ after excluding
alternating groups and Table~\ref{aff-tab:exceptions}, and includes
any remaining $L_2(u)$; $0$ indicates that no case remains.
The degree-four entry for $L_3(4)$ is confined to characteristic
three, and the degree-eight entry for $2.\operatorname{Sz}(8)$ to
characteristic five. For $u=\ell^f$ the generic automorphism
order is at most $u(u^2-1)f$. The two larger bounds come from
$L_3(4)$ and $\operatorname{Sp}_6(2)$, respectively.
All five bounds are strictly below $N_d(17)/6$.

\subsubsection{Applying the order estimates}
We first treat $e\geqslant2$ and the cases with several tensor factors
other than two factors of degree two over the prime field.
Choose the order bounds $M_i$ with $M_i\leqslant6p^{m_i-1}$.
For a quasisimple factor use Lemma~\ref{aff-lem:orderdegree} and the
table, with $60$ in degree two. For a factor $R$ use
\eqref{aff-eq:highsymp} and the small orders in
Subsection~\ref{aff-sec:nilpotent}. Thus \eqref{aff-eq:structureorbit} gives
\[
 o(H,V)>\frac{p^{(e-1)(d-1)}}{e}
 \frac{p^{d-1-\sum_i(m_i-1)}}{6^s P}.
\]
If $e\geqslant2$, the first factor is at least $p^{d-1}/2$.
For $s=1$ this gives $p^{d-1}/12$, and for $s=2$
it gives at least $p^4/144$. For $s\geqslant3$ we may already
drop the first factor and bound the second by
$p^{2^s-s-1}/(6^s s!)$, starting at $s=3$ and increasing
by a factor $p^{2^s-1}/(6(s+1))$. All exceed $2\sqrt{p-1}$
for $p\geqslant17$. Over the prime field with $s=2$ the second
factor is at least $p^2/36$ for unequal degrees (no
interchange), or $p^4/72$ for equal degrees at least three.
This leaves a single factor or two degree-two factors.

For a single quasisimple factor over the prime field put $A=G_0/Z$.
If $\lvert A\rvert\leqslant p^{d-2}$, \eqref{aff-eq:structureorbit}
gives $o(H,V)>p$. Otherwise, outside Table~\ref{aff-tab:exceptions},
Lemma~\ref{aff-lem:orderdegree} gives
$o(H,V)>6N_d(p)/N_d(17)\geqslant6N_3(p)/307\geqslant(p-5)/2$.
The ratio $N_d(p)/N_d(17)$ is nondecreasing in $d$, since it is a
weighted mean of the nondecreasing sequence $(p/17)^i$. The last comparison follows from $12N_3(p)-307(p-5)=(p-17)(12p-91)$.
Integrality and the zero orbit give
$K_\alpha(V,H)\geqslant(p-1)/2\geqslant2\sqrt{p-1}$.

For the rows of Table~\ref{aff-tab:exceptions}, use the scalar
count of Subsection~\ref{aff-aux:affine-two}. Here $C\cong A$,
so the homomorphism $\tau$ is trivial on the perfect subgroup $S$.
Thus $S\leq L$, $a\leqslant [A:S]\leqslant f$, and
Lemma~\ref{aff-lem:projective-layer} gives $k_\gamma(L)\geqslant4$.
For \eqref{aff-eq:sieve} it suffices that $fM/4\leqslant N_d(p)$,
as $n\geqslant d$. All rows satisfy this at $p=17$ except
$(U_4(2),4)$ and $(U_4(3),6)$, for which the left sides
are $6480$ and $3265920$, respectively. The first satisfies
the inequality at $19$, the second at $23$, and
monotonicity then covers larger primes.

For the remaining primes, the degree-$d$ representation of the
component $Q$ is faithful and remains irreducible over the algebraic
closure. Its coprime lift has the same kernel. In characteristic zero the corrected
degree table \cite[Table~2, pp.~96--97]{HMC} gives center order two
in the row $(U_4(2),4)$ and six in the row $(U_4(3),6)$. The center
of $Q$ acts by scalars, so its order divides $t\mid p-1$. In degree
four at $p=17$ we have $a=1$ and $r(H)\geqslant4t\geqslant8$.
In degree six the prime $17$ is impossible and at $p=19$ we have
$r(H)\geqslant4t/a\geqslant12$.

\subsubsection{Several tensor factors}
Only two degree-two factors over the prime field remain, at least one
quasisimple. Its projective image is $A_5$, so $p\ne17$ since $5\nmid\lvert\operatorname{PGL}_2(17)\rvert$.
If both factors are quasisimple, the factor stabilizer $A_5^2$ has
index at most two in $C=H/(H\cap Z)$, so $a\leqslant2$ and
$\lvert C\rvert\leqslant7200$. Otherwise the factors cannot be exchanged
and $C=A_5\times J$ with $\lvert J\rvert\mid24$, since it contains
$A_5\times1$ and its second projection has order dividing $24$.
Then $a\mid\gcd(p-1,24)$. In either case $L=\ker\tau$ contains a
component, so $b=4$ is valid by Lemma~\ref{aff-lem:projective-layer}.
Thus $a\lvert C\rvert/4\leqslant\max\{3600,360\gcd(p-1,24)\}$,
which is at most $N_4(p)$ at $p=19$ and for $p\geqslant23$.
Apply \eqref{aff-eq:sieve}.

\subsection{The primes at most 13}\label{aff-sec:small}
By Proposition~\ref{aff-lem:primitive} we may assume that $H$ acts
faithfully and primitively.
For $p=2,3,5,7$ we need $2,3,4,5$ characters, respectively.
In $V^*\rtimes\widehat H$ we have $C_{V^*\rtimes\widehat H}(V^*)=V^*\times Z_0$.
Thus the reduction of the central idempotent for $\lambda$ has
primitive Brauer image at $V^*$. Since this normal Sylow subgroup
is a defect group of every block, distinct block summands would
have nonzero orthogonal images \cite[cf. Proposition~4.9(2)]{KLLS}.
Hence \eqref{aff-eq:sector} counts the characters of one block.
There are at least two by \eqref{aff-eq:orbit}. A block with two
ordinary irreducible characters has defect group of order two
\cite[Theorem~A, p.~509]{Brandt}. Since the defect group of the block
under consideration is normal, the Alperin--McKay equality holds.
If it has three or four ordinary irreducible characters, its defect
group has order three or order four or five, respectively, by
\cite[Theorem~4.1]{KNST} and \cite[Theorem~6]{MRSfour}. This gives the
required bounds.

\subsubsection{The primes 11 and 13}\label{aff-subsec:1113}
If a quasisimple factor occurs, Lemma~\ref{aff-lem:projective-layer} gives
$r(H)\geqslant4$, so a counterexample has at most two nonzero vector
orbits. The affine action of $V\rtimes H$ is \emph{primitive} as a permutation
action (it preserves no partition of $V$ other than the singleton
partition and the partition with one part), since $H$ acts irreducibly.
The \emph{rank} of this permutation group, namely the number of orbits of the
stabilizer of zero, is two or three.
For rank two, Passman's classification \cite[Theorem~5.1, p.~575]{PassmanTrans}
applies: $V\rtimes H$ is $p$-solvable because $V$ is a nontrivial normal
Sylow $p$-subgroup and $H$ has order prime to $p$. For $p=11,13$, the
classification gives a semilinear action or degree $11^2$. For rank three, use the classification
of Bamberg et al.\ \cite[Theorem~3.1 and Tables~2--4]{BDFP}.
Linear primitivity excludes the imprimitive class.
The tensor and subfield classes and families (R1)--(R5) have an
orbit on nonzero vectors of length divisible by $p$, by their Table~4.
This is impossible because $H$ has order prime to $p$.
The small-field exceptions have $p<11$. Tables~2--3 of that paper contain
no exceptional degree greater than two at $p=11,13$. Thus either $H$ is contained in a one-dimensional
semilinear group or $\dim_{\mathbb F_p}V=2$. Lemma~\ref{aff-lem:degree2} excludes both.

Lemma~\ref{aff-lem:nilpotent} handles the case without quasisimple
factors. This proves Theorem~\ref{aff-lem:affine}.

\section{Block-theoretic preliminaries}\label{sec:block-prelims}

\subsection{Fusion and normal subgroups}

A \emph{$B$-Brauer pair} $(Q,b_Q)$ consists of a $p$-subgroup $Q$ and a
block $b_Q$ of $C_G(Q)$ with $\operatorname{Br}_Q(e_B)e_{b_Q}=e_{b_Q}$.
Fix a maximal such pair $(D,b_D)$ for the order in
\cite[Theorems~2.2--2.3]{BKY20} (see also \cite[the subsection on Brauer pairs]{RossiBrauerComplex}).
For $u\in D$, let $b_u$ be the block of $C_G(u)$ such that
$(\langle u\rangle,b_u)\leq(D,b_D)$. The pairs $(u,b_u)$ are
\emph{$B$-subsections}. For each $Q\leq D$ take the unique
$(Q,b_Q)\leq(D,b_D)$. The \emph{block fusion system} on $D$ has morphisms
$Q\to R$ induced by conjugations $c_g$ satisfying
${}^g(Q,b_Q)\leq(R,b_R)$ (\cite[Definition~3.5]{BKY20}).
Write $N_G(Q,b_Q)$ for the stabilizer of $b_Q$ in $N_G(Q)$.
The \emph{inertial quotient} of $B$ is $N_G(D,b_D)/(D C_G(D))$;
its order is the \emph{inertial index} of $B$
(\cite[\S1.4]{Sambale}).
Put $\delta(B):=k(B)-\ell(B)$. Brauer's subsection formula
\cite[Theorem~1.35]{Sambale} gives
\[
 \delta(B)=\sum_{(u,b_u),\ u\ne1}\ell(b_u),
\]
where the sum runs over representatives of the $G$-conjugacy classes
of $B$-subsections with $u\ne1$. Consequently $D$ has at most $\delta(B)$
classes of nonidentity elements under the fusion of $B$. Since a finite $p$-group of exponent $p^a$ has elements of orders
$p,p^2,\ldots,p^a$, we have
$\exp D\leqslant p^{\delta(B)}$.

For a normal subgroup $N$ of $G$, a block $B$ of $G$ \emph{covers} a block
$b$ of $N$ if $e_Be_b\ne0$. Let $b$ be such a block, assumed $G$-invariant.
Every ordinary or Brauer irreducible character of $b$ lies under
one in the specified covering block $B$ \cite[Theorem~9.4]{Navarro}.
By Clifford theory, $\ell(B)\geqslant \lvert \operatorname{IBr}(b)/G\rvert $.
If $G/N$ has $p'$-order and $D\leq N$, then $D$ is also a defect
group of $b$ \cite[Theorem~9.26]{Navarro}, and the ratio of the degree of an ordinary character of $B$ to the degree
of a constituent of its restriction to $N$ is prime to $p$.
Thus the two characters have the same height.

A block of $G$ \emph{dominates} a block of $G/U$, for $U\triangleleft G$,
if the image of its block idempotent under $\mathbb FG\to\mathbb F[G/U]$
contains the idempotent of that quotient block as a summand
\cite[Chapter~9, discussion preceding Theorem~9.9]{Navarro}.

\begin{lemma}\label{lem:normal-p-quotient}
Let $1\ne U\triangleleft G$ be a $p$-subgroup. Then $U\leq D$ and
$B$ dominates a block of $G/U$ with defect group $D/U$ and at most
$k(B)-r$ ordinary irreducible characters, where $r$ is the number of
$G$-orbits on $\operatorname{Irr}(U)\setminus\{1_U\}$. If $U$ is
elementary abelian, then $r=\lvert U^\#/G\rvert$.
\end{lemma}
\begin{proof}
Take the quotient block of \cite[Theorem~9.9(b)]{Navarro}.
Inflation preserves heights since $[G/U:D/U]=[G:D]$. Since
$U$ has a single block, each orbit counted by $r$ lies below
a character in $B$ by \cite[Theorem~9.4]{Navarro}. None of those characters is inflated from $G/U$. For elementary abelian $U$, Burnside's
formula gives the same orbit counts on $U$ and its dual.
\end{proof}

\subsection{Centralizers and natural modules}\label{sec:assembly}

By \cite[Chapter~4]{Navarro}, we may choose a \emph{$p$-regular element} $x$
(of order prime to $p$) such that $D\in\operatorname{Syl}_p(C_G(x))$. In a central quotient, a $p$-regular
element $y$ has a $p$-regular lift $x$, obtained as the $p'$-part
of any lift. The commutator with $x$ defines a homomorphism on the
preimage of $C(y)$ into the $p'$-part of the central kernel, with
kernel $C(x)$. Thus the image of $C(x)$ has $p'$-index in $C(y)$.
If the central kernel has $p'$-order, each $p$-element has a unique
$p$-element lift, so its centralizer projects onto the centralizer
of its image.

For type $A$, or for types $B,C,D$ of rank at least five, write
$S=R/Z(R)$ with $R\triangleleft M$ in the natural representation.
In type $A$, take $M$ to be the full linear or unitary group and
$R$ its determinant-one subgroup. In the other cases, $M$ is the
full isometry group, $Z(R)$ is a $2$-group, and $\lvert M/R\rvert$
is a power of two at most four. In characteristic two, use the
symplectic group for type $B$. Automorphisms are induced by
semilinear similarities and, in the linear case, inverse transpose
\cite[\S6, Theorem~6.2]{LMT}. These operations and central scalar
multiplication preserve the maximum multiplicity of an eigenvalue
of a matrix lift.

\begin{lemma}\label{lem:support-count}
Let $M,R,S$ be as above in characteristic different from $p$. Let
$P\in\operatorname{Syl}_p(C_M(x))$ for $x\in M$, and let $E$ be the
image of $P\cap R$ in $S$. If $\exp E\mid p^{m-1}$ and $E$ meets at
most $m-1$ nonidentity automorphism orbits of $S$, then
$\log_p\lvert E\rvert\leqslant18m^2$.
\end{lemma}
\begin{proof}
Put $A=P\cap R$ and choose a maximal abelian normal subgroup $Y$ of
$A$. If $C_A(Y)>Y$, then $C_A(Y)/Y$ meets $Z(A/Y)$ nontrivially,
producing a larger abelian normal subgroup. Thus $C_A(Y)=Y$. The scalar
subgroup $Z(R)_p$ lies in $A$ and hence in $Y$, so $A/Y$ is a quotient
of $E$ and has exponent dividing $p^{m-1}$.

The following construction works for any abelian $p$-subgroup $Y$ of
$C_M(x)$ in the natural matrix groups, including those of smaller rank. Decompose the natural module over the algebraic
closure into the \emph{weight spaces} of $Y$, the common eigenspaces
indexed by the characters of $Y$ occurring in the natural module.
Write $q$ for the field parameter.
The field map $a\mapsto a^q$ and the form conditions give power maps
on the nontrivial weights. These are $\chi\mapsto\chi^q$ in the linear case,
$\chi\mapsto\chi^{-q}$ in the unitary case, and $\chi\mapsto\chi^q,\chi^{-1}$
in the symplectic and orthogonal cases. For each of the $t$ orbits of these maps, take the direct sum of the
corresponding weight spaces. Assign scalars of $p$-power order to the individual weight
spaces, subject to these field and form conditions. One scalar
determines the others in each orbit, with reciprocal scalars on paired
spaces in the symplectic and orthogonal cases. In orthogonal type in
characteristic two the quadratic form vanishes on each nontrivial weight space,
since the square of a nontrivial $p$-power root of unity is not one.
The scalar groups give a product $T=T_1\times\cdots\times T_t$ of
nontrivial cyclic $p$-groups containing $Y$. Each factor acts without
nonzero fixed vectors on the associated sum of weight spaces and trivially elsewhere. The
factors centralize $x$, since $x$ preserves each weight space.

A conjugate of $T$ inside $C_M(x)$ lies in $P$. If $t>0$, the
$\lfloor(t-1)/2\rfloor$ smallest such subspaces have total dimension less
than half the natural dimension. For any three of the corresponding
factors, the product of their order-$p$ subgroups has nontrivial
intersection with $R$, since $M/R$ is abelian with at most two
generators. Multiplying nonidentity elements from these intersections
over successively more disjoint triples gives nonscalar elements of
$P\cap R$. The fixed space has dimension greater than half the natural
dimension, so the maximum eigenvalue multiplicities decrease strictly. Thus
$\lfloor\lfloor(t-1)/2\rfloor/3\rfloor\leqslant m-1$, so $t\leqslant6m$.

The image of $Y$ has order at most $p^{t(m-1)}$, since $Y$ lies in
a product of $t$ cyclic groups and its image has exponent at most
$p^{m-1}$. The action of $A/Y$ on the weights of $Y$ is faithful
and commutes with the power maps. The kernel of the induced permutation
action on the $t$ orbits embeds in the product of the centralizers of
these maps on the individual orbits. A transitive abelian permutation
group acts freely and is its own centralizer. Here it is generated by
at most two elements. As $A/Y$ has exponent dividing $p^{m-1}$,
this kernel has order at most $p^{2t(m-1)}$, and the permutation
quotient has order at most $(t!)_p$. Consequently
\[
 \log_p\lvert E\rvert\leqslant3t(m-1)+v_p(t!)\leqslant18m^2.
\]
If $t=0$, then $Y=1$ and hence $A=1$, so the bound still holds.
\end{proof}

\subsection{Brauer characters in defining characteristic}

\begin{lemma}\label{lem:defining-weight-count}
Let $X$ be the standard simply connected cover of a nonabelian simple
group of Lie type in characteristic $p$, with field parameter $q=p^f$
and absolute rank $r$.
If $c$ is a positive-defect $p$-block, then $\ell(c)\geqslant q^{r/2}/16$.
For $q\geqslant7$ and $X$ outside the Suzuki and Ree families, we also
have $\ell(c)\geqslant(q-3)/2$ for $r=1$, $\ell(c)\geqslant q\lfloor q/3\rfloor-1$
for $r=2$, and $\ell(c)\geqslant q(q-1)-1$ for $r\geqslant3$.
\end{lemma}
\begin{proof}
By \cite[Theorem, p.~149, and \S5(a)--(b), p.~152]{Hum71},
$X$ has exactly $\lvert Z(X)\rvert$ blocks of positive defect, all of full
defect, and the Steinberg module belongs to the unique block of defect zero.
Since $Z(X)$ is a $p'$-group, each of its characters determines a nonzero
central idempotent. The Steinberg module has trivial central character,
so each nontrivial central character occurs in a block of positive defect;
for the trivial central character use the trivial module. Thus the positive-defect
blocks are indexed by the characters of $Z(X)$.
To count the irreducible modules in $c$, count the highest weights with
the prescribed central character, omitting the Steinberg weight when it occurs
\cite[proof of Proposition~8.1]{MalleNavarroEqual},
\cite[Theorems~2.1, 2.3 and Appendix~A.2]{Lue01}. Before omitting the Steinberg weight, the numbers of eligible weights
for the Suzuki and Ree groups are $q,q,q^2$ in types
${}^2B_2,{}^2G_2,{}^2F_4$, respectively. Elsewhere each fundamental
weight has coefficient in $[0,q-1]$.

Outside these families, in ranks one and two a fundamental weight generates the character group
of the center by restriction, giving at least $\lfloor q/2\rfloor$ and
$\max\{1,q\lfloor q/3\rfloor\}$ choices respectively. In type $A$ of rank $r\geqslant3$
the two end weights give inverse generators of order at most $q+1$.
Each residue occurs at least $q-1$ times as a coefficient difference,
giving at least $(q-1)q^{r-2}$ choices.

Otherwise $r\geqslant3$ and the center has order at most four.
For $q\geqslant4$, reserve one fundamental weight whose restriction generates
the character group of the cyclic center, or two whose restrictions generate
the character group of the noncyclic center ($r\geqslant4$), giving at least
$q^{r-1}\lfloor q/4\rfloor$ or $q^{r-2}\lfloor q/2\rfloor^2$ choices.
For $q<4$ the sums of the individual coefficient sets fill the central
character group after at most three strict enlargements, giving at
least $q^{r-3}$ choices. Thus all counts reach $q^{r/2}/8$.
Removing Steinberg loses at most half since its character on the center is
trivial, and subtracting one also gives the other bounds.
\end{proof}

\section{The height-zero bound: initial reductions}\label{sec:hk-start}

\subsection{Blocks with normal defect}
Set $h:=\lceil2\sqrt{p-1}\rceil$. Let $b$ be a block of $G$ with
nontrivial normal defect group $D$. Let $\Phi(D)$ denote the
\emph{Frattini subgroup} of $D$, the intersection of its maximal subgroups.
Then $b$ dominates a block $\bar b$ of $G/\Phi(D)$ with nontrivial
elementary abelian normal defect group $D/\Phi(D)$
\cite[Theorem~9.9(b)]{Navarro}. All characters of $\bar b$ have height zero
\cite[Theorem~1.1]{KM}, \cite[Corollary~6.7]{KMJordan25}. Inflation preserves height zero since
$\lvert G/\Phi(D):D/\Phi(D)\rvert _p=\lvert G:D\rvert _p$.
By Reynolds' theorem \cite[Theorem~6]{Rey63},
$k(\bar b)$ equals the number of irreducible characters of
$U\rtimes J$ over a faithful character of a cyclic central $p'$-subgroup
$Z_0$, where $U\cong D/\Phi(D)$, $p\nmid\lvert J\rvert$ and $C_J(U)=Z_0$. A normal
$p'$-subgroup of $U\rtimes J$ centralizes $U$, since its commutator
with $U$ lies in their intersection. Hence $O_{p'}(U\rtimes J)=Z_0$,
and Theorem~\ref{thm:navarro} gives $k_0(b)\geqslant k(\bar b)\geqslant h$.
The estimate on the Brauer correspondent gives $k_0(B)\geqslant h$
whenever the Alperin--McKay equality holds for a block $B$ of positive
defect.

\subsection{Small primes and the minimal counterexample}
For a block of positive defect, write $\chi(1)=\lvert G:D\rvert_p p^{h_B(\chi)}u_\chi$
with $p\nmid u_\chi$. Since
$v_p(\sum_{\chi\in\operatorname{Irr}(B)}\chi(1)^2)=v_p(\lvert G\rvert^2/\lvert D\rvert)$
\cite[Theorem~3.28]{Navarro} (see also \cite[p.~490, proof of Proposition~2.1]{MalleNavarroPIM}),
we have $\sum_{\chi\in\operatorname{Irr}_0(B)}u_\chi^2\equiv0\pmod p$.
Since $k_0(B)>0$, this gives $k_0(B)\geqslant p$ for $p=2,3$. For abelian $D$ we have $k_0(B)=k(B)$
\cite[Theorem~1.1]{KM}. In the abelian case, when $p=5$, \cite[Theorem~A, p.~509]{Brandt}
excludes $k(B)=2$ and the congruence excludes $1,3$ as nonzero squares are $\pm1$.

For fixed $p$ choose a counterexample $(G,B,D)$ to Theorem~\ref{thm:hk} minimizing
$(\lvert D\rvert,[G:Z(G)],\lvert G\rvert)$ lexicographically.
Then $k_0(B)<h$, $p\geqslant5$ and $D$ is not normal. For abelian
$D$ we have $p\geqslant7$, and $D$ is elementary abelian of rank at
least two. Indeed, the cyclic-defect formula $k(B)=e+(\lvert D\rvert-1)/e$
with inertial index $e$ excludes cyclic defect. The generators of a cyclic subgroup of order $p^2$
would give at least $p$ fusion classes since its stabilizer acts
through a $p'$-group, contradicting Brauer's subsection formula.

\subsection{Passing to a quotient via character triples}
\begin{lemma}\label{lem:ordinary-sector}
Let $A$ be a block of $H$ with defect group $Q$ and $N\triangleleft H$.
Suppose $\theta\in\operatorname{Irr}(N)$ lies under a height-zero character
of $A$. There is a block $a$ of a group $V$ with $\lvert D(a)\rvert=\lvert Q:Q\cap N\rvert$,
$[V:Z(V)]\leqslant[H:N]$ and a height-preserving injection
$\operatorname{Irr}(a)\hookrightarrow\operatorname{Irr}(A\mid\theta)$,
where the target consists of the characters of $A$ over $\theta$.
\end{lemma}
\begin{proof}
Let $T=I_H(\theta)$ be the stabilizer of $\theta$ in $H$. Choose a
height-zero character of $A$ over $\theta$ and let $\gamma$ be its
Clifford correspondent, the unique irreducible character of $T$ over
$\theta$ inducing the chosen character. By
\cite[Proposition~2.5(a),(e)]{NS}, $\theta,\gamma$ have height zero
and the block of $\gamma$ shares a defect group $Q_0$ with $A$.
For an ordinary irreducible character $\xi$ and a conjugacy class
$\mathcal C$ with representative $x$, the scalar of its class sum is
$\lvert\mathcal C\rvert\xi(x)/\xi(1)\in\mathcal O$. Its image in
$\mathbb F$ is the \emph{reduced central character value} on that class.
All characters of this block over $\theta$ induce into $A$: the reduced
central character value of an induced irreducible character on an
$H$-class sum is the sum of the values on the $T$-class sums contained
in it, and hence agrees with the corresponding value for $\gamma^H$.

Apply \cite[Theorem~4.1(a)--(c)]{NS} to the \emph{character triple} $(T,N,\theta)$:
$N\triangleleft T$ and $\theta$ is $T$-invariant. We obtain a central
extension $\widetilde T\to T$ with cyclic kernel $C$ and a normal copy $N_0$
of $N$ disjoint from $C$. The lift of $\gamma$ is $\tau\rho$,
where $\tau$ extends the character of $N_0$ corresponding to $\theta$,
with scalar character $\lambda^{-1}$ on $C$ and $\rho\in\operatorname{Irr}(R\mid\lambda)$ for $R=\widetilde T/N_0$.
Inflation through $C$ preserves height. A defect group of the lifted
block mapping onto $Q_0$ projects in $R$
to a defect group $P$ of $X=\operatorname{bl}(\rho)$
\cite[Proposition~2.5(c)]{NS}. Thus $P$ maps onto $Q_0N/N$ with
kernel $C_p=O_p(C)$ and $\rho(1)_p=\gamma(1)_p/\theta(1)_p=\lvert R:P\rvert_p$.
By \cite[Lemma~2.2]{NS}, multiplication by $\tau$, descent and induction
inject $\operatorname{Irr}(X\mid\lambda)$ into $\operatorname{Irr}(A\mid\theta)$,
preserving heights since degrees scale by $[H:T]\theta(1)$ and $\rho$
maps to a height-zero character.

Since $\rho$ has height zero, $\lambda|_{C_p}$ extends to $P$
trivially on the \emph{focal subgroup}, generated by the elements $x^{-1}y$
with $x,y\in P$ conjugate under the block fusion system of $X$. Since the character of the central $p'$-subgroup is fixed,
the Brou\'e--Puig star operation associated with this linear extension
gives a degree-preserving bijection
from $\operatorname{Irr}(X\mid1_{C_p})$ to $\operatorname{Irr}(X\mid\lambda)$
\cite[Lemmas~2--4 and Remark~9]{KessarLinckelmannCentral}.
Inflation identifies $\operatorname{Irr}(a)$ with the former set, where
$a$ is the block of $V=R/C_p$ dominated by $X$. The defect group of $a$
is $P/C_p$, so heights agree.
Finally $V/(C/C_p)\cong T/N$ gives the index bound.
\end{proof}

\subsection{The components of a minimal counterexample}\label{sec:reduced-layer}
For use also in Section~\ref{sec:fixed-prime}, fix $p$, the isomorphism type
of $D$ and the number of characters at each height. Minimize
$([G:Z],\lvert G\rvert)$ lexicographically, where $Z=Z(G)$.
Every covered block of a normal subgroup is invariant: otherwise the
Fong--Reynolds correspondent \cite[Theorem~9.14]{Navarro} in its proper
stabilizer containing $Z$ would have the same defect group and the same
number of characters at each height, contrary to minimality.

Recall that a block $b$ of a finite group $J$ is \emph{nilpotent} if
$N_J(Q,b_Q)/C_J(Q)$ is a $p$-group for every $b$-Brauer pair $(Q,b_Q)$.
Suppose $O_p(G)=1$ and $D\ne1$. Then $Z$ is a $p'$-group.
For $Z<N\triangleleft G$, the covered block has defect group
$Q=D\cap N$ \cite[Theorem~9.26]{Navarro}. We have $QZ<N$ since
otherwise $Q$ would be a nontrivial normal Sylow subgroup of $N$,
hence normal in $G$. Thus the block cannot be nilpotent by
\cite[Theorem~2.6(b),(c)]{MNST}, which would preserve heights and
defect groups while decreasing the central index. Since defect-zero
blocks are nilpotent, $D\cap N\ne1$ and $O_{p'}(G)=Z$.

Write $K=E(G)=K_1*\cdots*K_r$ and $S_i=K_i/Z(K_i)$. Since $O_{p'}(G)=Z$, the \emph{Fitting
subgroup} (the largest normal nilpotent subgroup) is $Z$, so $Z(K)\leq Z$.
The \emph{generalized Fitting subgroup}, the product of the Fitting subgroup
and the layer, is $KZ$ and contains its centralizer, giving $C_G(K)=Z$. Thus $r>0$, and perfection
gives $G/Z\leq\operatorname{Aut}(\prod_i S_i)$.
By \cite[Theorem~9.26]{Navarro} the invariant block of $K$ below
$B$ has defect group $D\cap K$. Its component blocks $b_i$ are uniquely
determined and $D\cap K=\prod_i D_i$, where $D_i=D\cap K_i$ is a
defect group of $b_i$ \cite[Lemma~7.5(i),(ii)]{Sambale}. Thus
$K_i^g=K_j$ implies $b_i^g=b_j$. Each component orbit generates,
together with $Z$, a normal subgroup properly containing $Z$.
Its nontrivial intersection with $D$ is the product of the $D_i$
in that orbit since $Z$ is a $p'$-group. Conjugacy of the $b_i$
within the orbit thus gives $D_i\ne1$ for all $i$.
Products of nonidentity elements from different numbers of components
lie in distinct fusion classes, since conjugation permutes the components.
Thus $r\leqslant\delta(B)$.

We now return to the minimal counterexample to Theorem~\ref{thm:hk},
which satisfies the minimality condition above. As $O_p(G)<D$ and inflation in
Lemma~\ref{lem:normal-p-quotient} preserves heights, $O_p(G)=1$. The character of
$Z$ belonging to $B$ is faithful since factoring out its kernel preserves heights and defect groups without increasing
the central index. Every normal subgroup $N>Z$ contains $D$, for
otherwise Lemma~\ref{lem:ordinary-sector} gives a counterexample of
smaller positive defect. Hence $D\leq K$ and there is just one
component orbit. Put $L=KZ$ and $S=S_1$.

Let $H_0$ be the kernel of the action on the components and $d_0$ the
covered block of $H_0$. Since every $D_i$ has nontrivial image in its
simple quotient, $C_G(D)\leq H_0$. Every block $B'$ covering $d_0$ has a
defect group $D'$ with $D'\cap H_0=D$ by \cite[Theorem~9.26]{Navarro}.
Then $C_G(D')\leq H_0$ and \cite[Theorems~9.19, 9.20]{Navarro} give
$B'=d_0^G=B$. The unique covering block has maximal defect among covering
blocks, so \cite[Theorem~9.17]{Navarro} gives $p\nmid [G:H_0]$.
By Schreier's theorem, $H_0/L$ is solvable. Choose a maximal chain of
subgroups normal in $G$ from $L$ to $H_0$. For each term, the block below
$B$ is invariant and has defect group $D\leq L$. If the quotient of two
consecutive terms were a $p$-group, there would be a unique
covering block \cite[Corollary~9.6]{Navarro}, with defect group mapping
onto that factor by \cite[Theorem~9.17]{Navarro}. Thus $p\nmid[G:K]$.

\subsection{Local correspondences}
Suppose $S$ satisfies the \emph{inductive Alperin--McKay condition} at $p$
\cite[Definition~7.2]{SpaethAM}. Recall that $K$ is perfect and normal in $G$,
$Z(K)=K\cap Z$, $K/Z(K)\cong S^r$, and the block of $K$ covered by $B$ is
$G$-invariant with defect group $D$. Since $D\ne1$ and $Z$ has $p'$-order,
$D\not\leqslant Z(K)$ and $p\mid\lvert S\rvert$.
By \cite[Theorem~7.9(a)]{SpaethAM}, there is an $N_G(D)$-stable subgroup
$M<K$ containing $N_K(D)$ such that $H:=MN_G(D)<G$.
Let $b$ be the Brauer correspondent of $B$ in $H$.
As $G=KN_G(D)$ by invariance of the covered block, $H/M\cong G/K$ has
$p'$-order. The covered blocks have defect group $D$ after conjugation
\cite[Theorem~9.26]{Navarro}, and the degree ratios on restriction are
prime to $p$ \cite[Corollary~11.29]{IsaacsCT}. Thus height-zero characters
restrict to height-zero constituents. The $N_G(D)$-equivariant bijection
in \cite[Theorem~7.9(b)]{SpaethAM} respects central characters and Brauer
correspondence. Its compatibility with ordinary character triples in
part~(c) identifies the numbers of height-zero characters above
corresponding orbit representatives.
Summing over the orbits as in the proof of \cite[Theorem~C]{SpaethAM}
gives $k_0(B)=k_0(b)$, contradicting minimality since $Z\leq H<G$.

This excludes alternating and sporadic groups \cite[Theorem~4]{SpaethOW},
groups of Lie type in defining characteristic (recall that $p\geqslant5$)
\cite[Theorem~8.4]{SpaethAM},
types $A,{}^2A$ in nondefining characteristic \cite[Corollary~12.5]{Ruhstorfer},
and the Suzuki and Ree groups and the Tits group \cite[Theorem~5.1]{Malle}.

\section{Nonabelian defect and reduction to one component}\label{sec:remaining}

Suppose first that $D$ is nonabelian. Then some $D_i$ has nonabelian image in $S$ since $Z$ has $p'$-order. Groups with exceptional
Schur multiplier have $\lvert S\rvert_p\leqslant p^2$ in the remaining
cases \cite[Tables~2.2 and~6.1.3]{GLS}, \cite[Section~1]{SambaleIsotypies}.
Write $q$ for the field size and $\ell\ne p$ for the defining prime.
The \emph{Frobenius endomorphism} $F$ of the given $\mathbb F_q$-structure
raises coordinates defined over $\mathbb F_q$ to their $q$th powers.
Thus the standard simply connected cover $X=\mathbf X^F$, the group of
fixed points of $F$, maps onto $K_i$ with central $p'$-kernel.
An algebraic \emph{torus} is a group isomorphic over the algebraic closure
to a finite product of copies of the multiplicative group $\mathbf G_m$.
A \emph{maximal torus} is a torus maximal under inclusion over the
algebraic closure. For a maximal torus $\mathbf T$ of $\mathbf X$,
the \emph{absolute Weyl group} is
$N_{\mathbf X}(\mathbf T)/\mathbf T$, taken over the algebraic closure.
In the remaining types the finite-order diagram part of Frobenius has
order prime to $p$, since $p\geqslant5$. Thus if $p$ does not divide the
absolute Weyl group order, it does not divide the order of its extension
by that diagram part. Corollary~3.13 of \cite{BMSylow} then gives abelian
Sylow $p$-subgroups of $X$. Hence nonabelian Sylow $p$-subgroups require
$p$ to divide the absolute Weyl group order. The only exceptional
types left are $E_6,{}^2E_6,E_7,E_8$ at $5$ and $E_7,E_8$ at $7$.

Let $c_X$ be the inflated component block. Fix height-zero characters
on the other components and the prescribed character on $Z$.
The products descend to $L$ since the common central characters agree.
They have height zero and lift to height-zero characters of $B$ by
Section~\ref{sec:block-prelims}, since $p\nmid[G:L]$. Distinct degrees
on $L$ separate $G$-orbits. Hence
\begin{equation}\label{eq:degree-lift}
 k_0(B)\geqslant
 \bigl\lvert\{\theta(1)_\ell:\theta\in\operatorname{Irr}_0(c_X)\}\bigr\rvert.
\end{equation}

\subsection{Unipotent characters of distinct degrees}\label{sec:unipotent-degrees}
An element of an affine algebraic group is \emph{semisimple} if its image in a
faithful linear representation is semisimple. It is \emph{unipotent}
if all eigenvalues of that image are $1$. A connected smooth affine
algebraic group is \emph{reductive} if it has no nontrivial smooth connected
normal subgroup of unipotent elements over the algebraic closure.
The \emph{semisimple rank} of a connected reductive group is the dimension
of a maximal torus in its quotient by the connected central torus
(\cite[Definition~19.20, p.~401]{MilneAG}). With the algebraic group and the finite-order part of Frobenius held fixed, the \emph{order polynomial} is the
polynomial in the field parameter giving the orders of the associated
finite reductive groups (\cite[(1.2), p.~11]{BMM93}).
For a connected reductive group $\mathbf Y$ with Frobenius $F$ over
$\mathbb F_q$ with $p\nmid q$, let $e=\operatorname{ord}_p(q)$ be the
multiplicative order of $q$ modulo $p$. Let $(\mathbf Y^*,F^*)$ be dual to
$(\mathbf Y,F)$ in the sense of \cite[\S8.2, pp.~123--124]{CE04}.
When the ambient group is the dual group, we also write $F$ for its
Frobenius $F^*$.
Write $\mathcal E(\mathbf Y^F,s)$ for the \emph{rational Lusztig series}
labelled by the $\mathbf Y^{*F^*}$-conjugacy class of a semisimple element
$s\in\mathbf Y^{*F^*}$ (\cite[Definition~8.23, p.~127]{CE04},
\cite[\S1.A]{BDR}). The characters in
$\mathcal E(\mathbf Y^F,1)$ are called \emph{unipotent}; a block is
unipotent if it contains such a character. When $\mathbf Y$ has connected
center and $s\in\mathbf Y^{*F^*}$ is semisimple, the \emph{Jordan correspondence}
identifies the unipotent characters of $C_{\mathbf Y^*}(s)^{F^*}$ with
$\mathcal E(\mathbf Y^F,s)$ as in \cite[\S2.2]{KMJordan25}.
By \cite[Definition~9.4 and Theorem~9.12(i)]{CE04}, the ordinary characters
of each $p$-block lie in the union of the series $\mathcal E(\mathbf Y^F,st)$
for a unique rational conjugacy class of semisimple $p'$-elements $s$,
where $t$ ranges over the $p$-elements of $C_{\mathbf Y^*}(s)^{F^*}$.
The \emph{character lattice} of a torus $T$ is $\operatorname{Hom}(T,\mathbf G_m)$,
where the homomorphisms are algebraic. \emph{Levi subgroups} are centralizers of
subtori (\cite[Section~2, p.~251]{BMSylow}). A \emph{Borel subgroup}
is a maximal connected solvable algebraic subgroup. A \emph{parabolic subgroup}
is a closed subgroup whose quotient in the ambient group is complete;
equivalently, it contains a Borel subgroup over the algebraic closure
(\cite[\S2.D]{BDR}).
An \emph{$e$-split Levi subgroup} is the centralizer of an $F$-stable torus
on whose rational character lattice $F/q$ has characteristic polynomial a power of
$\Phi_e$, the $e$-th cyclotomic polynomial \cite[Definition~13.3]{CE04}.
We use \emph{Lusztig induction} and its adjoint, \emph{Lusztig restriction},
as in \cite[\S8.3, p.~125]{CE04}.
An \emph{$e$-cuspidal character} is one whose Lusztig restrictions to all
proper $e$-split Levi subgroups vanish for every choice of a parabolic
subgroup having the given Levi complement \cite[\S2.4]{KM},
\cite[p.~271]{KMInduction}, \cite[\S2.1]{KMJordan25}.
For the groups considered in Proposition~\ref{prop:unipotent-degrees} and
$p\geqslant5$ (including type $E_8$ at $p=5$), a unipotent block $b$
has a unipotent $e$-cuspidal pair $(\mathbf M,\lambda)$: $\mathbf M$ is an
$e$-split Levi subgroup, $\lambda$ is a unipotent $e$-cuspidal character
of $\mathbf M^F$, and every irreducible character with nonzero coefficient
in the Lusztig-induced virtual character $R_{\mathbf M}^{\mathbf Y}(\lambda)$
belongs to $b$. The character $\lambda$ has \emph{central defect}, that is,
its block has a defect group contained in $Z(\mathbf M^F)$
\cite[p.~48]{KMHeights}. A prime is \emph{good} for a root system if it
divides no coefficient of the highest root of any irreducible component,
and \emph{bad} otherwise \cite[\S1.14, p.~28]{CarterFinite}.
The existence of the pair, including the case of a bad prime, follows from \cite[p.~271]{KMInduction}, \cite[proof of Theorem~2.18, p.~54]{KMHeights}.
Passage to the \emph{adjoint group} $\mathbf Y/Z(\mathbf Y)$ preserves the
degrees of the unipotent characters, Lusztig induction and the
\emph{relative Weyl group}
$W_b:=N_{\mathbf Y^F}(\mathbf M,\lambda)/\mathbf M^F$
\cite[Proposition~1.36]{BMM93}, \cite[\S2.2 and Lemma~2.4]{KMHeights}, and thus
identifies the series and their partitions into blocks.
For this pair $\mathbf M=C_{\mathbf Y}^{\circ}(Z(\mathbf M)^F_p)$
\cite[Lemma~2.6]{KMHeights}, since $p$ is odd. If $b$ has nonabelian defect,
Lemma~2.9 of \cite{KMHeights} therefore gives $p\mid\lvert W_b\rvert$.
Under the parametrization by $\operatorname{Irr}(W_b)$
\cite[Theorem~3.2]{BMM93}, the height-zero characters in this unipotent
series correspond precisely to characters of $W_b$ of $p'$-degree: the $p$-parts of the degrees differ from those of the
corresponding characters of $W_b$ by a common multiplicative factor.
The proof of \cite[Lemma~2.11]{KMHeights}, using Lemma~2.10, identifies
this minimum with the height-zero degree $p$-part. In the type $A$ case
treated separately there, the block is principal and the trivial character
belongs to the series of the corresponding maximal torus.

\begin{proposition}\label{prop:unipotent-degrees}
Let $\mathbf Y$ be connected reductive in characteristic $\ell\ne p$,
with Frobenius $F$. Suppose all components are classical or of type
$E_6,E_7$, or $\mathbf Y^F=E_8(q)$. If $b$ is a unipotent $p$-block of
$\mathbf Y^F$ of nonabelian defect, $p\geqslant5$, then $b$ contains
at least $\lceil2\sqrt{p-1}\rceil$ unipotent height-zero characters
with distinct degree $\ell$-parts.
\end{proposition}

\begin{proof}
Outside $E_8(q)$, pass via the adjoint group to the simply connected
cover and factor over Frobenius orbits \cite[Lemmas~2.4--2.5]{KMHeights},
\cite[Propositions~1.36--1.37]{BMM93}. Vary the character in a factor whose relative Weyl group has order
divisible by $p$, taking trivial characters of the relative Weyl groups in the other factors.
Use the field size $q=\ell^f$ of this factor to define $e$.

For a classical factor take the general linear, general unitary,
symplectic or special orthogonal group with that adjoint quotient.
Type $ {}^3D_4$ is excluded since $\lvert W(D_4)\rvert=192$.
The relative Weyl group is $G(j,1,w)=C_j\wr\mathfrak S_w$ or
its index-two subgroup $G(j,2,w)$ (for even $j$), consisting of the
elements whose $w$ cyclic coordinates have product a square in $C_j$.
Here $p\nmid j$ and $w\geqslant p$, and both groups project onto $\mathfrak S_w$. For types $B,C,D,{}^2D$ use two-row
\emph{symbols}, that is, pairs of strictly increasing finite sequences of
nonnegative integers, taken modulo row interchange and the simultaneous
shift obtained by adding $1$ to every entry and inserting $0$ in each row.
In split type $D$, equal rows label two characters.
The step $m$ is $\operatorname{ord}_p(q)$ or $\operatorname{ord}_p(-q)$ in
linear or unitary type, and $e/\gcd(e,2)$ for symbols. A \emph{runner}
is a sequence of positions $r+mi$ for $0\leqslant r<m$ and $i\geqslant0$.
For symbols there are two such sequences for each residue $r$: the row
is fixed when $e$ is odd and alternates with the parity of $i$ when $e$
is even. A position is occupied when its entry occurs in the indicated row.
The resulting encoding of partitions and symbols by occupied positions is
an \emph{abacus}. On a runner, after rescaling its positions to
$0,1,2,\ldots$, a partition $\nu$ padded with zeros to $t$ parts is encoded
by beads at $\nu_i+t-i$ for $1\leqslant i\leqslant t$.
The quotient partitions, arranged in an ordered tuple (a \emph{multipartition})
of total size $w$, label the relative Weyl group characters
\cite[proof of Theorem~3.2, pp.~47--53]{BMM93}; in the symbol case, moving a bead one rescaled position forward into
an empty position adds a hook within its row for odd $e$, and a cohook
with a change of row for even $e$. For the wreath product, inflation from $\mathfrak S_w$
corresponds to a tuple supported on the component for the trivial character
of $C_j$. If the relative Weyl group is the index-two subgroup, restriction
of this inflated character is still irreducible, since that subgroup also
surjects onto $\mathfrak S_w$. Thus the characters we use are represented on
one runner, with empty quotient partitions on all other runners.

Write $w=au+d$, where $u$ is the largest power of $p$ at most $w$
and $0\leqslant d<u$. Represent $(d)$ on that runner with enough beads
to meet every residue modulo $u$ in the rescaled positions. On each of the
other runners, arrange the beads with no gaps below them. For each residue
in turn, move the bead at its largest rescaled position by $au$ in the rescaled
coordinates, starting each time from the original configuration. For $s=p^i\leqslant w$, the hooks of the partition
whose lengths are divisible by $s$ correspond to bead--gap pairs within
residue classes modulo $s$.
Within each residue class modulo $s$, rescale the positions to
$0,1,2,\ldots$. If its beads occupy $b_1<\cdots<b_j$, the count in that class is
$\sum_{i=1}^j b_i-\binom j2$. The move adds $au/s$, giving exactly
$\lfloor d/s\rfloor+au/s=\lfloor w/s\rfloor$ hooks with length divisible by $s$.
Legendre's formula and the hook formula then give $p'$-degree.

The moves preserve the total number of beads, though in the even-$e$
symbol case a bead can change rows. The degree formulas \cite[\S13.8, pp.~465--467, 471, 476]{CarterFinite},
\cite[(3.9), (6.4) and Remark~6.5(a)]{MalleDegrees} give the following valuation
for the symbols with unequal rows used here (and the analogous one-row formula for type $A$).
Each factor $q^x-q^y$ with $x\ne y$, or $q^x+q^y$ with $x\ne y$,
contributes $f\min(x,y)$ to the $\ell$-adic valuation; a factor $q^x+q^x$
contributes $fx+v_\ell(2)$. For the two rows $A_1,A_2$, write
$c_1,\ldots,c_N$ for their combined entries with multiplicities, where
$N=\lvert A_1\rvert+\lvert A_2\rvert$. The remaining powers of $q$ and $2$
in the degree formula for these symbols with unequal rows depend only
on $N$ for the fixed group.
Thus the valuation is $f\sum_{i<j}\min(c_i,c_j)+v_\ell(2)\lvert A_1\cap A_2\rvert+C_N$,
where $C_N$ is fixed throughout the moves. In type $A$ there is just the
sum of pairwise minima and the constant.
Let $x<y$ be two eligible entries in the original coordinates. Moving
$x$ rather than $y$ by $\Delta=mau$ increases their mutual minimum by
$\min(y-x,\Delta)\geqslant m$. The sum of their minima with any other entry
$z$ cannot decrease: $\min(x+\Delta,z)-\min(x,z)$ is nonincreasing in $x$.
For symbols, interchanging the rows sends the selected runner to its companion.
The companion runner has no gaps below its beads, so if it is occupied at the
new position of the moved bead, it is also occupied at its old position.
Consequently the move changes the number of common entries of the two rows
by $0$ or $-1$.
The rows cannot be equal, since the moved runner has a gap below a bead whereas
its companion runner has none. At $\ell=2$ the difference of valuations is
still at least $fm-1>0$, since $p\mid 2^{fm}\pm1$.
Thus the $u\geqslant p$ valuations are distinct.

For exceptional factors take the simply connected group, including
$E_8(q)$ itself. When $p=7$, nonabelian defect requires $e\in\{1,2\}$. The principal block is the
only unipotent block of nonabelian defect
\cite[proofs of Proposition~4.3 and Theorem~4.4, Table~3]{BrunatMalle}.
Every unipotent character of $p'$-degree has full defect and hence
belongs to this block. Besides $1$ and the Steinberg character $\mathrm{St}$, take the following
characters \cite[\S13.9, pp.~480, 482, 484]{CarterFinite}.
For $E_6$ set $\epsilon=1$ and for ${}^2E_6$ set $\epsilon=-1$.
Take the degrees
$q^j\Phi_8(q)\Phi_9(\epsilon q)$ for $j=1,25$.
In $E_7$ take $\phi_{27,2},\phi_{27,37}$, adding at $7$ either
$\phi_{15,7}$ for $e=1$ or $\phi_{105,5}$ for $e=2$.
In $E_8$ use $\phi_{567,6},\phi_{567,46}$ at $5$ and
$\phi_{8,1},\phi_{6075,14},\phi_{8,91}$ at $7$.
For the twisted $E_6$ degrees, $\Phi_9(-q)=\Phi_{18}(q)$.
In each selected degree the cyclotomic factors $\Phi_i(q)$ satisfy
$i_{p'}\ne e$, since $e\mid4$ at $5$ and $e\in\{1,2\}$ at $7$;
hence these characters have $p'$-degree. Their degree $\ell$-parts are
$q^j$, except for the extra $E_7$ choice, whose $\ell$-part is
$q^4/(2)_\ell$, strictly between $q^2$ and $q^{37}$.
\end{proof}

\subsection{Transfer to the component block}
Choose an $F$-equivariant \emph{regular embedding} $\mathbf X\hookrightarrow\mathbf Y$
with connected center (see \cite[\S7.C]{BDR}), taking $\mathbf Y=\mathbf X$ in type $E_8$. Let $a$ be a block of
$Y=\mathbf Y^F$ covering $c_X$. Its defect groups are nonabelian
by \cite[Theorem~9.26]{Navarro}. Every height-zero character of $a$
restricts with a constituent in $c_X$ by conjugacy of covered blocks.
This constituent has height zero \cite[Proposition~2.5(a)]{NS} and the
same degree $\ell$-part: by \cite[Corollary~11.29]{IsaacsCT} the ratio
of the degree to that of the constituent divides $[Y:X]$, which is prime
to $\ell$ since $Y/X$ embeds in the rational points of a torus. Thus it suffices by \eqref{eq:degree-lift}
to find $h$ distinct such parts in $a$.

If $a$ is unipotent, apply Proposition~\ref{prop:unipotent-degrees}.
Otherwise let $s$ be its semisimple $p'$-label and write
$\mathbf C=C_{\mathbf Y^*}(s)$ and $e=\operatorname{ord}_p(q)$.
The dual derived group is simply connected, so $\mathbf C$ is connected.
Its components are classical or of type $E_6,E_7$, since for
$s\ne1$ in type $E_8$ the root subsystem is proper.
The semisimple element $s$ is \emph{quasi-isolated} in $\mathbf Y^*$
if $C_{\mathbf Y^*}(s)$ lies in no proper Levi subgroup of $\mathbf Y^*$
\cite[\S1.B]{Bonnafe}.

For $Y=E_8(q)$ and $p=5$ with $s$ not quasi-isolated, take the
dual of the proper $F$-stable Levi $C_{\mathbf Y^*}(Z^\circ(\mathbf C))$,
which contains $\mathbf C$, and denote it by $\mathbf M$. Signed Lusztig induction
matches a block of $\mathbf M^F$ with $a$
\cite[Theorem~B$^\prime$]{BR03}, with the same defect groups
\cite[Theorem~7.7]{BDR}. The centralizers of all $st$, for $p$-elements
$t\in\mathbf C^F$, lie in $\mathbf M^*$, so the signed induction
multiplies degrees by $\lvert Y\rvert_{\ell'}/\lvert\mathbf M^F\rvert_{\ell'}$
by the Jordan degree formula and \cite[proof of Proposition~4.7]{KMJordan25}.
Thus it preserves heights and degree $\ell$-parts. Replace $Y$ and $a$
by $\mathbf M^F$ and its corresponding block. The Levi subgroup $\mathbf M$
still has connected center, and $\mathbf C$ is unchanged since
$\mathbf M^*$ contains it. The prime $5$ is good for $\mathbf M$, whose
root system has no component of type $E_8$
\cite[Definition~13.10 and Table~13.11]{CE04}.

Suppose first that $p$ is good for $\mathbf Y$. The prime bounds in
\cite[Hypothesis~1.4.1]{EnguehardJordan} hold: $p\geqslant5$, and
$p\geqslant7$ in type $E_8$. We also verify the Mackey formula for
Lusztig induction and restriction in the groups needed below.
Suppose that $q=2$ and that $X$ is of exceptional type. As above,
$p=5$ or $7$. For these primes $p\mid\Phi_d(2)$ only if
$d=ep^j$ for some $j\geqslant0$, where $e=4$ and $3$, respectively.
By \cite[Theorem~3.4 and Proposition~3.3]{BMSylow}, a cyclotomic factor
$\Phi_d$ of the order polynomial requires a torus of dimension at
least $\deg\Phi_d$. Since $\deg\Phi_{20}=8$ and $\deg\Phi_{21}=12$,
only $\Phi_e$ can contribute to the $p$-part of $\lvert X\rvert$,
except possibly when $X=E_8(2)$ and $p=5$.
In all the other cases the rational points of a maximal $\Phi_e$-torus
contain a Sylow $p$-subgroup, contrary to the nonabelian defect of $c_X$.
In the remaining case $\mathbf Y$ is now a proper Levi subgroup of
$E_8$. If it is not a torus, its connected center has dimension strictly
between zero and eight. A $\Phi_{20}$-torus would have dimension eight
and thus be maximal. The action of $F/2$ on its rational character
lattice would have irreducible characteristic polynomial $\Phi_{20}$,
contrary to the existence of the proper $F$-stable central subtorus.
Thus only $\Phi_4$ contributes to the $5$-part of $\lvert\mathbf Y^F\rvert$,
and the Sylow $5$-subgroups of $\mathbf Y^F$ are again abelian.
The torus case is immediate.
Both contradict the nonabelian defect of $a$.
Consequently $q>2$ or $X$ is classical. In the latter case the Levi
subgroups and connected semisimple centralizers of the classical groups
and their duals have no exceptional components. The Mackey formula
therefore holds in $\mathbf Y$, its dual and the connected reductive
groups obtained from them by these operations, by
\cite[Theorem~3.8(3), (4)]{BonnafeMichelMackey}.

Enguehard's parametrization
\cite[Propositions~1.4.2 and~1.4.5]{EnguehardJordan} identifies a unipotent
block $b$ of $\mathbf C^F$ by the same $e$-cuspidal datum as $a$.
His defect-group comparison \cite[Proposition~4.1.2 and Remark~4.1.3]{EnguehardJordan}
gives isomorphic defect groups for $a$ and $b$.
By \cite[Definition~2.1 and Remark~2.2(3)]{KMInduction}, the pairs are
$e$-Jordan-cuspidal, so the block map of
\cite[Propositions~2.2 and~4.1]{KMJordan25} gives $a=\bar J_1(b)$.

If $p$ is bad for $\mathbf Y$, we are left with quasi-isolated $5$-blocks
of $E_8(q)$ with $s\ne1$. Their defect groups are nonabelian precisely when $5$ divides the corresponding relative Weyl
group order \cite[Theorem~1.2(c) and Propositions~6.10--6.11]{KM}.
All rows for $q\equiv\pm2\pmod5$ have relative Weyl groups of $5'$-order
\cite[Table~8 and Proposition~6.11]{KM}, \cite[Table~6]{KMJordan25}.
For $q\equiv1\pmod5$ the nonabelian cases are rows $1,3,7,10,13,16$
of Table~7 of \cite{KM} and row~$1$ of Table~5 of \cite{KMJordan25};
the cases for $q\equiv-1\pmod5$ follow by the substitution $q\mapsto-q$
(\emph{Ennola duality}; \cite[\S6.3]{KM}, \cite[Theorem~3.3]{BMM93}).
In each of these rows the pair in $\mathbf C$ is $(\mathbf T,1)$,
with Frobenius $\epsilon qI$ on the torus lattice, where $\epsilon=1,-1$
for $e=1,2$, respectively. Thus $a=\bar J_1(b)$ for the principal
block $b$. If $W$ is the Weyl group of $\mathbf C$, the defect group
order of $a$ in these rows is $(q-\epsilon)_5^8\lvert W\rvert_5
=\lvert\mathbf C^F\rvert_5$ by the order formulas. The torus
normalizer has the same $5$-part. Its Sylow $5$-subgroup acts
nontrivially on the $5$-torsion of $\mathbf T^F$, since its image in
$W$ is nontrivial and reduction modulo $5$ is injective on $W$.
Thus $b$ has nonabelian defect groups of the same order as those of $a$.

In both cases the Jordan bijection at $t=1$ sends the unipotent
characters of $b$ into $a$ by \cite[Theorem~1 and Table~1]{KMJordan25}.
Indeed the ambiguity in the block correspondence at $t=1$ requires
type $E_8$ and a Levi of
semisimple rank at least six. Its relative Weyl group acts faithfully
on the lattice of algebraic group homomorphisms from $\mathbf G_m$ to the
connected center, which has rank at most two.
Its order is therefore prime to $p$, since a matrix of order $p\geqslant5$ over
$\mathbb Q$ has minimal polynomial of degree at least $p-1$.
This contradicts the nonabelian defect of $b$ by
\cite[Lemmas~2.6 and~2.9 and proof of Theorem~2.18]{KMHeights}.
The Jordan degree formula (see \cite[Theorem~15.8]{CE04} and
\cite[proof of Lemma~5.4]{MalleQuasisimple}) gives the degree
ratio $\lvert Y\rvert_{\ell'}/\lvert\mathbf C^F\rvert_{\ell'}$ for
corresponding characters. Since $\lvert Y\rvert=\lvert(\mathbf Y^*)^F\rvert$
and $\mathbf C\leqslant\mathbf Y^*$, this ratio is an integer prime to $\ell$.
The formula preserves character $p$-defects and degree $\ell$-parts,
and hence heights since the blocks have equal defect. Proposition~\ref{prop:unipotent-degrees}
now contradicts \eqref{eq:degree-lift} and $k_0(B)<h$.

\subsection{One component in the abelian case}\label{sec:one-component}
We have proved that $p\geqslant7$, $D$ is elementary abelian of rank at least two and
$k(B)=k_0(B)<h$. For any smaller block of positive defect in our ordering,
$k\geqslant k_0\geqslant h$.

By Subsection~\ref{sec:reduced-layer}, the block of $L$ covered by $B$
is not nilpotent, since $L>Z$. Since its defect group $D$ is
abelian, all its characters have height zero and their degrees cannot
all coincide \cite[Theorem~1.1]{KM}, \cite[Theorem~4.1]{MalleNavarroEqual}.
These degrees are products of component degrees, so the conjugate
component blocks have two height-zero degrees $a<b$ in common.

If $r\geqslant2$, put $H=N_G(K_1)$ and choose any block $A$ of $H$
covering the block $d_0$ of $H_0$. Then $A$ has defect group $D$, and all its ordinary irreducible
characters lie under characters of $B$, the unique block covering $d_0$. The permutation
character $1_H^G$ is bounded by $[G:H]=r$, so
$(\chi_H,\chi_H)=(\chi\,1_H^G,\chi)\leqslant r$ for each
$\chi\in\operatorname{Irr}(B)$. Thus $k(A)\leqslant rk(B)$.
On $N=ZK_2\cdots K_r\triangleleft H$, products of height-zero characters
give $r$ characters of distinct degrees $a^{r-1-i}b^i$ ($0\leqslant i<r$),
each with the prescribed central character. Complete each product by
a height-zero character of $K_1$. The resulting characters in the
block of $L$ lie under height-zero characters of $A$, by
\cite[Theorem~9.4]{Navarro} and the $p'$-index. Since
$1<\lvert D:D\cap N\rvert =\lvert D_1\rvert <\lvert D\rvert $, Lemma~\ref{lem:ordinary-sector} and
minimality give at least $h$ characters over each of the $r$ distinct
$H$-orbits on these characters of $N$. This contradicts $rh\leqslant k(A)\leqslant rk(B)<rh$.

Thus $K\triangleleft G$ is quasisimple, $D\leq K$, $G/K$ has
$p'$-order, and $Z(K)\leq Z$. For $S:=K/Z(K)$ we
have $S\leq G/Z\leq\operatorname{Aut}(S)$. Let $c$ be the
block of $KZ$ below $B$. It has defect group $D$, and the fixed
central character identifies its characters with the corresponding
component-block characters.

Among the simple groups of Lie type with exceptional Schur multiplier,
only $F_4(2)$ and $ {}^2E_6(2)$ have noncyclic Sylow $p$-subgroups
for $p\geqslant7$, in both cases at $p=7$
\cite[Tables~2.2, 6.1.3]{GLS}, \cite{SambaleIsotypies}. The block of $K$ has
faithful central character. By \cite[Section~4 and Table~3]{SambaleIsotypies},
the faithful $7$-blocks of noncyclic abelian defect in these covers have
$27$ characters. Since $\lvert G:KZ\rvert \leqslant6$, Clifford theory and
block covering give $k(B)\geqslant\lceil27/6\rceil=5$.

\section{Elementary abelian defect: subsection counts}\label{aux:methods}

\subsection{Subsections and their inertial quotients}
Fix a maximal Brauer pair $(D,b_D)$ for $B$. Since $D$ is abelian,
its inertial quotient $E:=N_G(D,b_D)/C_G(D)$ acts faithfully
on $D$ and controls fusion in $B$.
For $z\in D$, let $E_z$ be the stabilizer of $z$ in $E$ and let $B_z$ be
the block of $C_G(z)$ with $(\langle z\rangle,B_z)\leq(D,b_D)$.
The defect group and inertial quotient of $B_z$ are $D$ and $E_z$.
Brauer's formula gives
\begin{equation}\label{eq:subsection-new}
 k(B)=\ell(B)+\sum_{z\in D^\#/E}\ell(B_z).
\end{equation}
All orbit sums run over representatives. For $z\ne1$, $E_z$ controls
fusion in $B_z$, so the \emph{hyperfocal subgroup} of $B_z$ is $T=[D,E_z]$, generated
by the elements $d^{-1}g(d)$ for $d\in D$ and $g\in E_z$.
If $T$ is cyclic, Watanabe's theorem \cite[Theorem~1.33]{Sambale}
implies that $E_z$ is cyclic and $\ell(B_z)=\lvert E_z\rvert$.
The cyclicity criterion applies in rank two since $D=T\times C_D(E_z)$ and
$1\ne z\in C_D(E_z)$.

If $E$ fixed a nonidentity element of $D$, its $p-1$ nonidentity
powers would belong to distinct orbits. Hence $C_D(E)=1$. For $D=C_p^2$, the Brauer
correspondent $b$ in $N_G(D)$ has the same local inertial quotients
$E_z$ at $z\ne1$, so the two sums in \eqref{eq:subsection-new} agree.
As $k(b)\geqslant h$, it suffices to show $\ell(B)\geqslant\ell(b)$.

\subsection{Rank two and the inductive weight condition}
Suppose $S$ satisfies the \emph{inductive blockwise Alperin weight condition}
at $p$ (\cite[Conjecture~B]{MartinezRizoRossi}) and $D=C_p^2$.
Since $K$ is perfect with $p'$-center, apply
\cite[Corollary~4.3 and Theorem~4.5, with $A=J=G$]{MartinezRizoRossi}.
The quotient blocks dominated by $b$ on $N_G(D)/D$ have defect zero
\cite[Theorem~9.9]{Navarro}.
Thus each $\varphi\in\operatorname{IBr}(b)$ is the inflation of the
reduction of a defect-zero ordinary character of that quotient.
Since $[G:K]$ is prime to $p$, the ordinary constituents on
$N_K(D)/D$ have defect zero by Clifford theory. Also
$D=O_p(N_K(D))$ by the component Brauer correspondent.
Thus $(D,\varphi)$ is a \emph{weight relative to $K$} in the sense of
\cite[Definition~4.4]{MartinezRizoRossi}, and distinct such weights
have distinct $G$-orbits. For the Brauer character $\psi$ corresponding
to the orbit of $(D,\varphi)$ under the cited bijection,
\cite[Definition~3.4 and Theorem~4.5]{MartinezRizoRossi} give
$\operatorname{bl}(\psi)=\operatorname{bl}(\varphi)^G=b^G=B$.
Thus $\ell(B)\geqslant\ell(b)$. This excludes $G_2,{}^3D_4$
\cite[Theorems~A, B]{SchulteBAW}, whose Sylow $p$-subgroups have rank
at most two, and rank-two defect in $F_4$ \cite[Theorem~8.24]{AnHissLuebeck}
and $C_2$ \cite[pp.~1181--1182]{BroughSchaefferFryC2}. In $C_2$
the Sylow $p$-subgroups have rank at most two, and rank two requires
$p\mid q^2-1$ since $p\mid q^2+1$ gives cyclic Sylow subgroups.
For even $q$ use the result of Schaeffer Fry recalled there, and for
odd $q$ use Theorem~1.1 of the same paper. In $G_2(q)$ with $q<5$ the Sylow $p$-subgroups
are cyclic. The exceptional covers were treated in Section~\ref{sec:remaining}.

\subsection{Diagonal and monomial actions}\label{aux:abelian-inertia}
View $D=C_p^j$ as a vector space and put $x=p-1$. A \emph{monomial action}
permutes the coordinate lines of some basis; equivalently, its matrices
in that basis have exactly one nonzero entry in each row and column. Suppose $E$ preserves each
coordinate line. Let $a_i$ be the order of
the subgroup fixing all other lines pointwise, and put $a=\min_i a_i$.
A vector with no zero coordinates has trivial stabilizer. If the only
zero coordinate of $z$ is coordinate $i$, then $\lvert E_z\rvert=a_i$ and
$[D,E_z]$ lies in the $i$-th line, so the orbit contributes $a_i$.
Since $\lvert E\rvert\leqslant x^{j-1}a$,
\begin{equation}\label{eq:split-new}
 k(B)-\ell(B)\geqslant\frac{x^{j-1}}{\lvert E\rvert }\Bigl(x+\sum_i a_i^2\Bigr)
 \geqslant x/a+ja\geqslant2\sqrt{jx}.
\end{equation}
In particular a reducible action on a plane is excluded by Maschke's
theorem.

\begin{lemma}\label{lem:monomial-count}
Suppose $D=C_p^j$ with $j\geqslant2$, and in some basis
$E\leq\mathbb F_p^\times(\mu_e^j\rtimes\mathfrak S_j)$,
where $e\geqslant2$ divides $p-1$ and $\mu_e$ is the scalar group of
order $e$. If $\ell(B)\geqslant e/2-1$ for $j\geqslant3$, or
$\ell(B)\geqslant e-1$ for $j=2$, then $k(B)\geqslant h$.
\end{lemma}
\begin{proof}
Put $t=x/e$. For vectors with $i$ nonzero coordinates, the multiset
of their cosets in $\mathbb F_p^\times/\mu_e$, up to common
multiplication, is constant on each orbit. This gives at least
$t^{-1}\binom{t+i-1}{i}$ orbits. For $j\geqslant3$,
the sum of the first three bounds is $2t+((t-3)^2+2)/6$. Hence
there are at least $2t+1$ orbits and $k(B)\geqslant e/2+2t\geqslant2\sqrt{x}$.
For $j=2$, \eqref{eq:split-new} applies if $E$ preserves both axes.
Otherwise the two coordinate projections of the diagonal subgroup
have order $m$ and their kernels have order $a$, where $a\mid e$.
Put $r=x/m$. The axes contribute $ra$. The diagonal subgroup acts
freely on vectors with both coordinates nonzero and has $rx/a$ orbits
on them. If $f$ of these orbits are
fixed by the quotient of order two, they contribute two each, and the
remaining pairs contribute one each. Thus
\[
 k(B)-\ell(B)=r\bigl(a+x/(2a)\bigr)+3f/2.
\]
If $r>1$, the first term is at least $2\sqrt{2x}$. For $r=1$,
we have $\ell(B)+3f/2\geqslant a$: if $a<e$, use $\ell(B)\geqslant e-1$;
if $a=e$, the diagonal subgroup is $\mathbb F_p^\times\mu_e^2$
and the quotient acts by inversion on the $t$ ratio cosets. Thus
$f=1+\mathbf1_{2\mid t}$. In both cases
$k(B)\geqslant2a+x/(2a)\geqslant2\sqrt{x}$.
\end{proof}

\subsection{Linear twists and the number of Brauer characters}\label{aux:brauer-fusion}
Use the notation of Subsection~\ref{sec:one-component}, with $N:=KZ$, $C:=G/N$,
and $U$ the inertial quotient of $c$. Let $f_B=e_{b_D}$ for the maximal
$B$-Brauer pair $(D,b_D)$ fixed above. Since $e_Be_c=e_B$, we have
$f_B\operatorname{Br}_D(e_c)=f_B$. Choose a block summand $f_c$
of $\operatorname{Br}_D(e_c)$ covered by $f_B$. Then $(D,f_c)$ is maximal for $c$, and its conjugacy
class under $N$ is $G$-invariant, so $X_0=N_G(D,f_c)$ maps onto $C$.
Let $K_0$ be the image of $X_0\cap C_G(D)$ in
$C$ and let $\widetilde E$ be the image of $X_0$ on $D$. Then
\[
 U\triangleleft\widetilde E,\qquad
 \widetilde E/U\cong C/K_0,\qquad E\leq\widetilde E.
\]
For the last inclusion, the blocks covered by $f_B$ form one
$C_G(D)$-orbit. Multiplying an element stabilizing $f_B$ by a suitable
element of $C_G(D)$ makes it stabilize $f_c$ without changing its action
on $D$. Each local block has defect group $D$, which is central in the respective
centralizer. Consequently each of these blocks has a unique Brauer character.
The unique irreducible Brauer character of the block with idempotent
$f_c$ has inertia subgroup $X_0\cap C_G(D)$ in $C_G(D)$. Tensoring with
linear characters trivial on this subgroup fixes the Clifford correspondent
and hence $f_B$. These characters fix $B$ because twisting commutes with $\operatorname{Br}_D$.
For a cyclic quotient $\pi:C\to F_1$ with kernel $J$, write $a$ for
the number of linear characters of $F_1$ that fix $B$. Then
\[
 \lvert E\rvert\mid\lvert U\rvert[C:K_0],\qquad
 [F_1:\pi(K_0)]\mid a,\qquad
 \lvert E\rvert\leqslant a\lvert J\rvert\lvert U\rvert.
\]
The same argument for abelian $C$ and all its linear characters gives
$\lvert E\rvert \mid a\lvert U\rvert $, with $E=\widetilde E$ if equality holds.

For a $C$-orbit $O$ on $\operatorname{IBr}(c)$, take a point
stabilizer $T$. Modular Clifford theory parametrizes the Brauer
characters above $O$ by simple modules of a twisted group algebra
of $T$. If $T_1$ stabilizes a constituent of such a module on $T\cap J$,
the constituent extends to $T_1$ by rescaling a lift of a generator
of the cyclic quotient $T_1/(T\cap J)$. A twisted group algebra of a
$p'$-group has at most as many simple modules as the group has
conjugacy classes, so $[T:T_1]\leqslant k(T\cap J)$. The linear
characters of $F_1$ that fix the induced character are precisely
those trivial on $\pi(T_1)$. Their number is $[F_1:\pi(T)][T:T_1]$.
Each orbit $O$ lies below some irreducible Brauer character of $B$. Under a subgroup of
order $b$ of the twist group fixing $B$, the orbit of a character
induced from $T_1$ has size $b/\gcd(b,[F_1:\pi(T)][T:T_1])$.
In particular $O$ contributes at least
$a/([F_1:\pi(T)]k(T\cap J))$ to $\ell(B)$.

For abelian $C$, write $\beta$ for the factor set of the twisted
algebra of $T$. All its simple modules have degree $d_O$, with
$d_O^2=\lvert T:\operatorname{rad}\beta\rvert$, where the
\emph{radical} $\operatorname{rad}\beta$ consists of the $t\in T$ such that
$\beta(t,x)=\beta(x,t)$ for every $x\in T$. The linear characters of $C$ act transitively on the
simple modules, by restriction to that radical. The intersection of
this orbit with $\operatorname{IBr}(B)$ is one orbit for the stabilizer
of $B$. Hence, with $a$ now counting all linear twists fixing $B$,
\begin{equation}\label{eq:abelian-twist}
 \ell(B)=a\sum_O\frac{1}{\lvert O\rvert d_O^2},\qquad \lvert O\rvert d_O^2\mid a,
 \qquad \lvert E\rvert \mid a\lvert U\rvert .
\end{equation}
Suppose either that $C$ is cyclic and all orbits have length at
most two, or that $C$ has a subgroup $J$ of order two such that
$C/J$ is cyclic and $C$ and $J$ have the same orbits. In the second case
$C$ is abelian. For orbits of length two the stabilizer is cyclic.
At fixed points the radical of the commutator pairing on $C$ has index
at most four, as is seen from a generator of $J$ and a lift of the
cyclic generator. Hence $d_O^2$ is $1$ or $4$, with $4$ possible only
at fixed points. Set $n=\ell(c)$. Then
\begin{equation}\label{eq:loss-four}
 \ell(B)\geqslant
 \begin{cases}
 an,&a\text{ odd},\\
 a(n+3(n\bmod2))/4,&a\equiv2\pmod4,\\
 an/4,&4\mid a.
 \end{cases}
\end{equation}
Indeed for $a\equiv2\pmod4$ all $d_O=1$ and there are at least
$n\bmod2$ fixed points. In all cases $\ell(B)\geqslant an/4$ and
$\ell(B)\geqslant n/2$.

An \emph{integral basic set} for $c$ is a subset of $\operatorname{Irr}(c)$
whose restrictions to the $p$-regular classes form a $\mathbb Z$-basis
of the lattice spanned by $\operatorname{IBr}(c)$ \cite[Definition~14.3]{CE04}.
If the basic set is stable under the acting group, restriction identifies
the free abelian group on this basis, with its permutation action, with
the corresponding lattice on $\operatorname{IBr}(c)$.
The rank of the sublattice fixed by a subgroup gives its number of orbits,
and the trace of a group element gives its number of fixed points. No equivariant bijection of the two bases is needed. If the square of a generator of cyclic $C$ fixes the basic set
pointwise, all $C$-orbits have length at most two. For $J\leq C$, the
$J$- and $C$-orbit partitions coincide on one basis exactly when they
coincide on the other.

\subsection{Irreducible actions in rank two}\label{sec:finite-counts}
For $D=C_p^2$ set $P=p^2-1$ and $v=\lvert E\rvert $. The point stabilizer
formula gives $k(B)-\ell(B)\geqslant\lceil P/v\rceil+\mathbf1_{v\nmid P}$.
If $v\mid M$ and $P/M>1/2$, it follows that
\begin{equation}\label{eq:divisor-plane}
 k(B)-\ell(B)\geqslant\lceil P/M\rceil+\mathbf1_{M\nmid P}.
\end{equation}
Indeed, if $v<M$ then $P/v\geqslant2P/M$ and
$\lceil2P/M\rceil\geqslant\lceil P/M\rceil+1$.

Assume the orbit conditions of \eqref{eq:loss-four} and $n=k(U)$.
The projective image $H$ of $U$ is cyclic, dihedral or isomorphic to
$A_4,S_4,A_5$ by \cite[Introduction and \S1]{Beauville}. Let $z$ be the
order of the scalar subgroup of $U$. Then $n/z$ equals
$m,(m+3)/2,7/2,4,9/2$, respectively, with $m$ the cyclic or rotation
order. Indeed a conjugacy class of $H$ lifts to $z$ classes of $U$
unless it consists of involutions with noncyclic centralizer in $H$.
In that case it lifts to $z/2$ classes because exchanging the two
eigenlines negates a lift. In particular $z$ is even if $H$ contains
a Klein four subgroup.
By \eqref{eq:abelian-twist} and \eqref{eq:loss-four},
\[
 k(B)\geqslant an/4+P/(a\lvert U\rvert )\geqslant\sqrt{P\,n/\lvert U\rvert }.
\]
If $a$ is odd the first term improves to $an$, which suffices since
$n/\lvert U\rvert \geqslant3/40$ (at $p<13$ the bound with odd $a$ suffices except
possibly $H=A_5$, where $n\geqslant9$). For even $a$, cyclic groups
are excluded by the displayed inequality. For dihedral groups it
suffices if $p\geqslant13$, or $m\leqslant3$ for $p=7$ and $m\leqslant9$ for $p=11$. In the remaining cases $m\mid p\pm1$ is even, so
$az\geqslant4$ and $\ell(B)\geqslant\lceil(m+3)/2\rceil\geqslant h-1$.

For $A_4,S_4,A_5$ the same inequality suffices for $p\geqslant13,23,53$,
respectively. Put $s=az/4$, a positive integer, so $v\mid4s\lvert H\rvert $.
For $A_4$ and $S_4$, $s\geqslant2$ gives $\ell(B)\geqslant h-1$
in the remaining range. For $A_5$ it suffices if $s\geqslant3$.
The remaining cases follow from \eqref{eq:loss-four} and
\eqref{eq:divisor-plane}. If $P/M\leqslant1/2$, use one
nonidentity subsection instead.
\[
\begin{array}{c|r|r|r|l|l}
 H&s&M&\text{lower bound on }\ell(B)&p&\text{exceptions}\\\hline
 A_4&1&48&5&7,11&\text{none}\\
 S_4&1&96&4&7,11,13,17,19&17\\
 A_5&1&240&6&11,19,29,31,41&31\\
 A_5&2&480&9&11,19,29,31,41&\text{none}
\end{array}
\]
Here $\lvert H\rvert \mid P$, and for $s=1$ we have $a=z=2$. In each exception
$v=M=a\lvert U\rvert $ (otherwise $v\leqslant M/2$ suffices), hence $U\leq E$.
For $A_5$ the projective image must be $A_5$ and the scalar order four
cannot divide $30$. For $S_4$ the projective image must be $S_4$ and the
scalar order is four. A lift in $U$ of a projective involution has
square $\pm I$ and eigenvalues in $\mu_4\subseteq\mathbb F_{17}^\times$.
Rescaling gives a nonidentity point stabilizer, which adds one to the
estimate and excludes the row.

\section{Defect tori and orbits of inertial quotients}\label{sec:defect-tori}

We work with the component block on the simply connected cover
$X=\mathbf X^F$, whose center has $p'$-order in the remaining types.
The preimage of a $p$-subgroup under a central $p'$-quotient is the
direct product of its unique Sylow $p$-subgroup and the central kernel.
Normalizers, centralizers and local blocks in the specified central
summand correspond. Adjoining $Z$ with its fixed central character
also preserves the defect group, inertial action and character set.
Write $e:=\operatorname{ord}_p(q)$ unless otherwise stated.
Inner-diagonal, ordinary diagram and field automorphisms admit lifts to
the algebraic cover commuting with $F$ \cite[Definition~2.5.13 and
Theorems~2.5.12, 2.5.14(g)]{GLS}. We use their actions on the lattices of the
\emph{root datum} associated with a maximal torus $T$: the character lattice
$\operatorname{Hom}(T,\mathbf G_m)$ and the \emph{cocharacter lattice}
$\operatorname{Hom}(\mathbf G_m,T)$, where the homomorphisms are algebraic,
with their natural perfect pairing and corresponding roots and coroots
\cite[\S1.9]{CarterFinite}. The \emph{root lattice} is generated over
$\mathbb Z$ by the roots, and the \emph{weight lattice} consists of the
vectors in their rational span pairing integrally with every coroot
(\cite[\S22.8, p.~464]{MilneAG}).
A field power induces scalar multiplication by a power of the defining
prime on the lattices. This need not be an integral lattice automorphism,
but its reduction modulo $p$ is invertible. An ordinary diagram map
permutes the simple roots and corresponding coroots.

The Brauer correspondent in $N_X(D)$ has defect group $D$, so
$D$ is \emph{radical} in $X$, that is, $O_p(N_X(D))=D$. Since $p$ is good, $p\nmid\lvert Z(X)\rvert$ and
$\mathbf X^*$ is adjoint, \cite[Lemma~3.2(i),(iv)]{RossiBrauerComplex} and
\cite[Condition~3.23 and Proposition~4.12(a)]{FMZGeneric} identify
$\mathbf L:=C_{\mathbf X}(D)$ as a connected Levi and give
$D=Z(\mathbf L)^F_p=Z^\circ(\mathbf L)^F_p$. The Levi simple roots
span a direct summand of the root lattice, whose index in the weight
lattice is prime to $p$, giving the second equality.
Set $S_0:=Z^\circ(\mathbf L)$. On its cocharacter lattice write $F=qf$,
where $f$ is the finite-order factor of Frobenius on the lattice. Then $D$ is identified with the kernel of
$qf-1$ on the cocharacter lattice modulo $p$. An automorphism normalizing $D$ preserves
$\mathbf L$ and $S_0$. Composing with conjugation in $\mathbf L$ over
the algebraic closure, we may also arrange that it preserves a maximal
torus. This conjugation fixes $S_0$ pointwise. On the cocharacter
lattice of $S_0$, the automorphism acts as a field scalar times
the restriction of a root-system isometry commuting with $f$.
This describes the actions of $\widetilde E,E$ and $U$ in
Subsection~\ref{aux:brauer-fusion}. For elements of $U$, the field scalar is one.

Suppose that $\Phi_e(q)$ is the only cyclotomic factor of the group order divisible by $p$
\cite[condition $(*)$, \S2]{Malle}.
Apply \cite[Theorem~2.6 and Propositions~2.3, 2.4, 2.7(a), 3.1]{Malle}
to the specified block on $X$. It has a maximal pair
$(D,b_{\mathbf L^F}(\lambda_0))$ for an $e$-cuspidal pair
$(\mathbf L,\lambda_0)$, with $\lambda_0$ the unique character of the
local block having $D$ in its kernel, and
\begin{equation}\label{eq:actual-torus}
 D=(S_e^F)_p,\quad S_e=Z^\circ(\mathbf L)_{\Phi_e},\qquad
 U=N_X(\mathbf L,\lambda_0)/\mathbf L^F.
\end{equation}
Here $S_e$ denotes the largest $F$-stable subtorus of $S_0$ of the
cyclotomic type defined by $\Phi_e$. Its rational cocharacter space is
$\ker\Phi_e(f)$ on that of $S_0$. Reducing the action on this subspace modulo $p$ gives
$\dim S_e=j\varphi(e)$ for $D=C_p^j$, where $\varphi$ is Euler's totient function. By \cite[Proposition~3.6 and its proof]{Malle},
\begin{equation}\label{eq:actual-basic}
 \ell(c)=k(U),\qquad
 \Omega=\operatorname{Irr}(c)\cap\mathcal E(X,s)
 \text{ is an integral basic set}.
\end{equation}
Here $s$ is the semisimple $p'$-element labelling $c$. Condition $(*)$
holds in the types $E_6,{}^2E_6,E_7,E_8$ for $p\geqslant7$ except when
$p=7$, $e=1,2$ in $E_7,E_8$, as is seen from the \emph{basic degrees} (the degrees
of homogeneous algebraically independent generators of the complex
reflection invariants of the Weyl group; see \cite[p.~162]{SpringerRegular}).

\subsection{Monomial actions in classical groups}\label{sec:natural-defect}
In types $B,C,D,{}^2D$, suppose the automorphisms are induced by
semilinear similarities of the natural module. The connected
centralizer of $D$ has a general linear factor for each pair of
inverse nontrivial weights and a symplectic or connected orthogonal
factor on the trivial-weight space. The paired general linear
factors act in characteristic two by elements $g$ for which
$\operatorname{rank}(g-I)$ on the natural module is even.
If the trivial-weight factor is $\operatorname{SO}_2$, its rational
$p$-part is trivial because $D$ is the full central $p$-part of
the Levi and acts trivially on that space. An \emph{isogeny} of algebraic
groups is a surjective homomorphism with finite kernel; it is central if the
kernel is contained in the center. Central isogenies of
$2$-power degree induce isomorphisms on the torus $p$-parts.

On the weight pairs Frobenius acts as $q$ times a signed permutation.
A cycle of length $b$ with sign product $\eta$ contributes a cyclic
subgroup of order $(q^b-\eta)_p$ to $D$. When nontrivial this order is
$p$. The resulting coordinate lines in $D$ are permuted by natural
automorphisms normalizing $D$, which act on them by $\pm q^i$ up to a
common field scalar.
For $e_0=\lvert \langle q,-1\rangle\rvert $ we obtain
$E\leq\mathbb F_p^\times(\mu_{e_0}^j\rtimes\mathfrak S_j)$
and, by lifting the exponent, $v_p(q^{\operatorname{ord}_p(q)}-1)=1$.
If $q\equiv\pm1\pmod p$, then $e_0=2$ and $\ell(B)\geqslant1$ gives
the desired bound by Lemma~\ref{lem:monomial-count}, for any
semisimple element $s$ labelling the block. In split $D_4$ the same argument applies when
the diagram image contains no three-cycle, since it is then
conjugate into the natural graph subgroup.

\subsection{\texorpdfstring{Cyclotomic orders one and two in types $E_6,E_7,E_8$}{Cyclotomic orders one and two in types E6, E7, E8}}
Suppose $e=1,2$. When $f$ has $p'$-order, the eigenspace projector
for $1$ or $-1$ and the average over $W(\mathbf L)$ give orthogonal
direct summands over the $p$-adic integers $\mathbb Z_p$. The root form is perfect at $p$.
The Weyl-group orders involved are prime to $p$ except possibly
for $p=7$. If $p=7$ and $j\geqslant3$, the Levi has semisimple rank
at most five and its Weyl group again has $7'$-order. The rank-two
argument uses the rational plane action alone.

For $p=7$, suppose $k(B)<5$. If $\ell(B)=1$, K\"ulshammer's theorem
\cite[Theorem~A, p.~190]{KulshammerSmall} gives
$\lvert D\rvert=k(B)\leqslant4$, contrary to positive defect. Hence $\ell(B)\geqslant2$ and there are at most
two nonzero vector orbits. Thus $E$ acts irreducibly, since two invariant
summands would distinguish vectors with either or both components nonzero. If
$7\mid\lvert f\rvert$, the rational action of $f$ on the center
lattice, of rank at most eight, has a unique six-dimensional summand
with characteristic polynomial $\Phi_7$ or $\Phi_{14}$.
Its intersection with the lattice defines a subtorus invariant under
the normalizing action. Since $q\equiv\pm1\pmod7$, the group of fixed
points of the subtorus has $7$-part of order one or seven.
Order seven would give an invariant line in $D$. Thus the fixed points
of the subtorus have order prime to seven. By Lang's theorem,
$D$ maps isomorphically onto the Sylow $7$-subgroup of the fixed points
of the quotient torus, whose lattice has rank at most two and whose
finite Frobenius part has order prime to seven.

\paragraph{Ranks at least three.}
On the rank-$j$ eigenspace the projective image of $E$ preserves
the sets of lines of zero, square and nonsquare norm. Let $m$ be
its order and $N_0$ the number
of isotropic lines. Denote the two other sizes by $N_+\geqslant N_-$.
For $j=2t+1$ these sizes are
$(p^{2t}-1)/(p-1),(p^{2t}+p^t)/2,(p^{2t}-p^t)/2$.
For $j=2t$ they are $N-2a,a,a$, where $N=(p^j-1)/(p-1)$ and
$a=(p^{j-1}-\epsilon p^{t-1})/2$, with $\epsilon=1$ for a split
quadratic form (one with a $t$-dimensional subspace on which the form
vanishes) and $\epsilon=-1$ otherwise. These formulas follow by counting
vectors in a quadratic space. If $n_v$ vectors have norm $v$ in
dimension $d$, adjoining a hyperbolic plane raises the count to
$pn_v+(p-1)p^d$.
The root-system isometries inducing the action up to field scalars
restrict to a finite subgroup of $\operatorname{GL}_j(\mathbb Q)$ on
the rational eigenspace. Adjoin $-I$ to this subgroup. Reduction on
the lattice at $p$ followed by passage to projective transformations
kills $-I$, so $m$ divides half the order of the enlarged group.
By Minkowski's bound \cite[Theorem~1(i)]{SerreOrders} in ranks up to
seven and $W(E_8)/\langle-I\rangle$ in rank eight, $m$ divides
\[
 M=24,\quad 576\text{ or }960,\quad 5760,\quad
 1451520,\quad 2903040,\quad 348364800
 \qquad(j=3,\ldots,8).
\]
Indeed in rank four Minkowski gives $2880$, but $45\nmid m$.
Otherwise the rational group has elements $g$ of characteristic
polynomials $\Phi_5$ and $\Phi_3^2$. For the latter, a subgroup
of order nine must be $C_3^2$ and acts faithfully on two rational
planes, so choose $g$ outside both kernels. For either $g$ we have $\det g=1$. For the Gram matrix $A$,
$A(g-g^{-1})$ is skew-symmetric and $\det(g-g^{-1})=\det(I-g)\det(I+g)$, so $5\det A$ and $9\det A$
would both be squares, an impossibility.

For $p\geqslant29$, $p^{j-1}/M\geqslant2\sqrt{p-1}$ by monotonicity.
For $p=7$ each nonisotropic set requires two orbits since $7\mid N_\pm$ but $7\nmid m$.
For $p=11,13,17,19,23$, put $T_0=\{0\}$ and
$T_{b+1}=T_b\cup\{t+d:t\in T_b,\ d\mid M\}$ for $b=0,1,2$.
Each norm set contributes at least $1+\#\{1\leqslant b\leqslant3:
N_i\notin T_b\}$ orbits since orbit lengths divide $M$.
Summing these three bounds and minimizing over $j$, both choices
of $M$ in rank four and both signs gives $7,8,10,10,9$ respectively.
Adding one gives the result.

\paragraph{Defect groups of rank two.}
A finite rational plane group preserves a positive definite form.
Its rotation orders are $1,2,3,4,6$ and its projective image is one
of $1,C_2,C_3,V_4,S_3$. Rational reflections give all projective
involutions in $S_3$ and at least two in $V_4$. Put
$P=E/(E\cap\mathbb F_p^\times)$ and
$d=(p-1)/\lvert E\cap\mathbb F_p^\times\rvert $. Write $\mathbb P(D)$
for the set of lines in $D$. For a line $L$, let $s_L$
be the order of the stabilizer of a nonzero vector on $L$, and
let $r_L$ be the order of the stabilizer of $L$ in $P$. The orbit of
$L$ lifts to $ds_L/r_L$ vector orbits. The rank-two subsection formula gives
\begin{equation}\label{eq:plane-lines}
 k(B)-\ell(B)=\frac{d}{\lvert P\rvert }\sum_{L\in\mathbb P(D)}s_L^2.
\end{equation}
If $d\geqslant\lvert P\rvert /2$, the right side is at least $(p+1)/2$.
For the other cases, put $\eta=\mathbf1_{p\equiv1\bmod3}$ and
use the following bounds.
\[
\begin{array}{c|l}
(P,d)& k(B)-\ell(B)\text{ at least}\\\hline
(V_4,1)&(p+1)/4+3\\
(C_3,1)&(p+1+16\eta)/3\\
(S_3,1)&(p+19+16\eta)/6\\
(S_3,2)&(p+1+16\eta)/3+3\mathbf1_{p\equiv3\bmod4}.
\end{array}
\]
The projective stabilizer of a point is cyclic, and distinct
maximal split cyclic subgroups have disjoint pairs of eigenlines.
For $d=1$ each split involution adds $2(2^2-1)$ to the sum in
\eqref{eq:plane-lines} and each split subgroup of order three
adds $2(3^2-1)$.
For $d=2$ each eigenvalue of a lift of a split three-cycle lies in
the scalar subgroup since its cube does. If $p\equiv3\pmod4$, one eigenvalue of each
reflection lift can be rescaled to one. The table also applies
when the projective image is a subgroup of $S_3$ in which the
elements of orders two and three have both eigenlines over
$\mathbb F_p$.
The table and $\ell(B)\geqslant1$ give the bound when $\eta=1$ or
$P=V_4$. For $\eta=0$ and $d=1$, completing the square gives
$\ell(B)\leqslant2$ in a counterexample, with $\ell(B)=1$ at $p=17$.
For $d=2$, only $p=17$ with $\ell(B)=1$ can remain. This also
excludes $p=7$ for the quotient torus.

In the remaining planes, $p\geqslant11$ and \eqref{eq:actual-basic}
holds. The cyclic field quotient of $C=G/KZ$ has kernel
$J\leq S_3$ (diagonal and graph automorphisms). The square of the field scalar is the multiplier of the quadratic
form. This defines a character $\mu$ of the cyclic quotient, trivial on the
image of $C_G(D)$ because the rational part is an isometry and
$q^2\equiv1\pmod p$. Its image has order
$v\mid(p-1)/2$. The resulting $v$ linear twists fix $B$ by the Brauer
map. Let $v_0$ be the order of the subgroup of twists fixing every character
in $\operatorname{IBr}(B)$. Then $v/v_0\mid2$.
For each $C$-orbit $O$ on $\operatorname{IBr}(c)$, the calculation preceding
\eqref{eq:abelian-twist} shows that $v_0$ divides
$[F_1:\pi(T)][T:T_1]$, where the first factor divides $\lvert O\rvert $ and the
second is at most three since $k(T\cap J)\leqslant3$.
Since $\eta=0$, we have $3\nmid v_0$. It follows that $v_0\mid2\lvert O\rvert $
for each $O$ and hence
$v_0\mid2\ell(c)$. The projective image of $\widetilde E$ is $C_3$
or $S_3$, so its normal subgroup induced by $U$ is $1,C_3$ or $S_3$. Its rational scalar kernel has order at most two,
and $k(U)\in\{1,2,3,6\}$ by the plane class count. Thus $v_0\mid4$.
For $d=1$ the full scalar group forces $v=(p-1)/2\mid8$, leaving
$p=17$, where $\ell(B)=1$ forces $v=v_0\mid4$, a contradiction.
For $d=2$ and $p=17$, a lift of a projective reflection has the
form $\lambda R$ with $R$ a rational reflection. A nonsquare $\lambda$ would give
multiplier order eight, again impossible. All reflection eigenvalues
are consequently in the scalar subgroup (the squares, including $-1$).
The six reflection eigenlines add at least six to the last line of
the table, excluding this final plane.

\subsection{\texorpdfstring{Root hyperplane counts in $F_4$ and $D_4$}{Root hyperplane counts in F4 and D4}}
In type $F_4$, rank at least three requires $e=1,2$ by the
basic degrees $2,6,8,12$. Conjugate $D$
into the $p$-torsion of a torus containing a Sylow $p$-subgroup,
with Frobenius $qI$ or $-qI$. After correction in the connected
centralizer of $D$ and removal of a scalar, the normalizing action
permutes the hyperplanes orthogonal to the roots. An exceptional graph--field
map may exchange long and short roots. The projective group is
contained in the group generated by the images of $W(F_4)$ and
$R(a,b,c,d):=(a+b,a-b,c+d,c-d)$. The map $R$ exchanges the two root
lengths, has square $2I$ and normalizes
the Weyl group. Up to scalars and the Weyl group, a root-line
normalizer preserves a chamber and acts by a symmetry of the Coxeter
diagram. Thus there are at most two Weyl cosets and the projective
order is at most $1152$. The actions have $p$-integral representatives
for $p\geqslant7$.

If $D$ has rank three, some root vanishes on $D$, since otherwise $C_{\mathbf X}(D)$
is the full torus and the radical subgroup $D$ would contain the rank-four
$p$-part of that torus. The vanishing root line is unique, since distinct root lines remain
distinct modulo $p\geqslant7$.
To describe the stabilizer action on the hyperplane, send a short
root to a coordinate root and use $R$ for a long root. The stabilizer
permutes the three perpendicular short coordinate-root lines and
acts by signed permutations on the three coordinates. Its projective
order is at most $24$, giving
$k(B)\geqslant1+(p^2+p+1)/24\geqslant2\sqrt{p-1}$ for $p\geqslant11$.
For $p=7$, $(1,0,0),(1,1,0),(1,2,0),(1,1,1)$ represent distinct
orbits under signed permutations and scalars.

In rank four count fixed points in the projective group generated by
$W(F_4)$ and $R$. Each root reflection fixes $p^2+p+2$ points.
Each ordered product of two distinct root reflections is a
nonidentity rotation fixing the $p+1$ points common to their mirrors. Each pair consisting of such a product and a fixed point is counted
at most four times. Weyl matrices remain distinct modulo $p$ since
their columns are short roots. Of the two lifts only one fixes
a given nonzero vector on the common line. The products have
determinant one, distinguishing them from reflections even up to sign.
For this lift $g$, $(g-I)\mathbb Q^4$ contains both roots and at most
four root lines ($G_2$ is excluded by root lengths), and the first
reflection determines the second. Hence Burnside's lemma gives at least
\[
 \frac{(p+1)(p^2+1)+24(p^2+p+2)+24\cdot23(p+1)/4}{1152}
\]
orbits. This exceeds two for $p=7$, when $\ell(B)\geqslant2$ in a
counterexample, and exceeds $2\sqrt{p-1}-1$ for $p\geqslant11$
by comparison of values and derivatives.
The same four-dimensional argument applies to full split $D_4$ toral
defect with $q\equiv\pm1\pmod p$, including the order-three diagram
automorphisms, since the root
isometry group is $W(F_4)$ and the corresponding projective group is
no larger than the one just used.

\subsection{\texorpdfstring{Type $E_6$ with $\operatorname{ord}_p(\epsilon q)=3$}{Type E6 with ord-p of epsilon q equal to 3}}\label{sec:cubic-lines}
Write $\epsilon=1,-1$ for the split and twisted forms and suppose
$\operatorname{ord}_p(\epsilon q)=3$. Choose a \emph{Coxeter element} $c_0$
of $W(E_6)$, a product of the simple reflections in which each occurs
once, and set $f_0=c_0^4$. Then $f_0^2+f_0+I=0$ and the order
formula has multiplicity three at the cyclotomic factor in question.
The torus with finite Frobenius part $\epsilon f_0$ therefore contains
a Sylow $p$-subgroup. Conjugate $D$ into it. By \eqref{eq:actual-torus}
$Z^\circ(\mathbf L)$ has dimension $2j$, with $j=2$ or $3$.

If $j=2$, the centralizer has semisimple rank two. Its root system
must be $A_2$, since $f_0$ has no fixed point and the root isometries
of $A_1^2$ have $2$-power order. The roots perpendicular to this
$A_2$ form $A_2^2$ by Appendix~\ref{sec:integer-checks}. The sum of
the three $A_2$ root lattices has index three in the $E_6$ root lattice.
The dual of this sum modulo the sum itself is $\mathbb F_3^3$, with
nonzero coordinate norms $2/3$ modulo $2$. Since the $E_6$ root lattice
is even, its image in this quotient is a subgroup of order three on
which the induced quadratic form vanishes. Hence its nonzero elements
have three nonzero coordinates. After choices of signs it is generated
by $(1,1,1)$. Thus the signs of an isometry on the three quotient
coordinates agree up to permutation. On each of the two complementary
$A_2$ spaces $f_0$ is a rotation of order three (it cannot interchange them).
Choose their directions alike by Weyl conjugation. The commuting
isometries act on these spaces by rotations of order dividing six,
with the same sign on the two quotient coordinates, and may interchange the two spaces.
The resulting projective image on the two-dimensional space $D$ is contained
in $S_3$, with split three-cycles and involutions. Indeed, after
removing a common scalar, a swapping lift has square in $\mu_3$,
which consists of squares in $\mathbb F_p^\times$.
The plane estimates for $\eta=1$ apply.

For $j=3$, $\mathbf L$ is the torus. The projective action is contained
in that of $C_{W(E_6)}(f_0)$ of order $648$, since the diagram involution
lies in $-W$. Since $\langle f_0\rangle$ acts by scalars, there are at least
$(p^2+p+1)/216$ projective orbits, enough for $p\geqslant61$
as $p^{3/2}>432$. For the smaller primes $p\equiv1\pmod3$, namely
$7,13,19,31,37,43$, the full centralizer has $3,5,7,11,15,17$ line
orbits respectively (Appendix~\ref{sec:integer-checks}). For $p=7$ we have
$\ell(B)\geqslant2$ in a counterexample.

It remains to consider $p=13,19$. The orbit lengths are respectively
$9,12,36,54,72$ and $9,12,36,72,72,72,108$. A counterexample requires
$\ell(B)=1$ and each line orbit to lift to a single $E$-orbit on
nonzero vectors. Taking least common multiples forces
$\lvert E\rvert=216(p-1)$, so $E$ is the full inverse image of the
projective group. Each line stabilizer element thus lifts uniquely
to fix a chosen nonzero vector on the line.
For a nonzero vector $z$ on a line in the longest projective orbit,
the stabilizer $E_z$ has order three or two and $[D,E_z]$ is one-dimensional
by Appendix~\ref{sec:integer-checks}. Watanabe's theorem then gives
$\ell(B_z)=3$ or $2$ for such a vector $z$, excluding both primes.

\section{Morita reduction to quasi-isolated elements}\label{aux:levi-geometric}

The remaining cases are $B,C,D,{}^2D$ with natural automorphisms and
$q\not\equiv\pm1\pmod p$, split $D_4$ with diagram automorphisms of order three, and
$E_6,{}^2E_6,E_7,E_8$ at the remaining orders. Let $c_K$ be the block
of $K$ below $B$ and $s\in(\mathbf X^*)^{F^*}$ a semisimple $p'$-element
labelling its inflation to $X$.

Suppose $s$ is not quasi-isolated. Set $C_s=C_{\mathbf X^*}(s)$
and $\mathbf L^*=C_{\mathbf X^*}(Z(C_s)^\circ)$. The connected
center of every Levi subgroup containing $C_s$ lies in $Z(C_s)^\circ$, so
$\mathbf L^*$ is a proper $F^*$-stable Levi containing $C_s$.

\subsection{Automorphisms of the rational Levi series}
Choose a pair consisting of an $F^*$-stable Borel subgroup of $C_s^\circ$
and an $F^*$-stable maximal torus $T^*$ in it containing $s$. Choose a
dual rational torus $T$ with
$\theta\in\operatorname{Irr}(T^F)$ corresponding to $s$.
The roots dual to those of $\mathbf L^*$ define an $F$-stable Levi
$\mathbf L$ through $T$ \cite[\S11.4]{BR03}. For $\mathbf Y=\mathbf X$
or $\mathbf L$, write $e_s^{\mathbf Y}$ for the sum of the block
idempotents of $\mathbf Y^F$ in the union of rational Lusztig series
whose labels have $p'$-part conjugate to $s$ in $\mathbf Y^{*F^*}$
\cite[Definition~9.4 and Theorem~9.12(i), pp.~133, 135]{CE04}.
Put $L_1=\mathbf L^F$ and $e_s=e_s^{\mathbf L}$.

For either $\mathbf Y$, an isogeny that is bijective on geometric points,
commutes with $F$ and stabilizes $e_s^{\mathbf Y}$ preserves the $\mathbf Y^F$-class of
$(T,\theta)$. Indeed, up to rational inner conjugation it preserves
an $F$-stable Borel--torus pair of $\mathbf Y$. Write $\tau=(\sigma^*)^{-1}$
for the inverse on geometric points of the dual of this isogeny $\sigma$.
By \cite[\S5.6, Corollary~6.7 and the proof of Proposition~7.2]{TaylorAut},
the rational series are transported with label $\tau(s)$. Stability of
$e_s^{\mathbf Y}$ implies that $\tau(s)$ is rationally conjugate to $s$.
After rational conjugation the dual map fixes $s$. In either dual group
the connected centralizer is $C_s^\circ$.
By Lang's theorem the image of the chosen Borel--torus pair in $C_s^\circ$ is therefore
$(C_s^\circ)^{F^*}$-conjugate to the original pair.

Consider a product of inner-diagonal, graph and field maps stabilizing
$e_s^{\mathbf X}$. After composition with an inner automorphism from
$X$ it fixes $(T,\theta)$. Its pullback on
the character lattice of $T$, identified with the cocharacter lattice of
$T^*$ by duality, is a root datum automorphism composed with multiplication
by a power of the defining prime.
The dual isogeny fixes $s$ by \cite[(11.5)]{BR03} and preserves $C_s$
and $\mathbf L^*$. Thus the map preserves $\mathbf L$; its restriction
has dual fixing $s$, so it preserves $e_s$.

If $n\in N_X(\mathbf L,e_s)$, the same conjugacy argument in
$\mathbf L$ gives $l\in L_1$ such that $ln$ fixes $(T,\theta)$.
Its dual Weyl element fixes $s$, so has a representative in
$C_s\leq\mathbf L^*$. Thus $ln\in L_1$ and $N_X(\mathbf L,e_s)=L_1$.

\subsection{Morita equivalence for the covering block}
As type $C_2$ has been excluded, write $F=\gamma F_r^f$, where $r$ is prime,
$F_r$ is the split Frobenius over $\mathbb F_r$, and $\gamma$ belongs to the
group $\Gamma$ of ordinary diagram automorphisms, realized by lifts
preserving a fixed split maximal torus and permuting the chosen simple
root subgroup parametrizations over $\mathbb F_r$.
By Section~\ref{sec:defect-tori}, the semidirect product of
$\mathbf X_{\mathrm{ad}}^F$ with $\langle F_r\rangle\times C_\Gamma(\gamma)$
maps onto $\operatorname{Aut}(S)$. Modulo the central subgroup $\langle F\rangle$ its order is
$\lvert X\rvert f\lvert C_\Gamma(\gamma)\rvert=\lvert\operatorname{Aut}(S)\rvert$
by Lang's theorem for the central isogeny and \cite[Table~2]{LMT}.
Thus the kernel is $\langle F\rangle$, which preserves $(\mathbf L,e_s)$.
Let $H$ be the stabilizer of this pair in $G$ under these representatives.
Since $G$ fixes the inflation of $c_K$, it fixes $e_s^{\mathbf X}$.
The preceding subsection gives $G=KH$ and identifies $L:=K\cap H$
with the image of $L_1$. Since $L_1$ contains $\ker(X\to K)$ and
$\lvert L_1\rvert_r<\lvert X\rvert_r$, we have $H<G$.
Also $Z\leq H$ and $Q:=H/LZ\cong G/KZ$ has $p'$-order.

Since $C_s\leq\mathbf L^*$, the algebras $\mathbb FXe_s^{\mathbf X}$ and
$\mathbb FL_1e_s$ are Morita equivalent \cite[Theorem~B$^\prime$]{BR03} via a bimodule whose isomorphism class is
independent of the choice of parabolic subgroup with Levi $\mathbf L$ \cite[Corollary~6.5 and Remark~6.7]{BDR}.
Choose a representative $\tau$ of an element of $H$ with nonnegative
field exponent, by composing with a power of $F$. Let $\mathbf U$ be the
\emph{unipotent radical} (the largest connected normal unipotent subgroup)
of a parabolic subgroup with Levi complement $\mathbf L$. The corresponding
\emph{Deligne--Lusztig variety} is
$\{x\mathbf U\in\mathbf X/\mathbf U\mid x^{-1}F(x)\in\mathbf U F(\mathbf U)\}$
(\cite[\S2.E]{BDR}). The map $x\mathbf U\mapsto\tau(x)\tau(\mathbf U)$
to the corresponding variety for $\tau(\mathbf U)$ is a finite
\emph{universal homeomorphism}: its field part is induced by a power of
Frobenius, so it is a homeomorphism on underlying spaces after every base
change. By topological invariance of the \'etale site and properness,
pullback induces an isomorphism on cohomology with compact support
(see \cite[p.~278]{IllusieEtale}).
Thus the isomorphism class of the bimodule is $H$-stable.
The resulting isomorphism of the centers is therefore $H$-equivariant,
so the inflation of $c_K$ corresponds to an $H$-fixed block of $L_1$.
Since $\ker(X\to K)$ acts equally on both sides of the variety
and trivially on the inflated block, the
corresponding summand descends to an $H$-stable
$(\mathbb FKc_K,\mathbb FLd)$-Morita bimodule $M$ for a block $d$ of $L$.

\begin{proposition}\label{prop:morita-descent}
With $H/LZ$ of $p'$-order and $M$ as above, $B$ is Morita equivalent
to a block $\widehat B$ of a central $p'$-extension $\widehat H$ of $H$,
with $k(\widehat B)=k(B)$, $\lvert D(\widehat B)\rvert=\lvert D\rvert$
and $[\widehat H:Z(\widehat H)]<[G:Z]$.
\end{proposition}

\begin{proof}
The bimodule endomorphism algebra of $M$ is the commutative
\emph{local algebra} $A=Z(\mathbb FLd)$, that is, it has a unique maximal ideal. For $y\in L$, $z\in Z$ put
$S_{yz}(m)=ymy^{-1}$, well defined since lifts of $L\cap Z$ are
central in the perfect group $X$ and act equally on both sides.
For representatives $h$ of $H/LZ$, choose invertible $\mathbb F$-linear
maps $T_h$ implementing conjugation by $h$ on both module actions,
with $T_1=1$, and set $T_{uh}=S_uT_h$ for $u\in LZ$.
Since $T_hS_uT_h^{-1}=S_{huh^{-1}}$ and $S_u$ commutes with $A$,
conjugation by $T_h$ defines a $Q$-action on $A^\times$ and
$\beta(\bar h,\bar h')=T_hT_{h'}T_{hh'}^{-1}\in A^\times$ is a
well-defined \emph{$2$-cocycle} on $Q$, satisfying
$\beta(x,y)\beta(xy,z)=x(\beta(y,z))\beta(x,yz)$ for $x,y,z\in Q$.
Write $A^\times=\mathbb F^\times\times(1+\operatorname{rad}A)$ and
$n=\lvert Q\rvert$. The second factor has $p$-power exponent, so
raising to the $n$-th power is an automorphism on it and is surjective
on $A^\times$, with kernel $\mu=\mu_n(\mathbb F)$, the group of $n$-th roots of unity in $\mathbb F$.
Choose $b(x)^n=\prod_{z\in Q}\beta(x,z)$ with $b(1)=1$.
Multiplying the cocycle identity over $z$ gives
$\beta(x,y)^n=b(x)^n x(b(y)^n)b(xy)^{-n}$.
The adjusted maps $b(\bar h)^{-1}T_h$ therefore have scalar factor set
in $\mu$. Its inflation from $Q$ defines the central extension
$\widehat H$ of $H$, acting on $M$ by $T_{(h,\zeta)}=\zeta T_h$
(with the adjusted $T_h$). In particular $T_{(y,\zeta)}=\zeta S_y$
on $\widehat L=L\times\mu$.

Since $M$ is a direct summand of a finite free $\mathbb FKc_K$-module and
every finite-dimensional $\mathbb FKc_K$-module is a quotient of a finite
direct sum of copies of $M$, the induced module
$P=\mathbb FG\otimes_{\mathbb FK}M$ has the corresponding properties over
$\mathbb FGc_K$.
Give it the right action $(g\otimes m)\widehat h=gh\otimes T_{\widehat h}^{-1}(m)$
for $\widehat h$ above $h$. On $\widehat L$ this extends the given
$L$-action with central character $\lambda(\zeta)=\zeta^{-1}$.
Since $d$ is $H$-fixed and the cocycle is inflated from $Q$,
$\widehat d=d e_\lambda$ is central in $\mathbb F\widehat H$.
By adjunction $\operatorname{End}_{\mathbb FG}(P)$
is the direct sum over $H/L$ of $\operatorname{Hom}_{\mathbb FK}(M,h\otimes M)$.
For each coset representative $h$, the $K$-module isomorphism
$m\mapsto h\otimes T_{\widehat h}^{-1}(m)$ identifies the corresponding
summand with $\operatorname{End}_{\mathbb FK}(M)$, given by right
multiplication by $\mathbb F\widehat L\widehat d\cong\mathbb FLd$.
Thus right multiplication identifies $\mathbb F\widehat H\widehat d$
with the \emph{opposite} endomorphism algebra (multiplication reversed), the summands being indexed by
$H/L$ identified as above. The block
$\widehat B$ corresponding to $B$ has the same $k$ and defect order
by the center dimension and the largest elementary divisor of the \emph{Cartan
matrix}, whose columns record the multiplicities of simple modules in the
indecomposable summands of the block algebra as a left module over itself,
taking one summand of each isomorphism type.
Since $Z\times\mu$ is central,
$[\widehat H:Z(\widehat H)]\leqslant[H:Z]<[G:Z]$.
\end{proof}

For the character bound we need only the preservation of the defect-group
order and of $k(B)$ in Proposition~\ref{prop:morita-descent}. By minimality,
$h\leqslant k_0(\widehat B)\leqslant k(\widehat B)=k(B)=k_0(B)$, a contradiction,
where the last equality uses the abelian defect groups of $B$.

\section{Blocks with quasi-isolated semisimple elements}\label{aux:classical}

\subsection{Classical groups with natural automorphisms}
Put $e=\lvert \langle q,-1\rangle\rvert =2m>2$ in $\mathbb F_p^\times$.
Let $c$ be the inflated component block of $X$ in the union of rational
Lusztig series $\mathcal E(X,st)$ over the $p$-elements $t$ of
$C_{\mathbf X^*}(s)^{F^*}$, where $s$ is the quasi-isolated semisimple
$p'$-element labelling $c$. Here $p\geqslant7$ is good for the classical root system and
$p\nmid\lvert(Z(\mathbf X)/Z^\circ(\mathbf X))^F\rvert$,
since the center of the simply connected classical group $\mathbf X$ has
$2$-power order. By \cite[Theorems~9.12(i), 14.4]{CE04}, the restrictions of
$\mathcal E(X,s)$ form an integral basis for the sum of these blocks.
Restricting to the summand for $c$, we obtain the integral basic set
$\Omega=\operatorname{Irr}(c)\cap\mathcal E(X,s)$.
Since $C=G/KZ$ preserves $c$ and this union of series,
Subsection~\ref{aux:brauer-fusion} and \cite[Theorem~9.4]{Navarro} give
$\ell(B)\geqslant\lvert\operatorname{IBr}(c)/C\rvert=\lvert\Omega/C\rvert$.

In a regular embedding $X\leq\widetilde X$ take $\widetilde\chi$
over $\chi\in\Omega$ in the series of a rational $p'$-lift $\widetilde s$
after tensoring with a linear character trivial on $X$.
Let $\widetilde b$ be its block. The Jordan correspondent of $\widetilde\chi$ on
$\widetilde C=C_{\widetilde{\mathbf X}^*}(\widetilde s)^{F^*}$
inflates from $\eta_0$ on $C_0=C_{\mathbf X^*}^{\circ}(s)^{F^*}$.
Indeed $\widetilde C\to C_0$ is onto with kernel of order
$[\widetilde X:X]$ by Lang's theorem and torus duality.
Restriction to $X$ is multiplicity-free with $2$-power orbit lengths
\cite[Propositions~3.16--3.17]{SpaethD2}. Thus the Jordan degree
formula and height zero for $c$ give
\begin{equation}\label{eq:model-defect}
 \lvert D\rvert =\lvert X\rvert _p/\chi(1)_p=\lvert C_0\rvert _p/\eta_0(1)_p .
\end{equation}

On the natural symplectic or special orthogonal cover, $s$ lifts to $u$ with $u^4=1$
\cite[Table~II and Corollaries~5.4, 5.6]{Bonnafe}.
The connected centralizer of $u$ has rational group $P=\prod_i P_i$.
The $\pm1$-spaces give at most two symplectic or special orthogonal
factors over $q$, or one over $q^2$ if exchanged by Frobenius.
A distinct pair $i,-i$ with $i^2=-1$ gives one linear or unitary
factor over $q$. In even characteristic $s=1$. The central isogeny gives $P\to C_0$ with $2$-power kernel and cokernel.
By Subsection~\ref{sec:unipotent-degrees}, the common adjoint group
identifies the unipotent characters of $P,C_0,\widetilde C$, preserving
degrees and their partitions into blocks. Thus $\eta_0$ determines
a product block $\bigotimes_i b_i$ with
$\prod_i\lvert D(b_i)\rvert\geqslant\lvert C_0\rvert_p/\eta_0(1)_p\geqslant p^2$.
In $\widetilde C$ these labels belong to the block of the correspondent
of $\widetilde\chi$, so their Jordan correspondents lie in $\widetilde b$
\cite[Theorem~1, $t=1$]{KMJordan25}; the restrictions meet $c$ by
conjugacy of covered blocks.

By \cite[Corollary~3.18(b)]{SpaethD2}, full inner-diagonal orbits
correspond to rational component-group orbits of unipotent labels,
equivariantly for graph--field maps corrected by rational conjugation
to fix $s$. Such lifts are natural semilinear maps commuting with
Frobenius since the correcting lift is rational modulo scalars.
They send $u$ to $\pm u$, so only the self-inverse factors can be exchanged.
Over $q^2$ we may compose with Frobenius to preserve one space without
changing the action on rational points. Exchange of the inverse fourth-root
spaces induces inverse transpose. Field and diagonal maps and type $A$
graph maps fix the unipotent labels. On each factor corresponding to a Frobenius orbit of geometric simple factors,
they preserve the \emph{Frobenius classes} of its Weyl group, namely the
orbits of $w\mapsto xwF(x)^{-1}$ for $x$ in that Weyl group
(\cite[\S0.4, p.~115]{DigneMichelParam}). Thus they preserve
the Deligne--Lusztig characters of its rational maximal tori, and hence
preserve the sets of unipotent characters indexed by Frobenius-stable
\emph{families of Weyl group characters} (in the equal-parameter sense of
\cite[Definition~2.4, p.~460]{GeckIancuFamilies})
\cite[\S\S4.2--4.3 and Corollary~9.2]{DigneMichelParam}.
A singleton set is therefore fixed, and on a larger set the isogeny
fixes each character by \cite[Proposition~6.6]{DigneMichelParam}.
These natural maps exclude the order-three diagram automorphisms.
Two product labels in this product block that belong to different orbits
under these operations give characters in distinct $C$-orbits in $\Omega$.

For a symplectic or orthogonal factor over $Q$, put
$d_Q=\operatorname{ord}_p(Q)$ and
$f=\lvert\langle Q,-1\rangle\rvert=2d_Q/\gcd(d_Q,2)\geqslant m$.
For $b_i$ of positive defect the number of local graph orbits meeting it
is at least $f/2$, and at least $f(f+3)/4$ if $\lvert D(b_i)\rvert\geqslant p^2$.
For symplectic rank at least two, odd orthogonal rank at least three and
even orthogonal rank at least four, \cite[Theorem~5.17 and its proof]{MalleQuasisimple} gives
the number of unipotent characters at weight $w$ as the number $k(f,w)$ of
$f$-multipartitions of $w$, where the weight $w$ is the number of copies
of the torus factor in the Levi subgroup of the corresponding $d_Q$-split pair,
using a covering block
of the full isometry group containing a unipotent character over
$b_i$ in even orthogonal type. In that case the connected group has
index two in the full isometry group. By Clifford theory at most two
irreducible characters of the full group lie above any one orbit of
irreducible characters of the connected group under its graph automorphism.
Weights zero and one give defect orders $1,p$ by
Subsection~\ref{sec:natural-defect} and lifting the exponent, also over
$q^2,q^4$. Now $k(f,1)=f$ and $k(f,w)\geqslant k(f,2)=f(f+3)/2$
for $w\geqslant2$ by lengthening the first row of the first nonempty
partition. For the linear or unitary factor the corresponding bounds
are $a$ and $a(a+3)/2$ with $a=\operatorname{ord}_p(\pm q)\geqslant m$
\cite[proof of Proposition~5.11, p.~526]{MalleQuasisimple}.

At positive defect $f=2$ for an orthogonal torus or $A_1(Q)$,
with one or two labels, respectively, and defect order $p$. Split $D_2$ gives
three unordered pairs when both factors contribute. For nonsplit $D_2$,
Frobenius interchanges the two geometric $A_1$ factors, giving the simply
connected model $\operatorname{SL}_2(Q^2)$ via the common adjoint group above
(see \cite[(1.3)--(1.4), p.~12]{BMM93}). In this case $f\leqslant4$ and there
are two labels at defect order $p$.
For $D_3$ use the linear or unitary model in dimension four: at order
$a=\operatorname{ord}_p(\pm Q)\geqslant3$ the determinant quotient has
$p'$-order and positive weight is one, giving
$a\geqslant f/2$ labels and defect order $p$; at $a=1,2$ all five partitions
lie in one block and $f=2$.
For $B_2$ use the symplectic model.

Varying the label in one factor with defect order at least $p^2$
gives at least $m(m+3)/4$ orbits: even if the factors can be exchanged,
two unordered pairs having the same fixed entry are equal only if
their variable entries are equal. Otherwise two factors have positive defect. Over $q$ choose
$m$ orbits in each, giving at least $m^2-\binom m2=\binom{m+1}2$ unordered pairs even with
exchange. A factor over $q^2$ can occur only
with a linear or unitary partner, giving at least $fa/2\geqslant m^2$
orbits since $4\mid e$ implies $a=e$ and otherwise $f=e$.
Thus $\ell(B)\geqslant\lceil m(m+3)/4\rceil\geqslant e-1$, so Lemma~\ref{lem:monomial-count}
and Subsection~\ref{sec:natural-defect} give $k_0(B)=k(B)\geqslant h$.

\subsection{\texorpdfstring{Order-three diagram automorphisms in split type $D_4$}{Order-three diagram automorphisms in split type D4}}\label{aux:classical-d4-quasi}
Suppose the diagram image contains a three-cycle. As above,
$m=\lvert s\rvert$ divides four. First suppose $s\ne1$, so $q$ is odd.
For a lift $t$ of $s$ to the simply connected dual,
$t^m$ and $t^{-1}F^*(t)$ belong to its split center $C_2^2$.
Neither depends on the lift since $m$ is even and $F^*$ fixes the
center. Both depend only on the rational class, as a lift of a rational
conjugator is $F^*$-fixed modulo the center. A graph--field map preserving this class and inducing a three-cycle
on the $D_4$ diagram also cycles the three nonidentity central elements. Thus both obstructions vanish.

Choose $\delta=\pm1$ with $\delta q\equiv1\pmod m$.
A torus with Frobenius $\delta qI$ exists since $-I\in W(D_4)$.
It has rational $m$-torsion,
so contains a rational conjugate of $t$ by Lang's theorem,
since $t$ has connected centralizer by Steinberg's theorem. Write $t$ as a coroot-lattice vector evaluated
at a primitive $m$-th root. Exactly two coordinates are odd since the
sum is even and $s^{m/2}\ne1$. For $m=4$ the even coordinates differ
modulo four. Otherwise the natural image $u$ is not conjugate to $-u$
by eigenvalue multiplicities, so the preimage of $C_{\mathbf X^*}(s)$ preserves
the $i$- and $-i$-spaces, $i^2=-1$, and lies in a proper Levi,
contrary to quasi-isolation.
The roots $\pm e_i\pm e_j$ give types $A_1^4,A_1T_3$ for $m=2,4$.
Frobenius stabilizes each root factor and acts as $\delta qI$ on
the central torus. The unipotent degrees are powers of $q$, so \eqref{eq:model-defect}
gives $\lvert D\rvert=(q^2-1)_p^4,(q-\delta)_p^3(q^2-1)_p$,
respectively. Since $(q^2-1)_p\leqslant p$ by the natural torus calculation for
$D$ alone in Subsection~\ref{sec:natural-defect}, noncyclic defect forces rank four,
excluded by Section~\ref{sec:defect-tori}.

Thus $s=1$. The basic degrees $2,4,4,6$ give condition $(*)$ and leave
$e=\operatorname{ord}_p(q)\in\{1,2,4\}$ for noncyclic defect.
The pair in \eqref{eq:actual-torus} is unipotent
\cite[Theorem~2.6(3)]{Malle} and $\mathbf L$ is proper since
$D\ne1$. By \cite[proof of Theorem~4.6 and Table~1, p.~202]{MalleHeight0},
$\mathbf L$ is a torus: its order polynomial is $\Phi_1^4$, $\Phi_2^4$ or $\Phi_4^2$
for $e=1,2$ or $4$, respectively (the second by Ennola duality). Thus $\lambda_0=1$
and the first two cases again give rank four.

For $e=4$ the finite Frobenius part $J_0$ satisfies $J_0^2=-I$.
It consists of two negative two-cycles in signed coordinates, giving the plane
$(a,ia,b,ib)$ with $i^2=-1$. By \eqref{eq:actual-torus} and Lang's
theorem, $U=C_{W(D_4)}(J_0)$ acts by $\operatorname{diag}(i^r,i^{r'})$
with $r+r'$ even and by exchange. Thus $\lvert U\rvert=16$ with
projective image $C_2^2$ and scalar group $\mu_4$, giving $k(U)=10$
by Subsection~\ref{sec:finite-counts}. After removing field scalars
the normalizing action lies in $C_{W(F_4)}(J_0)$, of order dividing
$6\cdot16$. Its scalar group is still $\mu_4$, since the first row
is a short root and any half-integral row has nonzero $b$-coefficient
$(\pm1\pm i)/2$.

By \eqref{eq:actual-basic}, $\Omega$ has ten unipotent characters.
This agrees with the principal-block count for $\operatorname{SO}_8^+(q)$
in \cite[Theorem~3.1 and Table~1, p.~1100]{DudasMalleD4}, where the hypothesis
$(q^2+1)_p>5$ holds since $e=4$ and $p\geqslant7$. Field and diagonal
maps fix all unipotent labels as above. On the full unipotent character set,
a diagram automorphism of order three has two orbits of length three and fixes the other
characters. A diagram involution interchanges only the two characters with the same
equal-row symbol in each of these triples \cite[Proposition~3.7(a)--(b), p.~198]{MalleHeight0}.
Consequently the order-three diagram subgroup and the full diagram group $S_3$ have the same
orbits, also on their invariant subset $\Omega$.
Thus $C=G/KZ$ and the cyclic subgroup generated by any lift of
a three-cycle have the same orbits on $\Omega$, hence on
$\operatorname{IBr}(c)$ by Subsection~\ref{aux:brauer-fusion}.
Comparing invariant ranks and generator traces gives at least six
orbits and four fixed points on $\operatorname{IBr}(c)$.

Here and in the next subsection write $q=r^f$ for a prime $r$.
Let $\pi:C\to F_1\leq\mathbb Z/f\mathbb Z$ record the field exponent,
with image $F_1$ and kernel $J$. In split $D_4$, $J\leq S_4$ since
the diagonal and diagram groups generate $S_3$ or
$C_2^2\rtimes S_3\cong S_4$. The map $i\mapsto r^i\mu_4$ on $F_1$
is well defined since $q\in\mu_4$. Its composite with $\pi$ is trivial on
$K_0$ by the scalar calculation. If its image has order $b$, then
$b\mid(p-1)/4$, $\lvert E\rvert\mid96b$ and all $b$ twists fix $B$
by Subsection~\ref{aux:brauer-fusion}.
Every subgroup of $S_4$ has at most five classes, since those of
orders $6,8,12,24$ are $S_3,D_8,A_4,S_4$. An orbit of length
five under $C/J$ on the simple modules of a twisted algebra of $J$
would exhaust them. Their equal degrees would give $5\mid\lvert J\rvert$.
The cyclic-quotient calculation in Subsection~\ref{aux:brauer-fusion} therefore gives at least $\lceil b/4\rceil$ characters above
each of four fixed points, so $\ell(B)\geqslant2+4\lceil b/4\rceil$.

For use here and in the next subsection, suppose $(d,M)=(4,96)$
or $(6,72)$, $b\mid(p-1)/d$, $\lvert E\rvert\mid Mb$ and
$\ell(B)\geqslant L:=2+4\lceil b/4\rceil$.
If $p+1\geqslant M$, then $k(B)\geqslant b+(p^2-1)/(Mb)\geqslant2\sqrt{p-1}$.
For primes $7\leqslant p<M-1$ with $d\mid p-1$, substitution of the
divisors $b$ gives $L+\lceil(p^2-1)/(Mb)\rceil\geqslant h$ except at
$(d,p,b)=(4,17,4),(4,37,3),(6,19,3)$.
In each exception $Mb\nmid p^2-1$ and $2(p^2-1)>Mb$, so
\eqref{eq:divisor-plane} supplies the missing unit.

\subsection{\texorpdfstring{Type $E_6$ with $\operatorname{ord}_p(\epsilon q)\in\{4,6\}$}{Type E6 with ord-p of epsilon q in 4, 6}}
Put $d=\operatorname{ord}_p(\epsilon q)$ with $\epsilon=1,-1$ for split
and twisted $E_6$, respectively.
After Section~\ref{sec:defect-tori} the degrees $2,5,6,8,9,12$ leave
only $d=4,6$, both of multiplicity two. Thus $D$ has rank two and
$S_e$ in \eqref{eq:actual-torus} has dimension four, with $e=\operatorname{ord}_p(q)$.
In a rational maximal torus containing $S_e$ the finite Frobenius
part is $\epsilon w$. On the complexified cocharacter space, fix a
primitive $d$-th root of unity $\zeta$. The $\zeta$-eigenspace of
$w\in W=W(E_6)$ has maximal dimension two. For a Coxeter element $c_0$
of $W$, the $\zeta$-eigenspace of $f_0=c_0^{12/d}$ contains a
\emph{regular vector} (one outside all reflecting hyperplanes of $W$),
so we may take $w=f_0$ by
\cite[Theorem~4.2(iv), p.~170]{SpringerRegular}. No root vanishes on $S_e$, so
$\mathbf L=C_{\mathbf X}(S_e)$ is this torus. The unique character
$\lambda_0$ of the local block with $D$ in its kernel corresponds
to $s$ by torus duality.

If $s\ne1$, the pair consisting of its order $m$ and the number
of roots taking the value one on $s$ is one of $(2,32)$, $(3,18)$, $(3,24)$, $(6,8)$
\cite[Table~III]{Bonnafe}. Write $x\in(\mathbb Z/m)^6$ for its
exponents on the simple-root basis in the adjoint dual. Rationality gives
$x^{f_0}=\pm x$ since every unit modulo $m$ is a sign. Put
$R=C_W(f_0)$. Rational torus duality and Lang's theorem identify
$U=R_x$ in \eqref{eq:actual-torus}, with $x=0$ for $s=1$.
After removing field scalars and the diagram sign, the action
of the local pair stabilizer lies in $R_{\{x,-x\}}$, since it preserves
$\lambda_0$. By Appendix~\ref{sec:integer-checks} the only possible
types for $s\ne1$ are $A_2^3$ and $D_4$. For $A_2^3$ we have $d=6$ and $\lvert R_{\{x,-x\}}\rvert=18$.
Since $f_0$ acts as a scalar of order six, the projective order divides
three. For a nonscalar element the eigenvalue ratio has order three
and lies in $\mathbb F_p$. Frobenius cannot interchange the eigenlines,
as it would invert this ratio. Thus \eqref{eq:split-new} applies.

For $d=4,6$ respectively put $M=\lvert R\rvert=96,72$. By the same
appendix and \eqref{eq:actual-basic}, $n=\ell(c)=k(U)$ is $16,21$
for $s=1$ and $14,21$ for the remaining type $D_4$.
The regular vector gives a faithful action of $R$ on the eigenspace
over $\mathbb Q(\zeta_d)$. Its scalars are precisely $\langle f_0\rangle$,
since every root of unity in this field has order dividing $d$.
Reduction preserves the orders of eigenvalues and their ratios as
$p\nmid M$, so the scalar subgroup on the plane is $\mu_d$.

Let $\Delta$ be the full group of diagonal outer automorphisms.
By Lang's theorem $\Delta\cong Z(\mathbf X)/(F-1)Z(\mathbf X)$
has order dividing three. The diagram involution lies in $-W$,
so it acts by inversion on the center and on $\Delta$. Thus the
kernel $J$ of the field projection $\pi$ on $C=G/KZ$ satisfies
$\langle\Delta,J\rangle\leq S_3$.
The map $i\mapsto r^i\mu_d$ on $F_1$ is well defined since
$q,-1\in\mu_d$. Its composite with $\pi$ is trivial on $K_0$ by the
scalar calculation. If the image has order $b$, then $b\mid(p-1)/d$ and
$\lvert E\rvert\mid Mb$, since adjoining these scalars to $R$
gives a group of order $Mb$. All $b$ linear characters of the image give twists fixing
$B$ by Subsection~\ref{aux:brauer-fusion}.

By Lang's theorem the torus above $\mathbf L$ in a regular embedding
provides representatives of $\Delta$ centralizing $\mathbf L$.
Thus $\Delta$ fixes the toral pair and hence $c$ and $\Omega$.
We show that $C$ preserves each $\Delta$-orbit on $\Omega$. For $s=1$
field maps fix the unipotent characters as above, and so does
the diagram involution \cite[Proposition~3.7, p.~198]{MalleHeight0}.

When $C_{\mathbf X^*}^\circ(s)$ has type $D_4$, the element $c_0\in R_x$
acts with order twelve on the $24$ roots by Appendix~\ref{sec:integer-checks}. Its diagram
image is a three-cycle, since $W(D_4)$ extended by a diagram
involution is the signed permutation group on four letters and
has no element of order twelve. As $c_0$ commutes with $f_0$,
Lang's theorem on the dual torus gives a rational lift centralizing
$s$. Thus the rational component group induces the order-three diagram subgroup.
On the diagram $F^*$ commutes with this three-cycle. If $F^*$
acts trivially there, the subgroup of order three and $S_3$ have the same
orbits on unipotent characters by Subsection~\ref{aux:classical-d4-quasi}.
Otherwise the centralizer of the diagram action of $F^*$ in $S_3$ is that
subgroup of order three. In either case,
dual graph--field maps adjusted by rational conjugation to fix $s$
preserve the component-group orbits on unipotent characters, since
they commute with $F^*$ and field maps fix these characters. By \cite[(2.10) and Corollary~3.18(b)]{SpaethD2}
this proves the assertion for $\Omega$. Comparing invariant ranks for
$\Delta$ and $\langle\Delta,C\rangle$ gives it for $\operatorname{IBr}(c)$.

The $\Delta$-orbits have size one or three, with at least two
singletons if $n=14$. Hence there are at least $a_d$ orbits, where
$a_4=6$ and $a_6=7$. Choose a point in each, fixed by $C$ if possible,
and write $T$ for its stabilizer in $C$. If $T<C$, then $C$ is
transitive on the triple. The action of $\langle\Delta,J\rangle$
on it is faithful, since every nontrivial normal subgroup of $C_3$
or $S_3$ contains the subgroup of order three. By normality $J$
is then transitive or trivial.

Thus $C=JT$ or $J=1$. Take a Brauer character in $B$ above the
chosen point. By Subsection~\ref{aux:brauer-fusion} the number of
linear characters of $F_1$ fixing it by twisting is
$t=[F_1:\pi(T)][T:T_1]$. We have $t\leqslant3$. Indeed, if $C=JT$ then
$t=[T:T_1]\leqslant k(T\cap J)\leqslant3$, and if $J=1$ then
$t=[C:T]\leqslant3$. Each chosen $C$-orbit thus contributes at least
$b/\gcd(b,t)\geqslant\lceil b/3\rceil$ characters to $\ell(B)$.
Hence $\ell(B)\geqslant a_d\lceil b/3\rceil\geqslant2+4\lceil b/4\rceil$,
as required in Subsection~\ref{aux:classical-d4-quasi}.

\subsection{\texorpdfstring{Cyclotomic orders greater than two in types $E_7,E_8$}{Cyclotomic orders greater than two in types E7, E8}}\label{sec:e7-e8}
Here \eqref{eq:actual-torus} and \eqref{eq:actual-basic} apply.
By \cite[Theorem~5.1 and Tables~I, III]{Bonnafe}, $m=\lvert s\rvert\leqslant6$,
with $m=5$ possible only in $E_8$, where it gives centralizer type
$A_4^2$. We claim that each full diagonal orbit in the series of $s$
is stable under field automorphisms, or under their squares if $m=5$.

Indeed, take a rational torus containing $s$ and use coordinates
on the split torus, so Frobenius becomes $F'=\operatorname{Int}(v)F$,
where $\operatorname{Int}(v)$ denotes conjugation by $v$ and $v$ normalizes
the torus. The split field power $\eta$
(squared if $m=5$) sends $s$ to $s^{\pm1}$ by the restriction on $m$. Choose a representative
$y$ of the corresponding central Weyl element $\pm I$.
Then $vF(y)=y\eta(v)$ modulo the torus, hence exactly after adjusting
$y$ by Lang's theorem on the torus. Thus $\operatorname{Int}(y)\eta$
fixes $s$ and commutes with $F'$. It represents the field action
up to rational inner conjugation since the dual is adjoint.
It preserves each geometric simple factor of the connected centralizer,
acting up to field maps by the identity or by \emph{opposition}, the
diagram map $\alpha\mapsto-w_0(\alpha)$ on the simple roots, where $w_0$
is the longest Weyl group element. For each Frobenius cycle of simple
factors, pass to one adjoint factor over the extension field. Field maps
and opposition preserve Frobenius classes in the Weyl group, since
opposition induces conjugation there by the Frobenius-fixed longest element.
The induced isogenies commute with the appropriate power of $F^*$.
Thus they fix the unipotent labels on that factor by the argument in
Section~\ref{aux:classical}: the sets attached to the Weyl group families
are preserved, and their characters are fixed by
\cite[Proposition~6.6 and Corollary~9.2]{DigneMichelParam}.
In particular, opposition acts trivially on the $D_{2r}$ diagram.
The assertion follows from \cite[(2.10) and Corollary~3.18(b)]{SpaethD2}.

The diagonal group has order at most two in $E_7$ and is trivial in
$E_8$. Thus if $C=G/KZ$ meets it trivially, $C$ is cyclic with orbits
of length at most two on $\Omega$, singleton orbits in $E_8$ for
$m\ne5$. Otherwise $C$ and its diagonal subgroup have the same
orbits. These conclusions transfer to $\operatorname{IBr}(c)$ by
the comparison of invariant ranks and traces above, so \eqref{eq:loss-four}
applies.
Subsection~\ref{sec:finite-counts} settles rank two.
For $j\geqslant3$ we have $e=3,4,6$ by $j\varphi(e)\leqslant8$,
with $e=4$ excluded in $E_7$ by the multiplicity two of $\Phi_4$.

Put $u=\lvert U\rvert$ and $n=k(U)=\ell(c)$. By
\eqref{eq:subsection-new}, \eqref{eq:abelian-twist} and \eqref{eq:loss-four},
$2\sqrt{p-1}>k(B)\geqslant\max\{n/2,\sqrt{n(p^j-1)/u}\}$, so
\[
 n<4\sqrt{p-1},\qquad n(1+p+\cdots+p^{j-1})<4u.
\]
For $s\ne1$ apply
\cite[\S3.1, Theorems~3.8, 3.9, Proposition~3.11 and Tables~5, 7]{Hollenbach22}
and Ennola duality for $e=6$. Comparing the last two columns of Tables~5
and~7 with $4u>57n$ (with $4u>183n$ for $e=4$, when $p\geqslant13$)
leaves only $(u,n)=(1296,48),(1944,72),(3072,60)$: row~6 for $e=3$
in Table~5, rows~1 and~5 for $e=3$ and row~45 for $e=4$ in Table~7,
with the Ennola-dual rows for $e=6$.
For each of these pairs the inequality $p>n^2/16$ implies $np^2>4u$,
a contradiction.

For $s=1$, \cite[Tables~1, 3]{BMM93} gives $\Phi_e$-rank at
most two for nontoral pairs, so the pair is that of a regular
\emph{Sylow $e$-torus} (an $F$-stable torus of maximal rank among those
whose order polynomial is a power of $\Phi_e$, see \cite[p.~17]{BMM93}).
Regularity means that its connected algebraic centralizer is a maximal torus.
For this toral pair, $\lambda_0=1$ and \eqref{eq:actual-torus} together
with Lang's theorem gives $U=C_W(f)$ for the toral Frobenius element $f$.
By \cite[Theorem~4.2(iii)]{SpringerRegular}, its order is the product of
the basic degrees divisible by $e$. Thus $(j,u)=(3,1296)$ in $E_7$ and
$(4,155520),(4,46080)$ in $E_8$ for $e=3,6$ and $e=4$ respectively. The central subgroup $\langle f,-I\rangle$
has order $w=6$ or $4$, respectively. Classes outside it have
size at most $u/(2w)$, so $n\geqslant3w-2w^2/u>3w-1$.
In $E_7$ this forces $p-1>18^2/16$, and in $E_8$ the pointwise
fixed basic set gives $\ell(B)\geqslant n$, so $p-1>12^2/4$.
Thus $np^{j-1}\geqslant18\cdot22^2>4\cdot1296$ in $E_7$ and
$np^{j-1}\geqslant12\cdot38^3>4\cdot155520$ in $E_8$, a contradiction.

This exhausts the possible types of $S$ and proves Theorem~\ref{thm:hk}.

\section{Brauer's Problem 21: the explicit defect-group bound}\label{sec:fixed-prime}

We prove Theorem~\ref{thm:p21} by induction on $m$. Suppose $D\ne1$,
so $m\geqslant2$ by the subsection formula. Theorem~\ref{thm:hk}
gives $p\leqslant1+\lfloor m^2/4\rfloor\leqslant(m+1)^2/4$. Also
$(m+1)/2\leqslant2^{m/3}$ by induction from $m=2,3$. Hence
$\log_2p\leqslant2m/3$. Choose a representative as in Subsection~\ref{sec:reduced-layer},
with the same $k(B)$ and $\lvert D\rvert$.
Put $\rho:=7/3$ and $H:=2^{m+24}/m$.

\subsection{Groups with no nontrivial normal \texorpdfstring{$p$}{p}-subgroup}\label{sec:p21-components}

Assume $O_p(G)=1$. By Subsection~\ref{sec:reduced-layer},
$O_{p'}(G)=Z(G)$ and $L=E(G)=K_1*\cdots*K_s$ with $s\leqslant\delta(B)$.
Use the notation $S_i,D_i,b_i$ from that subsection. The image $E_i$ of $D_i$
in $S_i$ meets at most $\delta(B)$ nonidentity automorphism orbits,
and $D$ has exponent at most $p^{m-1}$ by the subsection formula.
By Subsection~\ref{sec:assembly}, $E_i$ is a Sylow $p$-subgroup of
the centralizer of a $p$-regular element of $S_i$.

Choose one character of $b_i$ from each $\operatorname{Aut}(K_i)$-orbit
meeting $\operatorname{Irr}(b_i)$. For each choice, transport the chosen
character to all conjugate components and keep the characters on the
other components fixed. The resulting products
descend to $L$ by compatibility of central characters and lie in
distinct $G$-orbits, each under a character of $B$. Thus
$k(b_i)\leqslant m\lvert\operatorname{Out}(K_i)\rvert
\leqslant m\lvert\operatorname{Out}(S_i)\rvert$, where
$\operatorname{Out}(J)=\operatorname{Aut}(J)/\operatorname{Inn}(J)$ is the
outer automorphism group of $J$, with $\operatorname{Inn}(J)$ the group of
conjugations by elements of $J$.

The sporadic and Tits groups, $A_5,A_6,A_7$ and the small exceptional
covering and isomorphism cases have order below $2^{256}$ and
automorphism group order below $2^{512}$
\cite[Theorems~2.2.7, 2.2.9, 2.2.10 and Tables~2.2, 6.1.3]{GLS},
\cite[Tables~1, 5 and~6]{Atlas}.
Thus $\log_p\lvert E_i\rvert<256$ in these cases.

For a group of Lie type in defining characteristic $p$, put $q=p^g$
and $y=l\log_2 q$, where $l$ is the absolute rank. Lemma~\ref{lem:defining-weight-count}
gives $\ell(b_i)\geqslant q^{l/2}/16$ (inflate to the standard cover).
As $\lvert \operatorname{Out}(S_i)\rvert \leqslant24(l+1)g\leqslant48y$
\cite[Theorem~2.5.12(c)--(f)]{GLS}, we obtain
\(2^{y/2}\leqslant768my\), so \(y\leqslant64m\).
The order bound is \(\log_p\lvert E_i\rvert\leqslant2y^2\leqslant8192m^2\).

For alternating groups, the symmetric-group centralizer of a $p$-regular
permutation is $\prod_j C_j\wr S_{m_j}$ with $p\nmid j$. Permuting disjoint
sets of $p$ equal-length cycles (in pairs when $p=2$) gives
$\lfloor t/2\rfloor$ distinct nonidentity automorphism orbits, where
$t=\sum_j\lfloor m_j/p\rfloor$. Thus $t\leqslant2m-1$ and Legendre's
formula gives $\log_p\lvert E_i\rvert\leqslant2t$.
In characteristic different from $p$, the \emph{adjoint representation}
(the action on the Lie algebra induced by conjugation;
\cite[\S10.20, p.~192]{MilneAG}) of an exceptional group or a group of type
$B,C,D$ of rank at most four is faithful of degree \(n\leqslant248\). As in Lemma~\ref{lem:support-count}, a maximal abelian
normal subgroup \(Y\) of \(X=E_i\) is self-centralizing.
The at most \(n\) weights separate points of \(Y\), and
\(X/Y\) permutes them faithfully. Thus \(\lvert X\rvert\leqslant
p^{n(m-1)}(n!)_p\) at exponent at most \(p^{m-1}\),
giving \(\log_p\lvert E_i\rvert\leqslant248m\).

In the remaining classical groups, take a $p$-regular lift $x$ in $R$
as in Subsection~\ref{sec:assembly}. For
$P\in\operatorname{Syl}_p(C_M(x))$, the subgroup $P\cap R$ is Sylow in
$C_R(x)$ and, after conjugation, maps onto $E_i$. Lemma~\ref{lem:support-count} gives
$\log_p\lvert E_i\rvert\leqslant18m^2$.

Finally $D/(D\cap L)$ embeds in $\operatorname{Out}(\prod_i S_i)$.
In Lie type the diagonal subgroup is abelian of rank at most two,
and modulo it the field automorphisms form a cyclic subgroup of
index at most six \cite[Theorem~2.5.12(b)--(f)]{GLS}.
Thus each projection of the kernel of the permutation action has
order at most $6p^{3(m-1)}$ by the exponent bound, also for alternating
and sporadic groups. Including the permutation action gives
$\log_p\lvert D/(D\cap L)\rvert\leqslant3ms+v_p(s!)$.
Since $s\leqslant m-1$, summation gives
$\log_p\lvert D\rvert\leqslant2^{14}m^3\leqslant H$ (use $m^4\leqslant(81/4)2^m$).

\subsection{The action on a minimal normal subgroup}

Suppose $O_p(G)\ne1$. Let $U$ be a minimal normal subgroup
of $G$ contained in $Z(O_p(G))$. Then $U$ is elementary abelian.
Put $C:=C_G(U)$, $A:=G/C$ and $r:=\lvert U^\#/A\rvert$.
Lemma~\ref{lem:normal-p-quotient} gives a block with at most $m-r$
ordinary irreducible characters and defect group $D/U$ of order $p^e$. Thus $1\leqslant m-r<m$.

Let $c$ be the $G$-invariant block of $C$ covered by $B$, with block
idempotent $e_c$.
For $X=G$ or $X=C_G(u)$ with $u\in U$, the subgroup $U$ is normal in
$X$ and $UC_X(U)=C$. Navarro's covering corollary \cite[Corollary~9.21]{Navarro}
then gives a unique block of $X$ covering $c$. As $e_c$ is supported in $C$,
its Brauer image at $u$ is $e_c$ itself. Thus $B$ and the subsection
block $b_u$ have idempotent $e_c$, with $b_0=B$.
By Fong's theorem \cite[Theorem~9.17]{Navarro}, $D$ maps onto a
Sylow $p$-subgroup of $A$, giving $\lvert A\rvert_p\leqslant p^e$.
Distinct classes of $p$-elements of $A$ lift to distinct $G$-classes
represented in $D$. The subsection formula therefore bounds their
number by $m$. Put $v:=v_p(\lvert A\rvert)$.

For $u\in U$ write $A_u=C_G(u)/C$. Each $A_u$-orbit on
$\operatorname{IBr}(c)$ contributes to $\ell(b_u)\leqslant m$ as many
characters as there are isomorphism classes of simple modules of a
twisted group algebra of a point stabilizer, by uniqueness of the covering block and modular Clifford
theory \cite[Theorems~8.9 and~8.12]{Navarro}.

Choose a decomposition of $U$ into a maximal number $t$ of summands
permuted by $A$. Irreducibility makes the summands conjugate, of
common dimension $h$. A summand stabilizer induces a primitive group
$J\leq\operatorname{GL}_h(p)$ with $\lvert J\rvert_p\leqslant p^e$.
Each $p$-element of $J$ lifts to a $p$-element of the summand stabilizer.
Each $A$-class meets at most $t$ classes there, so $J$ has at
most $tm$ classes of $p$-elements. Any two elements of $A$ taking
the first summand to the same summand send each $J$-orbit to the same set.
For each nonzero orbit, take vectors with $1,\ldots,t$ nonzero components
chosen in its corresponding orbits on the summands. Thus
$r\geqslant t\lvert(\mathbb F_p^h)^\#/J\rvert$.

It suffices to prove
\begin{equation}\label{eq:defect-recurrence}
 \log_p\lvert D\rvert=e+th\leqslant\rho^r e+rH.
\end{equation}
We may assume $h>H$. Put $L:=\log_2(2h)$. We use
\[
 E:=512L^2+2(m+1)^5L<h/80.
\]
Indeed $L^2/h$ and $L/h$ decrease for $h\geqslant H$. At $H$ use
$L\leqslant m+24$; the resulting bound for $E/H$ is
$m(512(m+24)^2+2(m+1)^5(m+24))/2^{m+24}$.
It is less than $1/80$ for $2\leqslant m\leqslant8$, and both
summands decrease for $m\geqslant8$ by their successive ratios.

Choose $K=\mathbb F_{p^f}$ of maximal degree as in Subsection~\ref{sec:linear}
for $J$ and put $a:=h/f$. If $a=1$, transport $K$ to each summand.
The subgroup $F$ fixing all summands and acting by field scalars on
each has index at most $d=t!h^t$ in $A$. A vector with all entries
nonzero has trivial stabilizer in $F$, so the orbit count for its
stabilizer in $A$ gives $\ell(c)\leqslant md$.
Now take $u$ with just the first entry zero, allowing $u=0$ if $t=1$.
Then $T=F_u$ is cyclic of $p'$-order and $[A_u:T]\leqslant d$.
For a point stabilizer $I$ in $A_u$ on $\operatorname{IBr}(c)$,
the twisted algebra of $I\cap T$ has $\lvert I\cap T\rvert$ simple
modules. By restriction in Subsection~\ref{sec:linear},
$\lvert I\cap T\rvert\leqslant md$. Hence $\lvert T\rvert\leqslant m^2d^2$.
Since $p^{th}\leqslant2m\lvert A\rvert$ and $[F:T]\leqslant p^{(t-1)h}$,
we get $p^h\leqslant2m^3d^3$, impossible since
$\log_p d\leqslant m^2+mL$ and $\log_p(2m^3d^3)<E$.

\subsection{Normal quasisimple subgroups of the linear group}

Consider a quasisimple normal subgroup $Q$ of $A$ with simple
quotient $S$ of Lie type in characteristic $p$, field size $q=p^g$,
absolute rank $l$ and $w=v_p(\lvert S\rvert)\leqslant v$.
Exclude the finite exceptions of \S\ref{aff-app:degrees} and
the exceptional multipliers, so the simply connected group $X$
is the universal cover \cite[Theorem~6.1.4 and Table~6.1.2]{GLS}.
Let $j$ be the smaller of $l$ and the exponent of $q$ in the
cross-characteristic bound of \S\ref{aff-app:degrees}. We claim
\begin{equation}\label{eq:normal-factor}
 q^j\leqslant\max\{6p^{2(e-w)},(768mw)^2\}.
\end{equation}
If $Q$ acts nontrivially on $\operatorname{IBr}(c)$, a nontrivial
irreducible constituent of the complex permutation representation gives a
projective representation of $S$ by Schur's lemma. It is faithful since $S$
is simple and $Q$ is perfect. Since $D\cap C$ is a defect group
of $c$, the block of $C/U$ dominated by $c$ has defect group
$(D\cap C)/U$ of order $p^{e-v}$ and $\ell(c)$ Brauer characters
\cite[Theorems~9.26 and~9.10]{Navarro}. Thus \S\ref{aff-app:degrees}
and Brauer--Feit \cite[Theorem~1, p.~361]{BF59} give
$q^j\leqslant4\ell(c)+2\leqslant6p^{2(e-v)}$.

Otherwise any stabilizer $I$ in $A$ on $\operatorname{IBr}(c)$
contains $Q$. Use its normalized factor set $\alpha$ in characteristic $p$.
The scalar multiples of the basis units of $\mathbb F^\alpha[Q]$ form a
central extension of $Q$, which splits after pullback to $X$ along the covering
$\pi:X\to Q$. The lift $x\mapsto b(x)u_{\pi(x)}$ identifies the twisted
algebra with the quotient of $\mathbb FX$ imposing $z=b(z)1$ for
$z\in\ker\pi$, by the basis of coset representatives.
Extend the linear character $b|_{\ker\pi}$ to $Z(X)$. By the weight count in the proof of
Lemma~\ref{lem:defining-weight-count} before omitting Steinberg, this
gives at least $q^{l/2}/16$ simple modules for $\mathbb F^\alpha[Q]$.

By Subsection~\ref{sec:linear}, every such module occurs in the restriction
of a simple $\mathbb F^\alpha[I]$-module. In this restriction, the translates
of a simple $\mathbb F^\alpha[Q]$-submodule by the basis units are simple
and span the module, so its constituents form one $I$-orbit.
For $x\in C_I(Q)$, conjugation by $u_x$ multiplies the basis units of
$\mathbb F^\alpha[Q]$ by a linear character, trivial by perfection.
Hence $QC_I(Q)$ fixes all classes. Perfection also gives
$I/QC_I(Q)\hookrightarrow\operatorname{Out}(S)$, so each orbit has
length at most $48w$. Taking $u=0$ shows that the number of these orbits is at most
$\ell(B)\leqslant m$. We get $q^{l/2}\leqslant768mw$, proving
\eqref{eq:normal-factor}.

\subsection{The dimension bound and the induction}

Suppose $J$ is transitive on nonzero vectors. Since $a\geqslant2$
and $h>6$, Hering's classification \cite[Theorem~15.1 and Table~15.1]{Sambale}
gives a normal subgroup $\operatorname{SL}_k(p^{h/k})$ for $k\geqslant2$,
$\operatorname{Sp}_k(p^{h/k})'$ for even $k\geqslant4$, or
$G_2(2^{h/6})'$ for $p=2$. Its $p$-part is at least $p^h$ except
for $\operatorname{SL}_2(p^{h/2})$, when it is $p^{h/2}$. Thus $h\leqslant2e$,
which gives \eqref{eq:defect-recurrence} if $r\geqslant2$ since
$1+2r\leqslant\rho^r$. For $r=1$ and $h\leqslant e$ we have
$e+h\leqslant2e\leqslant\rho e$.
Otherwise $A=J$ and the normal subgroup is $\operatorname{SL}_2(p^{h/2})$; apply \eqref{eq:normal-factor}
with $j=1$ and $g=w=h/2$. Since $2\log_p(768mh)<E$, we get
$h/2\leqslant2e-h+\log_p6$, giving $h\leqslant4e/3+2$ as required.

If $J$ is not transitive, $r\geqslant2t$. Apply Subsection~\ref{sec:linear} to $J$.
Let $S$ run over the simple quotients of the quasisimple factors in
defining characteristic, with multiplicity, omitting the exceptions of
\eqref{eq:normal-factor}. Since the factors commute and have $p'$-centers, $\sum_S w\leqslant e$.
There are at most $r$ nonzero $J$-orbits, so
\begin{equation}\label{eq:linear-size}
 h\leqslant\log_p(2m\lvert J\rvert)
 \leqslant f+\sum_S\log_p\lvert S\rvert+E/2.
\end{equation}
Indeed $\prod_i m_i\leqslant a$, so there are at most $\log_2 a$
factors. Scalars contribute at most $f$ and permutations and field
automorphisms at most $L^2+L$. For each $S$ in the sum we have
$\lvert\operatorname{Out}(S)\rvert\leqslant48h^2$ since $w\leqslant h^2$.
The contribution of a factor $R$ as in Subsection~\ref{sec:linear} or
a Lie-type factor in cross characteristic is at most
$80(\log_2m_i)^2$. This follows from the symplectic order formula
or from \S\ref{aff-app:degrees} applied to the projective action on
the simple module of the factor algebra, since
$x(2x+10)\leqslant80(\log_2m_i)^2$ for $x=\log_2(4m_i+2)$.
Finite exceptions and sporadic groups contribute at most $512$ each
by \S\ref{aff-app:degrees} and Subsection~\ref{sec:p21-components}.
For an alternating quotient $A_n$ with $n\geqslant8$, lift products of
$2i$ disjoint $p$-cycles to $p$-elements of the corresponding factor.
Any conjugacy between nonidentity lifts preserves their simple factor
in the socle, and all automorphisms of $A_n$ preserve the number of moved letters. Thus $\lfloor n/(2p)\rfloor\leqslant tm-1$, so
$\log_p(n!)\leqslant2pm^2(2+2\log_2 m)\leqslant(m+1)^5$.
Since $h>H\geqslant m$, we have $\log_p(2m)\leqslant L$.
With $L\geqslant8$, $\log_p(48h^2)\leqslant3L$ and $\sum_i(\log_2m_i)^2\leqslant L^2$,
the total error is at most $(2+3+80+64)L^2+(m+1)^5L<E/2$,
proving \eqref{eq:linear-size}.

For each simple group $S$ occurring in the sum in \eqref{eq:linear-size},
the leading power of $q$ in the order formula bounds $\lvert S\rvert$,
as in Subsection~\ref{aff-app:degrees}. Outside the Suzuki and
Ree families this power is $q^{2w/g+l}$ with $l\leqslant w/g$.
Here $j=l$, except that $j=l-1$ in even-dimensional unitary type
where $w/g\geqslant6$. For the Suzuki and Ree families the exponents
are $5,7,26$ with $w/g=2,3,12$, respectively. In all cases
$\log_p\lvert S\rvert\leqslant\min\{3w,13w/6+jg\}$.
Thus $h\leqslant h/2+3e+E/2$, so $h\leqslant7e$, proving
\eqref{eq:defect-recurrence} for $t\geqslant2$ since
$1+7t\leqslant\rho^{2t}$. Let $t=1$, so $J=A$.
If $a\geqslant4$ then $3h/4\leqslant3e+E/2$.
Otherwise $\prod_i m_i\leqslant3$ allows at most one factor.
If it occurs in the sum, $A$ normalizes its quasisimple subgroup
since $A$ permutes the factors. As $2\log_p(768mh^2)<E/2$,
\eqref{eq:normal-factor} gives $jg\leqslant2(e-w)+E/2$.
Thus $h/2\leqslant13e/6+E$ in this case, also for the empty sum.
Since $E<h/80$, in either case $h\leqslant40e/9$, giving
\eqref{eq:defect-recurrence} since $1+40/9=\rho^2$.

Finally put $b_m=\rho^{m-1}-2^{m-1}$. When $O_p(G)=1$, the
bound follows from $\log_2\lvert D\rvert\leqslant2mH/3$ and
$b_m\geqslant2^{m-2}/3$. Otherwise use \eqref{eq:defect-recurrence}
and induction for the quotient block with at most $m-r$ characters:
\[
 \log_2\lvert D\rvert\leqslant2^{27}\rho^r b_{m-r}+2rmH/3
 \leqslant2^{27}b_m,
\]
since $\rho^r-2^r\geqslant r2^{r-1}/3$ by the binomial theorem.
This proves Theorem~\ref{thm:p21}.

\appendix
\section{Root-lattice and finite arithmetic calculations}\label{sec:integer-checks}
In $E_6$ simple-root coordinates the Gram matrix $G_0$ has diagonal
two and entries $-1$ on edges $13,34,24,45,56$, with all other entries
zero. The reflections $r_i(v)=v-(G_0v)_i e_i$ generate $72$ roots from
$e_1$. Starting with the identity permutation of the roots, repeatedly
multiply the permutations already obtained by the permutations induced by
the reflections until no new permutation occurs. This gives $W$ of
order $51840$. Write
$M_w=(we_1,\ldots,we_6)$ and $c_0=r_1\cdots r_6$ (rightmost first).
For $d=3,4,6$, retain permutations commuting with $f_d=c_0^{12/d}$ to
obtain centralizers of orders $648,96,72$ and class numbers $24,16,21$.
In each group, the number of ordered commuting pairs divided by the
group order is the number of conjugacy classes. The longest element is the negative of
$(1\ 6)(3\ 5)$. The orbit of $(e_1,e_3)$ gives all $1440$ ordered root
pairs of inner product $-1$. On the perpendicular roots, edges between
nonorthogonal roots give two components of six roots each.

For each of the six primes in Subsection~\ref{sec:cubic-lines} and
each primitive cube root $z\in\mathbb F_p$, solve $(M_{f_3}-zI)v=0$
with the last three coordinates free. Normalize the first nonzero
free coordinate to one and repeatedly remove the orbit of a remaining
triple under $C_W(f_3)$. For $p=13,19$ take $v$ on the unique longest
orbit. For $M_wv=av$ compute the rank of $a^{-1}M_w-I$ on the eigenspace.
These normalized restrictions represent the vector stabilizer in the full
inverse image of the projective action. For representatives of the line
stabilizer modulo $\langle f_3\rangle$, the ranks are $(0,1,1)$ and $(0,1)$
respectively.

For $d=4,6$ in Section~\ref{aux:classical}, enumerate the columns $x$ of additive order $m$
modulo $m=2,3,6$ with $M_{f_d}^{\mathsf T}x=\pm x$.
The counts are $(3,8,24)$ and $(0,10,0)$ respectively.
Count roots $v$ with $v^{\mathsf T}x=0\pmod m$ and retain the four
order and root-count pairs specified there. For either $d$ two
columns have $24$ roots, namely $x=\pm(1,0,1,1,1,1)^{\mathsf T}$
modulo three. Direct multiplication gives $M_{c_0}^{\mathsf T}x=x$
and two cycles of length twelve for $c_0$ on these roots. Keeping $w\in C_W(f_d)$ with
$M_w^{\mathsf T}x=x$ gives order and class number $(48,14)$ and
$(72,21)$ respectively, counting commuting pairs as above.
The other eight columns all have $18$ roots and $d=6$. For each,
$18$ elements satisfy $M_w^{\mathsf T}x=\pm x$.

\newcommand{\etalchar}[1]{$^{#1}$}

\end{document}